\documentclass[preprint,11pt]{elsarticle}
\usepackage[margin=1in]{geometry}
\usepackage{amsmath,amssymb,amsthm,booktabs,array,tabularx,graphicx}
\usepackage{placeins}
\usepackage{algorithm}
\usepackage{algpseudocode}

\usepackage[hidelinks]{hyperref}
\allowdisplaybreaks[2]

\usepackage{pgfplots}
\pgfplotsset{compat=1.18}
\newtheorem{theorem}{Theorem}[section]
\newtheorem{proposition}[theorem]{Proposition}
\newtheorem{corollary}[theorem]{Corollary}

\newcommand{\Lop}{\mathcal L}
\newcommand{\Iop}{\mathcal{I}}
\newcommand{\Dop}{\mathcal D}

\newcommand{\Q}{\mathcal Q}
\newcommand{\Sig}{\Sigma}
\newcommand{\Span}{\operatorname{span}}

\newcommand{\ip}[2]{\left\langle #1,#2\right\rangle}
\newcommand{\dd}{\,\mathrm d}
\newcommand{\diag}{\operatorname{diag}}

\journal{Applied Mathematics and Computation}

\begin{document}
\begin{frontmatter}
\title{BRACE-PDE: Boundary-aware residual approximation with compressed operator-adapted enrichment for high-dimensional parabolic equations}
\author[clarkson]{Guangming Yao\corref{cor1}}
\cortext[cor1]{Corresponding author}
\ead{gyao@clarkson.edu}
\affiliation[clarkson]{organization={Department of Mathematics, Clarkson University},city={Potsdam},state={New York},postcode={13699},country={USA}}
\begin{abstract}
High-dimensional parabolic equations arise in models of
diffusion, transport, and probability density evolution.
Tensor-product discretizations become increasingly expensive
as the spatial dimension grows, while small predefined
approximation spaces may fail to capture the structure of
the solution.
We develop BRACE-PDE (Boundary-aware Residual Approximation
with Compressed Enrichment) for high-dimensional linear
parabolic equations with Dirichlet boundary conditions.
The solution is decomposed into a lifting function
constructed from the prescribed data and an unknown
correction satisfying homogeneous lateral boundary
conditions. Spatial basis functions are constructed from
the initial correction and forcing through numerical
shifted inverse actions of the differential operator.
The resulting functions are compressed together with
their operator actions, and their time-dependent
coefficients are determined by sequential space--time
residual minimization.

We derive stability and error estimates that account for
boundary and initial errors, residual sampling, inexact
auxiliary solves, and spatial basis truncation.
Nine benchmark problems are used to assess the individual
components of the method and compare alternative spatial
approximation strategies.

For absorbing advection--diffusion, heterogeneous diffusion,
and Fokker--Planck problems, the proposed method achieves
median relative root-mean-square errors below
$3\times10^{-6}$ in 100 dimensions.
Comparisons with direct methods that exploit particular
problem structures identify when operator adaptation is
beneficial. For a more challenging problem involving
overlapping coordinate interactions, the enriched space
improves accuracy relative to direct Fourier Galerkin
approximation, although the errors remain at the percent
level. These results demonstrate the potential of
BRACE-PDE while identifying the need for more general
spatial dictionaries and efficient auxiliary solvers.
\end{abstract}
\begin{keyword}
High-dimensional parabolic PDEs \sep Boundary lifting \sep Residual minimization \sep Resolvent enrichment \sep Operator-adapted approximation \sep Graph compression \sep Sampling stability
\MSC[2020] 65M70 \sep 65M12 \sep 65M15
\end{keyword}
\end{frontmatter}
\section{Introduction}
Linear parabolic equations describe diffusion, transport, reaction
and the evolution of probability densities. In many problems the
independent variables are state or configuration variables rather
than physical coordinates. A tensor-product grid with $n$ points
in each of $d$ coordinates contains $n^d$ points. Scattered points
avoid that particular grid, but they do not by themselves give
a small approximation space that represents the solution accurately.

Several approaches have been developed to address this problem.
Sparse grids exploit mixed regularity \cite{bungartzgriebel2004},
and tensor trains represent multivariate arrays in low-rank form
\cite{oseledets2011}; the latter have also been used for parabolic
and Fokker--Planck equations \cite{dolgov2012}. Separated representations also reduce the cost of
high-dimensional operator calculations by exploiting
products of lower-dimensional functions
\cite{beylkin2002}. Other methods use
stochastic representations, including deep backward stochastic
differential equation methods \cite{ehan2017,han2018}, deep splitting
\cite{beck2021} and multilevel Picard approximations
\cite{hutzenthaler2020,hutzenthalerkruse2020}. Meshfree residual
approaches include the deep Galerkin method \cite{sirignano2018},
physics-informed neural networks \cite{raissi2019}, local extreme
learning machines \cite{dongli2021}, and space--time random feature
methods \cite{chenrfm2022,chenrfmtime2023}. Each approach relies on
different assumptions about the equation, data or approximation space.

We focus on linear parabolic equations defined on high-dimensional 
rectangular domains with Dirichlet boundary conditions. Such problems 
arise naturally when the independent variables describe the states of 
a stochastic or physical system, each restricted to a prescribed range. 
They also arise when unbounded state spaces are truncated for numerical 
computation or when the evolution of a stochastic process is terminated 
upon reaching the boundary \cite{gobet2000}. Although the domain has 
a simple geometric structure, the governing equations can involve 
variable coefficients, correlated diffusion, transport, reaction, and 
strong interactions among coordinates. Consequently, neither the 
operator nor the solution is necessarily separable. Rectangular domains 
therefore provide a mathematically tractable setting in which to develop 
systematic boundary treatments while addressing the fundamental 
computational difficulties of high-dimensional PDEs.

Our method, BRACE-PDE (Boundary-aware Residual Approximation with
Compressed Enrichment), separates the treatment of prescribed boundary
and initial conditions from the approximation of the unknown solution.
A lifting function is constructed from the prescribed data, and the
remaining correction is approximated using spatial basis functions
that satisfy homogeneous boundary conditions. This construction draws
on transfinite interpolation \cite{gordonhall,gordonhall1977} and
the use of trial functions with built-in boundary constraints
\cite{lagaris1998,sukumar2022,jaskowiec2025}. When the boundary lift
is exact, the Dirichlet conditions are satisfied automatically,
without introducing boundary penalties into the residual minimization.

A central difficulty in high-dimensional approximation is the
construction of a sufficiently accurate spatial basis without
introducing an excessive number of basis functions. Rather than
selecting all basis functions in advance, we use the initial and
source data to generate spatial functions by approximately solving
a sequence of shifted elliptic problems. This construction is motivated by rational Krylov
approximation and rational approximations of the matrix
exponential \cite{guettel2013,moret2004}, as well as
reduced-basis methods for parabolic equations
\cite{grepl2005,benner2015}.
However, accurate
representation of function values alone does not necessarily lead
to an accurate numerical solution of a PDE. We therefore compress
the spatial basis by considering both the functions and the results
of applying the differential operator to them.

Once the spatial basis is constructed, the time-dependent coefficients
are determined by minimizing the PDE residual over successive time
intervals. This procedure is related to kernel collocation
\cite{lingschaback,cheung2018} and space--time
residual minimization and least-squares methods
\cite{andreev2013,fuhrer}. Weighted least squares and matrix concentration results
\cite{cohenmigliorati,tropp} provide the mathematical foundation for
analyzing the stability of scattered residual sampling. The distinctive
feature of BRACE-PDE is the integration of boundary-constrained
approximation, operator-adapted basis construction, compression, and
space--time residual minimization within a unified computational
framework.

The main contributions of this paper are as follows.
\begin{enumerate}
\item We develop exact and approximate boundary lifting constructions
on rectangular domains and derive a mixed-derivative estimate for
the boundary error of the computationally inexpensive pair-averaged
construction.

\item We develop a unified numerical framework that combines
boundary-constrained approximation, data-informed operator-adapted
basis construction, graph-norm compression, and sequential
space--time residual minimization.

\item We establish stability, approximation, sampling, and convergence
estimates, accounting for errors introduced by approximate boundary
lifting, numerical auxiliary solves, and spatial basis truncation.

\item We conduct numerical investigations to verify the individual
components of the proposed method and assess its accuracy,
computational performance, and limitations on nine benchmark
problems covering different classes of linear parabolic equations.
\end{enumerate}

The numerical study includes comparisons with alternative
discretizations and methods that exploit known problem structures.
Particular attention is given to identifying the conditions under
which operator adaptation improves the approximation and the
difficulties that remain for problems involving more complex
coordinate interactions.

The remainder of the paper is organized as follows.
Section~2 introduces the governing equations and provides an overview
of BRACE-PDE. Section~3 develops the boundary lifting and constrained
approximation techniques. Section~4 presents the operator-adapted
basis construction and graph-norm compression.
Section~5 describes the sequential space--time residual minimization
procedure. Section~6 establishes the theoretical stability and
approximation results. Section~7 verifies the individual components
of the method through numerical experiments, while Section~8
investigates its performance on nine high-dimensional benchmark
problems. Section~9 discusses the numerical findings and limitations,
and concludes the paper. Detailed mathematical proofs
and additional numerical investigations are provided in the appendices.

\section{Problem formulation and overview of BRACE-PDE}\label{sec:model}

\subsection{The initial-boundary value problem}
Let $\Omega_d=(-1,1)^d$, $I=(0,T)$, $\Q=I\times\Omega_d$ and
$\Sig=I\times\partial\Omega_d$. We consider the linear autonomous problem
\begin{equation}\label{eq:modelcompact}
 \begin{cases}
 \Dop u:=u_t+\Lop u=f & \text{in }\Q,\\
 u=g & \text{on }\Sig,\\
 u(0,x)=u_0(x)&x\in\Omega_d,
 \end{cases}
 \quad
 \Lop v=-\nabla\cdot(A\nabla v)+b\cdot\nabla v+cv .
\end{equation}
Here $A=A(x)$ is real symmetric and uniformly elliptic on the fixed box:
$\alpha|\xi|^2\le\xi^\top A(x)\xi\le\Lambda|\xi|^2$ with $\alpha>0$.
The lower-order coefficients $b,c$ are bounded. For the strong actions
assume sufficient spatial regularity of $A$ (for instance $W^{1,\infty}$
with well-defined pointwise derivatives at evaluation points) and
regularity of the trial functions. In coordinates,
\[
 \Lop v=-\sum_{i,j}A_{ij}\partial_{ij}v
         -\sum_{i,j}(\partial_i A_{ij})\partial_jv
         +\sum_i b_i\partial_i v+cv.
\]
In particular the second term cannot be omitted for variable diffusion.
For the estimate exploiting the drift divergence we assume
$b\in W^{1,\infty}$ and $c-\tfrac12\nabla\cdot b\ge-\gamma$, $\gamma\ge0$.
Neither the ellipticity constant nor the operator norm is assumed uniform
in $d$ across the benchmark suite.

We write $X=L^2(\mu)$ for the spatial function space, where $\dd\mu=2^{-d}\dd x$. We use the spatial norm
$\|v\|=\|v\|_{L^2(\mu)}$, with inner product $\ip{\cdot}{\cdot}_\mu$.
The normalized space--time measure is $\dd\nu=(\dd t/T)\dd\mu$.
Thus a spatial RMS and a space--time RMS have the same physical units as
the solution; $\|v\|_{L^2(I;L^2(\mu))}=\sqrt T\,\|v\|_{L^2(\nu)}$.
For a slab $I_n$ we use the physical-time norm or its locally normalized
version, stating the normalization when it matters. The energy estimates
will be expressed in physical time. The references for the numerical
tests are sufficiently regular for $t>0$; nonsmooth initial data are
treated separately by projection and do not require a smooth exact initial lift.

\paragraph{Applications and scope}
A rectangular domain may represent admissible ranges of independent
state variables, not necessarily a physical spatial domain. For example,
for an autonomous diffusion with generator $\mathcal A$, first exit
time $\tau_\Omega$ from a box and suitable observable $h$, the killed
process expectation
\[
 u(t,x)=\mathbb E_x\left[h(X_t)\mathbf 1_{\{\tau_\Omega>t\}}\right]
\]
satisfies $u_t-\mathcal A u=0$, with zero Dirichlet data and initial
profile $h$, under suitable regularity and compatibility hypotheses
\cite{gobet2000}. Nonzero Dirichlet data can represent a prescribed
exit payoff in the associated backward problem. Related density
evolution problems motivate the Fokker--Planck examples in this paper.
On truncated unbounded domains, artificial boundary data create a
separate modeling error that our interior residual estimates do not
address. A box facilitates explicit face--intersection lifting but
does not imply a separable solution or operator. The present analysis
and experiments concern linear Dirichlet problems; the general
trace-constrained principle is discussed for other boundary operators
without asserting equivalent results for arbitrary geometries.

We begin by deriving the governing equation for the unknown
correction.

\subsection{The correction equation}

Let $G(t,x)$ be a known lifting function constructed from the
prescribed boundary and initial data. We decompose the solution as
\begin{equation}
    u(t,x)=G(t,x)+w(t,x),
\end{equation}
where $w(t,x)$ is the unknown correction to be determined.
Suppose first that the lifting function satisfies the prescribed
lateral boundary condition exactly, that is,
\[
    G(t,x)=g(t,x),
    \qquad (t,x)\in\Sigma.
\]
Since $u=g$ on $\Sigma$, the correction satisfies homogeneous
Dirichlet boundary conditions,
\[
    w(t,x)=u(t,x)-G(t,x)=0,
    \qquad (t,x)\in\Sigma.
\]
Substituting $u=G+w$ into the original governing equation gives
\[
    G_t+w_t+\Lop G+\Lop w=f.
\]
Rearranging the known and unknown terms, we obtain the following
initial-boundary value problem for the correction:
\begin{equation}\label{eq:correction}
\begin{cases}
    \Dop w=F:=f-G_t-\Lop G,
        & (t,x)\in\Q,\\
    w(t,x)=0,
        & (t,x)\in\Sigma,\\
    w(0,x)=w_0(x):=u_0(x)-G(0,x),
        & x\in\Omega_d.
\end{cases}
\end{equation}

The advantage of this reformulation is that the original
nonhomogeneous boundary conditions are replaced by homogeneous
ones. We can therefore construct spatial basis functions that
vanish on the boundary, ensuring that the numerical approximation
satisfies the prescribed lateral boundary conditions without
introducing additional boundary equations or penalty terms.

If the lifting function also satisfies the initial condition
$G(0,x)=u_0(x)$, then $w_0(x)=0$. Otherwise, the nonzero initial
correction must be approximated within the spatial trial space.
The initial projection error is accounted for separately in
the subsequent stability analysis. This treatment is particularly
useful for problems with nonsmooth initial data.

An exact lifting function may be expensive to construct in high
dimensions. Section~\ref{sec:boundary} therefore considers both
exact and approximate lifting constructions. If an approximate
lift $\widetilde G$ is used, the exact correction has boundary
values $g-\widetilde G$. Imposing homogeneous boundary conditions
on the numerical correction then introduces a boundary error
that must be included in the stability analysis, as discussed
in Section~\ref{sec:continuoustheory}.
\subsection{Overview of the BRACE-PDE algorithm}

\begin{figure}[htbp]
    \centering
    \includegraphics[width=.95\linewidth]
    {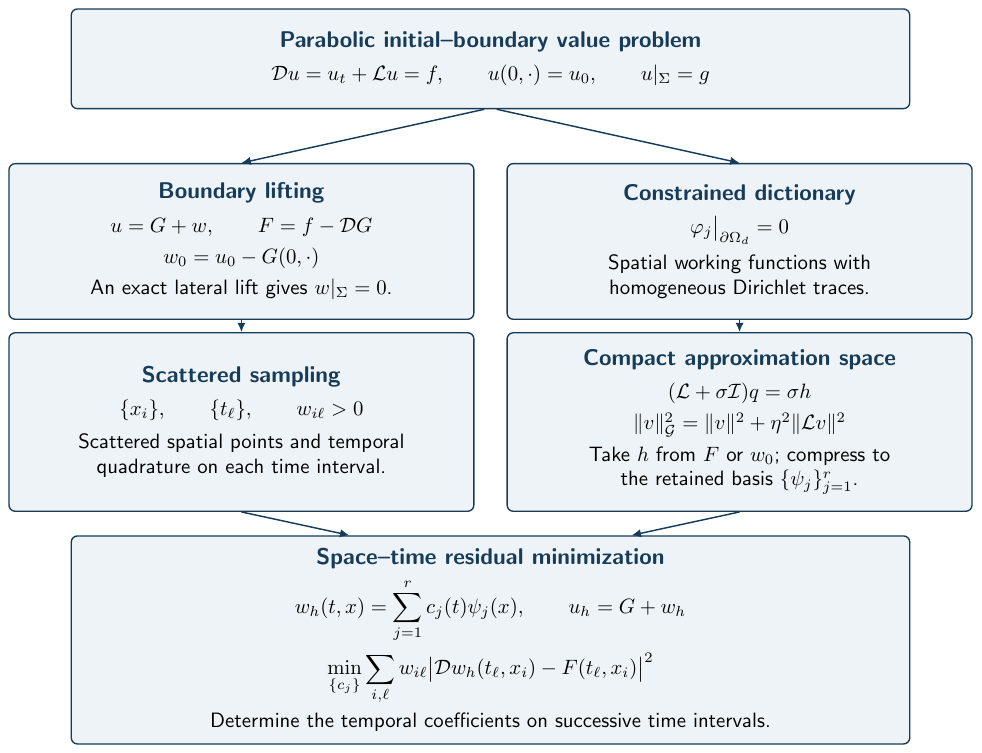}
    \caption{Computational framework of BRACE-PDE, combining
    boundary lifting, operator-adapted enrichment, basis compression,
    and space--time residual minimization. Scattered sampling
    supports the construction of the spatial basis and the
    evaluation of the PDE residual.}
    \label{fig:framework-components}
\end{figure}

Having reformulated the original initial-boundary value problem
in terms of the unknown correction, we now describe how this
correction is approximated numerically.
Figure~\ref{fig:framework-components} illustrates the proposed
method. The left branch handles the prescribed data and residual
sampling, while the right branch constructs a boundary-constrained,
operator-adapted spatial basis. The two branches meet in the
space--time residual minimization.

Assuming that the lateral lifting function is exact, we seek
a numerical solution of the form
\begin{equation}\label{eq:overview-ansatz}
    u_h(t,x)=G(t,x)+w_h(t,x),
    \qquad
    w_h(t,x)=\sum_{j=1}^{r}c_j(t)\psi_j(x),
    \qquad
    \psi_j|_{\partial\Omega_d}=0.
\end{equation}
The spatial basis functions $\psi_j(x)$ are independent of time,
while the coefficients $c_j(t)$ describe the temporal evolution
of the correction. BRACE-PDE separates the construction of the
spatial basis from the determination of its temporal coefficients.

The numerical procedure consists of four steps.

\begin{enumerate}

\item \textbf{Boundary lifting.}
Construct the lifting function $G$ from the prescribed data,
determine $w_0$ and $F$ in \eqref{eq:correction}, and select
spatial trial functions satisfying homogeneous Dirichlet
conditions. These constructions are described in
Section~\ref{sec:boundary}.

\item \textbf{Operator adaptation.}
Construct input directions $\xi$ from samples of the lifted
forcing $F$, or from the initial correction $w_0$ when
$F=0$. Generate additional spatial directions by approximately
solving the shifted problems
\[
    (\Lop+\sigma\Iop)q=\sigma\xi,
\]
with homogeneous boundary conditions, where $\sigma>0$
is a selected shift and $\Iop$ denotes the identity operator.
Repeated application of the shifted inverse generates further
directions. These auxiliary elliptic problems construct spatial
functions adapted to the parabolic PDE without solving its
time-dependent evolution directly.

\item \textbf{Compression.}
Remove redundant spatial directions using a singular value
decomposition that accounts for both the function values and
their differential-operator actions. This produces the compact
basis $\{\psi_j\}_{j=1}^{r}$ in \eqref{eq:overview-ansatz}.
The enrichment and compression procedures are developed in
Section~\ref{sec:methodcompact}.

\item \textbf{Residual recovery.}
Approximate the coefficient functions $c_j(t)$ by polynomials
on successive time intervals $I_n$. On each interval,
determine the unknown coefficients by minimizing the
weighted PDE residual
\begin{equation}\label{eq:overview-residual}
    \sum_{i,\ell} w_{i\ell}
    \left|
        (\Dop w_h)(t_\ell,x_i)-F(t_\ell,x_i)
    \right|^2,
\end{equation}
where $w_{i\ell}>0$ are quadrature weights.
Continuity between consecutive intervals is enforced by
using the outgoing coefficient values from one interval
as the incoming values for the next. At time zero,
the coefficients are determined by projecting $w_0$
onto the spatial basis, or are set to zero when
$G(0)=u_0$. The details are given in Section~\ref{sec:slabs}.

\end{enumerate}

The construction uses only the differential operator and
the prescribed initial, boundary and source data. It does
not require snapshots of the exact time-dependent solution.
The same residual recovery procedure can also be used with
a fixed spatial basis, allowing us to assess the benefit
of operator adaptation independently of the temporal
approximation.

\subsection{Why an operator-adapted space is useful: a two-mode example}
Consider a homogeneous heat equation in which $\Lop\phi_j=\lambda_j\phi_j$
for two zero-boundary eigenfunctions, with distinct positive eigenvalues.
Let $G=0$, $F=0$ and $w_0=\phi_1+\phi_2$. The solution is
\[
 w(t)=e^{-\lambda_1 t}\phi_1+e^{-\lambda_2 t}\phi_2.
\]
The one-dimensional space spanned by $w_0$ cannot represent both decay
rates, although it contains the exact initial profile. In contrast,
a single shifted inverse gives
\[
 q=\sigma(\Lop+\sigma I)^{-1}w_0
   =\frac{\sigma}{\lambda_1+\sigma}\phi_1+
     \frac{\sigma}{\lambda_2+\sigma}\phi_2 .
\]
The two vectors $w_0$ and $q$ are linearly independent because the two
multipliers differ. Their span contains the exact spatial solution at
every time. The remaining approximation is in the two temporal coefficients,
which we compute by the residual minimization in \eqref{eq:overview-residual}. The example
explains the role of an operator action; it is not a numerical
benchmark or a guarantee that a small number of actions will suffice
for a general operator.

The main sections below examine separately how to impose the boundary
conditions, how to obtain and compress the spatial directions, and how
to compute the time-dependent coefficients. The stability analysis
then explains under which conditions a small residual controls the
solution error. Finally we test these properties on low-dimensional
verification problems and on nine high-dimensional benchmark problems.

\section{Boundary-aware approximation}
\label{sec:boundary}

We now describe Step 1 of BRACE-PDE: constructing a lifting
function from the prescribed data and developing trial
functions for the unknown correction that satisfy homogeneous
boundary conditions. The structure of a rectangular domain
allows us to construct a lift directly from the boundary data
without solving an additional PDE. We first present an exact
construction and a less expensive approximation, and then
develop the corresponding boundary-constrained trial spaces.

\subsection{Exact face and intersection construction}
\label{subsec:exactlift}

We first construct a lifting function $G$ that satisfies both
the prescribed initial and lateral boundary conditions.
Assume that the boundary data assigned by different faces
agree on their intersections and that
\[
    g(0,x)=u_0(x),
    \qquad x\in\partial\Omega_d.
\]
Since the initial profile $u_0$ is known throughout the
domain, we define the boundary discrepancy
\[
    h(t,x)=g(t,x)-u_0(x),
    \qquad x\in\partial\Omega_d.
\]
Our task is to construct an interior extension $H$ satisfying
\[
    H(t,x)=h(t,x),\quad x\in\partial\Omega_d,
    \qquad
    H(0,x)=0,\quad x\in\overline{\Omega}_d.
\]
The desired lifting function is then
\begin{equation}\label{eq:lift-decomposition}
    G(t,x)=u_0(x)+H(t,x).
\end{equation}
We illustrate the construction of $H$ in one and two
dimensions before extending it to higher dimensions.

\paragraph{One-dimensional construction}

Consider the interval $\Omega_1=(-1,1)$.
The boundary discrepancy is prescribed at the two
endpoints, and its interior extension can be obtained
by linear interpolation:
\[
    H(t,x_1)
    =
    \frac{1-x_1}{2}h(t,-1)
    +
    \frac{1+x_1}{2}h(t,1).
\]
Clearly,
\[
    H(t,-1)=h(t,-1),
    \qquad
    H(t,1)=h(t,1).
\]
Since the compatibility condition gives
$h(0,-1)=h(0,1)=0$, we also have $H(0,x_1)=0$.
Thus, the lifting function in
\eqref{eq:lift-decomposition} satisfies both the
initial and boundary conditions.

\paragraph{Two-dimensional construction}

Consider next the square $\Omega_2=(-1,1)^2$.
Applying the same interpolation procedure in each
coordinate direction gives
\[
\begin{aligned}
    (E_1h)(t,x_1,x_2)
    &=
    \frac{1-x_1}{2}h(t,-1,x_2)
    +
    \frac{1+x_1}{2}h(t,1,x_2),\\
    (E_2h)(t,x_1,x_2)
    &=
    \frac{1-x_2}{2}h(t,x_1,-1)
    +
    \frac{1+x_2}{2}h(t,x_1,1).
\end{aligned}
\]
Here, $E_1h$ reproduces the prescribed discrepancy on
the vertical edges, while $E_2h$ reproduces it on the
horizontal edges.

\begin{figure}[htbp]
    \centering
    \includegraphics[width=.6\linewidth]
        {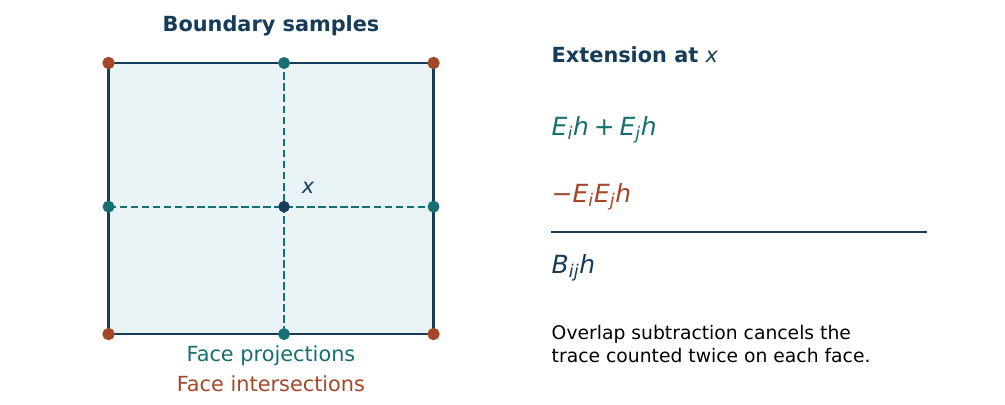}
    \caption{Construction of the exact boundary extension
    in two dimensions. The first two terms interpolate
    between opposite edges, and the third removes their
    common corner contribution. The illustration also
    represents a two-dimensional slice of a
    higher-dimensional box.}
    \label{fig:faceoverlap}
\end{figure}

Simply adding these two extensions introduces overlapping
contributions because the vertical and horizontal edges
share the four corners of the square.
The common contribution is given by the bilinear
interpolation of the corner values,
\[
    (E_1E_2h)(t,x_1,x_2)
    =
    \sum_{\sigma_1,\sigma_2=\pm1}
    \frac{1+\sigma_1x_1}{2}
    \frac{1+\sigma_2x_2}{2}
    h(t,\sigma_1,\sigma_2).
\]
Subtracting this contribution gives the desired extension:
\begin{equation}\label{eq:boolean2d}
    H=E_1h+E_2h-E_1E_2h.
\end{equation}
For example, on the left edge $x_1=-1$, we have
\(
    E_1h=h,
    E_1E_2h=E_2h.
\)
Therefore,
\(
    H=h+E_2h-E_2h=h.
\)
The same argument applies to the other three edges.
Moreover, every term in \eqref{eq:boolean2d} vanishes
at $t=0$. Figure~\ref{fig:faceoverlap} illustrates
the two edge interpolations and the subtraction of
their common corner contribution.

\paragraph{Generalization to higher dimensions}

For the $d$-dimensional box $\Omega_d=(-1,1)^d$,
define the interpolation weights
\[
    \lambda_i^\sigma(x_i)
    =
    \frac{1+\sigma x_i}{2},
    \qquad \sigma\in\{-1,1\}.
\]
Let $x^{i,\sigma}$ denote the point obtained by replacing
the $i$th coordinate of $x$ with $\sigma$.
The coordinate interpolation operator is defined by
\begin{equation}\label{eq:coordinate-interpolation}
    (E_i h)(t,x)
    =
    \sum_{\sigma=\pm1}
    \lambda_i^\sigma(x_i)h(t,x^{i,\sigma}).
\end{equation}
Thus, $E_i$ extends the prescribed data from the two
opposite faces $x_i=\pm1$ into the interior.
When applied to functions defined throughout the box,
these operators satisfy
\[
    E_i^2=E_i,
    \qquad
    E_iE_j=E_jE_i.
\]
The first identity follows from the reproduction of
endpoint values, and the second follows because
interpolation in different coordinate directions
can be performed in either order.
For a nonempty set of coordinate indices
$S\subseteq\{1,\ldots,d\}$, define
\[
    E_S=\prod_{i\in S}E_i.
\]
Successive applications of the coordinate interpolation
operators give
\begin{equation}\label{eq:intersection-interpolation}
    (E_Sh)(t,x)
    =
    \sum_{\boldsymbol{\sigma}\in\{-1,1\}^S}
    \left(
        \prod_{i\in S}\lambda_i^{\sigma_i}(x_i)
    \right)
    h(t,x^{S,\boldsymbol{\sigma}}),
\end{equation}
where $x^{S,\boldsymbol{\sigma}}$ is obtained by
replacing coordinate $i$ with $\sigma_i$ for every
$i\in S$.
All evaluations are made at face intersections;
no interior values of $h$ are required.

As in two dimensions, overlapping contributions are
removed by subtracting pairwise intersection terms,
adding triple intersection terms, and continuing with
alternating signs.
This is the classical transfinite interpolation
construction based on the Boolean sum of Gordon and
Hall \cite{gordonhall,gordonhall1977}, which we apply
here to the parabolic initial-boundary value problem.

\begin{theorem}[Exact initial and lateral lift based on
Gordon--Hall interpolation]
\label{thm:exactlift}

Let the prescribed initial and lateral boundary data
be continuous and compatible, and let
$h=g-u_0|_{\partial\Omega_d}$.
Define
\begin{equation}\label{eq:boolean}
    H=
    \sum_{\varnothing\ne S\subseteq\{1,\ldots,d\}}
    (-1)^{|S|+1}E_Sh
\end{equation}
and let $G=u_0+H$. Then
\[
    H|_{\Sig}=h,
    \qquad
    H(0,x)=0,
\]
and consequently,
\[
    G|_{\Sig}=g,
    \qquad
    G(0,x)=u_0(x).
\]

\end{theorem}

The proof is given in \ref{app:proof-thm-exactlift}.

\paragraph{Regularity of the lifting function}

The trace identities in Theorem~\ref{thm:exactlift}
require only continuity and compatibility of the
prescribed data. Evaluating the differential operator
applied to $G$ requires additional regularity.

Each term in \eqref{eq:boolean} consists of linear
interpolation weights multiplied by prescribed functions
on face intersections. Therefore, if $u_0$ has continuous
spatial derivatives through order two, and the face and
intersection data have continuous time derivatives
through order one and tangential spatial derivatives
through order two up to their edges, then $G$ has
interior $C^{1,2}$ regularity, with continuous one-sided
extensions to the closed space--time cylinder.
Under these conditions, $\Dop G$ can be evaluated
directly in the correction equation \eqref{eq:correction}.

The construction can also be expressed through the
extension operator
\[
    E=\Iop-\prod_{i=1}^{d}(\Iop-E_i),
\]
where $\Iop$ denotes the identity operator.
Applied to any continuous interior extension of $h$,
this operator produces $H=E(h)$.
The expanded formula \eqref{eq:boolean}, however,
depends only on boundary values and is therefore
independent of the chosen interior extension.

Having obtained $H$, the lifting function is given by
\eqref{eq:lift-decomposition} and satisfies both the
prescribed initial and lateral boundary conditions.

\paragraph{Computational cost}

For a set of $k$ coordinate directions,
\eqref{eq:intersection-interpolation} requires $2^k$
boundary evaluations, and there are $\binom{d}{k}$
such coordinate sets. Consequently, a direct uncached
evaluation of the exact lift at one point requires
\begin{equation}\label{eq:exact-lift-cost}
    \sum_{k=1}^{d}\binom{d}{k}2^k
    =3^d-1
\end{equation}
boundary data queries.
This number increases from eight in two dimensions to
$6{,}560$ in eight dimensions and more than $43$ million
in sixteen dimensions.
Although particular structures in the boundary data
may admit less expensive exact constructions, the
general formula motivates the approximate extension
developed below.

\subsection{A pair-averaged boundary extension}

To reduce the computational cost of exact lifting,
we consider applying the two-dimensional construction
\eqref{eq:boolean2d} to selected coordinate pairs
and averaging the resulting extensions.

\paragraph{Construction from coordinate pairs}

For two distinct coordinate directions $i$ and $j$,
define the pairwise extension
\begin{equation}\label{eq:pair-extension}
    H_{ij}=E_ih+E_jh-E_iE_jh.
\end{equation}
This is the two-dimensional construction with all
other coordinates held fixed. It reproduces the
prescribed data on the four faces
$x_i=\pm1$ and $x_j=\pm1$, but not necessarily
on faces associated with other coordinate directions.
For example, in four dimensions, selecting the pairs
$\{1,2\}$ and $\{3,4\}$ gives
\(
    \widetilde H
    =
    \frac12(H_{12}+H_{34}),
    \widetilde G=u_0+\widetilde H.
\)
This construction requires 16 boundary data queries
per point, compared with $3^4-1=80$ queries for the
exact extension.

More generally, let $\mathcal P$ be a nonempty collection
of $m$ distinct coordinate pairs. Define
\begin{equation}\label{eq:pair-averaged-extension}
    \widetilde H
    =
    \frac{1}{m}
    \sum_{\{i,j\}\in\mathcal P}H_{ij}
\end{equation}
and the approximate lifting function
\begin{equation}\label{eq:approximate-lift}
    \widetilde G=u_0+\widetilde H.
\end{equation}
Equivalently, with
\[
    B_{ij}=E_i+E_j-E_iE_j,
    \qquad
    E_{\mathcal P}
    =
    \frac1m
    \sum_{\{i,j\}\in\mathcal P}B_{ij},
\]
we have $\widetilde H=E_{\mathcal P}h$.
Since $h(0,x)=0$ on the boundary, every pairwise
extension vanishes at $t=0$. The approximate lift
therefore satisfies the initial condition exactly:
\[
    \widetilde G(0,x)=u_0(x).
\]

\paragraph{Accuracy on the lateral boundary}

Unlike the exact construction, the pair-averaged lift
may introduce errors on the lateral boundary.
For example, in the four-dimensional construction
above, $H_{12}=h$ on the face $x_1=-1$, but
$H_{34}$ need not equal $h$. Hence,
\[
    h-\widetilde H
    =
    \frac12(h-H_{34})
    \qquad \text{on }x_1=-1.
\]
In general, let
\[
    F_k^\pm
    =
    \{x\in\overline{\Omega}_d:x_k=\pm1\}
\]
denote either face associated with coordinate $k$.
Every pair containing $k$ reproduces the prescribed
data on this face. Thus,
\begin{equation}\label{eq:pair-boundary-error}
    g-\widetilde G
    =
    \frac{1}{m}
    \sum_{\substack{\{i,j\}\in\mathcal P\\
                    k\notin\{i,j\}}}
    (h-H_{ij})
    \qquad\text{on }F_k^\pm.
\end{equation}
For a pair not containing $k$, the directions
$i$ and $j$ are tangential to $F_k^\pm$, and
\[
    h-H_{ij}
    =
    (\Iop-E_i)(\Iop-E_j)h.
\]
The pairwise error therefore results from applying
the one-dimensional interpolation error operators
successively in two tangential directions.

\begin{proposition}[Boundary error of the pair-averaged lift]
\label{prop:pairdefect}

Consider a face $F_k^\pm$ of the box $\Omega_d=(-1,1)^d$.
For every pair $\{i,j\}\in\mathcal P$ not containing $k$,
assume that the restriction of $h$ to this face has
continuous derivatives through order two in each of
the variables $x_i$ and $x_j$, including the mixed
derivative $\partial_i^2\partial_j^2h$.
Then
\begin{equation}\label{eq:paireddefect}
    \|g-\widetilde G\|_{L^\infty(I\times F_k^\pm)}
    \leq
    \frac{1}{4m}
    \sum_{\substack{\{i,j\}\in\mathcal P\\
                    k\notin\{i,j\}}}
    \|\partial_i^2\partial_j^2h\|
    _{L^\infty(I\times F_k^\pm)}.
\end{equation}

\end{proposition}

The proof is given in \ref{app:proof-prop-pairdefect}.

For a general rectangular box with coordinate
half-lengths $a_i$, the factor $1/4$ in each summand
is replaced by $a_i^2a_j^2/4$.

\paragraph{Interpretation of the boundary error estimate}

Proposition~\ref{prop:pairdefect} relates the accuracy
of the approximate lift to mixed tangential interactions
in the prescribed data.
For an additive boundary discrepancy,
\(
    h(t,x)=\sum_{i=1}^{d}h_i(t,x_i),
\)
all mixed derivatives appearing in
\eqref{eq:paireddefect} vanish, and the pair-averaged
extension reproduces the prescribed lateral data exactly.
In contrast, consider a product interaction
\(
    h(t,x)=\frac{t}{T}x_i^2x_j^2.
\)
For the pair $\{i,j\}$, the interpolation error is
\(
    h-H_{ij}
    =
    \frac{t}{T}(1-x_i^2)(1-x_j^2).
\)
On a face associated with another coordinate direction,
this error can attain the value one at $t=T$.
If $\{i,j\}$ belongs to the selected collection
$\mathcal P$, its contribution to the averaged
boundary error is weighted by $1/m$.
Averaging reduces this contribution but does not
eliminate it.

The pair-averaged construction is therefore particularly
suitable for data with weak mixed tangential interactions.
For strongly interacting data, an exact or otherwise
sufficiently accurate lifting function is preferable.
When an approximate lift is used, its boundary error
must be included in the solution error analysis, as
discussed in Section~\ref{sec:continuoustheory}.

\paragraph{Computational cost and applicability}

Each pairwise extension requires four face evaluations
and four face-intersection evaluations. The total cost
is therefore $8m$ boundary queries per point under
direct uncached evaluation.
For even $d$, selecting $d/2$ disjoint coordinate pairs
reduces this cost to $4d$, compared with $3^d-1$ for the
exact construction. This reduction does not imply
that disjoint pairing is optimal or that the resulting
lift is necessarily accurate.
The verification study in Section~\ref{sec:verify}
examines both successful and unsuccessful cases of
pair averaging. In the high-dimensional PDE experiments,
we use supplied lifting functions that satisfy the
prescribed lateral data or homogeneous lateral boundary
conditions. This allows us to assess operator-adapted
approximation without introducing additional errors
from approximate boundary lifting.

\subsection{Boundary-constrained trial spaces}
\label{sec:admissible}

Having constructed the lifting function $G$, we now
consider the approximation of the unknown correction
$w$. If the lateral lift is exact, then
\[
    w|_{\Sig}=0.
\]
If $G$ also satisfies the prescribed initial condition,
then $w(0,x)=0$. Rather than imposing these conditions
through penalty terms, we construct trial functions
that satisfy them automatically.

\paragraph{Boundary-constrained spatial functions}

On the box $\Omega_d=(-1,1)^d$, define the boundary
mask
\begin{equation}\label{eq:boundary-mask}
    \chi(x)=\prod_{i=1}^{d}(1-x_i^2).
\end{equation}
At every boundary point, at least one coordinate
satisfies $x_i=\pm1$, so the corresponding factor
vanishes. Given a sufficiently smooth spatial
function $p_j(x)$, the function
\[
    \psi_j(x)=\chi(x)p_j(x)
\]
therefore satisfies the homogeneous Dirichlet conditions.
Consequently, the approximation
\[
    w_h(t,x)=\sum_{j=1}^{r}c_j(t)\psi_j(x)
\]
has zero lateral trace for any choice of its
time-dependent coefficients.

\begin{figure}[htbp]
    \centering
    \includegraphics[width=.98\linewidth]
        {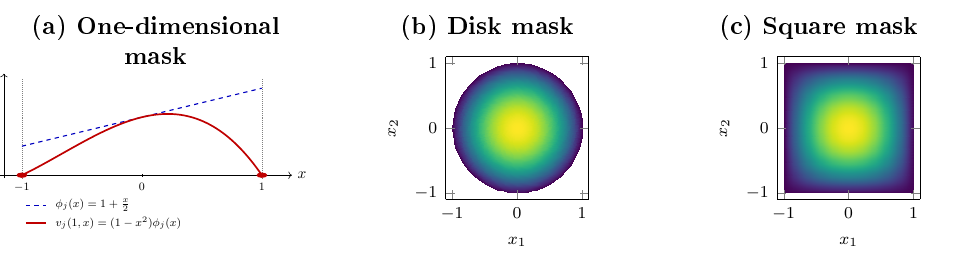}
    \caption{Construction of boundary-constrained trial
    functions: (a) multiplication of an unconstrained
    one-dimensional function $\phi_j$ by the mask
    $1-x^2$; (b) radial mask on the unit disk;
    (c) product mask on the square.
    Each mask vanishes on its corresponding boundary.}
    \label{fig:spatialmasks}
\end{figure}

In one dimension, the mask is simply $1-x^2$.
In two dimensions, the product mask
\(
    \chi(x_1,x_2)=(1-x_1^2)(1-x_2^2)
\)
vanishes along all four edges of the square.
The same masking principle may be applied to other
geometries. For example, the radial mask
\(
    \chi(x_1,x_2)=1-x_1^2-x_2^2
\)
vanishes on the boundary of the unit disk.
Extending the complete proposed framework to more
general domain geometries is a subject of future work.
Figure~\ref{fig:spatialmasks} illustrates these
constructions. An additional mask is unnecessary when the original
spatial functions already satisfy the homogeneous
boundary conditions. For example, products of sine
functions,
\(
    \psi_{\boldsymbol{k}}(x)
    =
    \prod_{i=1}^{d}
    \sin\left(
        \frac{k_i\pi(x_i+1)}{2}
    \right),
     k_i=1,2,\ldots,
\)
vanish on every face of the box.

\paragraph{Incorporating the initial condition}

\begin{figure}[htbp]
    \centering
    \includegraphics[width=.68\linewidth]
        {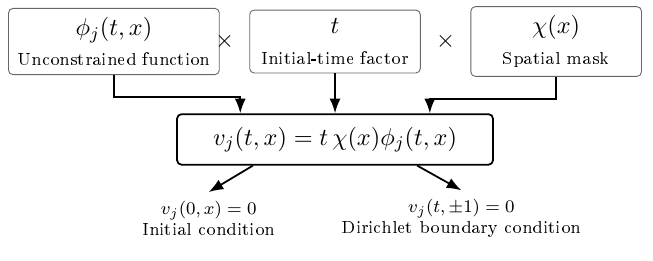}
    \caption{Construction of a constrained space--time
    trial function. The temporal factor $t$ enforces
    the homogeneous initial condition, while the
    spatial mask $\chi(x)$ enforces the homogeneous
    lateral boundary conditions. The unconstrained
    function is denoted by $\phi_j(t,x)$.}
    \label{fig:constrained_basis}
\end{figure}

When $G(0,x)=u_0(x)$, the correction also has a
homogeneous initial condition.
For a global space--time approximation, we enforce
this condition through an additional temporal factor:
\begin{equation}\label{eq:space-time-trial}
    v_j(t,x)=t\chi(x)p_j(t,x),
\end{equation}
where $p_j(t,x)$ is a sufficiently smooth space--time
function, such as a polynomial or a kernel-based
function. Every such trial function satisfies
\[
    v_j(0,x)=0,
    \qquad
    v_j|_{\Sig}=0.
\]
Figure~\ref{fig:constrained_basis} illustrates the
roles of the temporal factor and spatial mask.

We use this global space--time construction in the
low-dimensional verification study to examine boundary
constraints, approximation accuracy and residual
sampling without introducing additional errors from
sequential time recovery.
For the high-dimensional problems, we instead reuse a
time-independent spatial basis on successive time
intervals to keep the individual least-squares problems
manageable. The initial correction and continuity
between intervals are imposed through the coefficient
values, as described in Section~\ref{sec:slabs}.
This also accommodates nonzero initial corrections
when the lifting function satisfies only the lateral
boundary conditions.
Both constructions enforce the homogeneous lateral
boundary conditions through the trial functions.
They differ only in their treatment of the temporal
approximation.

\paragraph{The affine trial space}

The preceding constructions can be expressed more
generally through the trace operator
\[
    \mathcal T v=(v(0,\cdot),v|_{\Sig}).
\]
If $G$ satisfies both the initial and lateral data,
then
\[
    \mathcal T G=(u_0,g),
    \qquad
    \mathcal T w=(0,0).
\]
For a finite-dimensional space
\[
    V_h=\Span\{v_1,\ldots,v_M\}
    \subset\ker\mathcal T,
\]
the numerical solution belongs to the affine trial
space
\begin{equation}\label{eq:affine-trace}
    \mathcal A_h=G+V_h,
    \qquad
    u_h(t,x)=G(t,x)+\sum_{j=1}^{M}a_jv_j(t,x).
\end{equation}
By construction,
\[
    \mathcal T u_h=(u_0,g)
\]
for any coefficient vector. The prescribed conditions
are therefore incorporated directly into the trial
space, and the coefficient problem fits only the
interior PDE residual.

\begin{figure}[htbp]
    \centering
    \includegraphics[width=.65\linewidth]
        {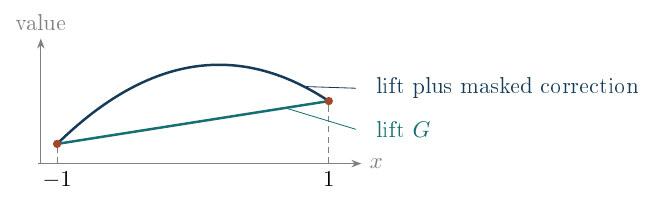}
    \caption{Illustration of the affine trial space.
    Adding a homogeneous correction $w_h$ to the
    lifting function $G$ changes the solution
    approximation inside the domain without altering
    its prescribed boundary values.}
    \label{fig:traceconstruction}
\end{figure}

Figure~\ref{fig:traceconstruction} illustrates this
property. For an approximate lift $\widetilde G$,
a homogeneous correction preserves the boundary
values of $\widetilde G$ rather than correcting its
boundary discrepancy.

\paragraph{Evaluating the differential operator}

Although multiplication by a spatial mask imposes
the boundary conditions automatically, the derivatives
of the mask must be included when evaluating the PDE
residual.
For the spatial differential operator
\[
    \Lop p
    =
    -\nabla\cdot(A\nabla p)
    +b\cdot\nabla p+cp,
\]
with symmetric diffusion matrix $A$, the product rule
gives
\begin{equation}\label{eq:mask-spatial-action}
\begin{aligned}
    \Lop(\chi p_j)
    ={}&
    \chi\Lop p_j
    -2\nabla\chi^\top A\nabla p_j
    +
    p_j\left[
        -\nabla\cdot(A\nabla\chi)
        +b\cdot\nabla\chi
    \right].
\end{aligned}
\end{equation}
For the global space--time trial function in
\eqref{eq:space-time-trial}, the temporal derivative is
\[
    \partial_t(t\chi p_j)
    =
    \chi p_j+t\chi\partial_t p_j.
\]
Combining the spatial and temporal derivatives yields
\begin{equation}\label{eq:masked-residual-action}
\begin{aligned}
    \Dop v_j
    ={}&
    \chi p_j+t\chi\partial_t p_j
    +t\chi\Lop p_j
    -2t\nabla\chi^\top A\nabla p_j
    +
    tp_j\left[
        -\nabla\cdot(A\nabla\chi)
        +b\cdot\nabla\chi
    \right].
\end{aligned}
\end{equation}
These identities apply to both polynomial and
kernel-based trial functions. In particular, the
differential action of a constrained trial function
cannot be obtained simply by multiplying the
differential action of the original function by
the mask.

\paragraph{Normalization in high dimensions}

Although the product mask provides a simple way to
satisfy the boundary conditions, its $L^2$ norm
decreases exponentially with the spatial dimension.
Under the normalized uniform measure $\mu$ on
$\Omega_d$,
\[
\begin{aligned}
    \|\chi\|_{L^2(\mu)}^2
    &=
    \prod_{i=1}^{d}
    \left[
        \frac12\int_{-1}^{1}(1-s^2)^2\,\mathrm ds
    \right]
    =
    \left(\frac{8}{15}\right)^d.
\end{aligned}
\]
Hence,
\begin{equation}\label{eq:mask-norm-decay}
    \|\chi\|_{L^2(\mu)}
    =
    \left(\frac{8}{15}\right)^{d/2}.
\end{equation}

For example, this norm decreases from approximately
$8.09\times10^{-2}$ in eight dimensions to
$2.24\times10^{-14}$ in one hundred dimensions.
Consequently, a small absolute approximation error
for a function containing this mask may simply
reflect its small amplitude rather than the accuracy
of the numerical method.
To remove this scaling effect, we introduce the
normalized product mask
\begin{equation}\label{eq:mask-normal}
    M_d(x)
    =
    \prod_{i=1}^{d}
    \sqrt{\frac{15}{8}}(1-x_i^2).
\end{equation}
Equivalently,
\[
    M_d(x)
    =
    \left(\frac{15}{8}\right)^{d/2}\chi(x),
    \qquad
    \|M_d\|_{L^2(\mu)}=1.
\]
The normalization preserves the homogeneous boundary
conditions while removing the exponential decrease
in the norm of the mask.

This property is particularly useful in constructing
high-dimensional benchmark problems whose solution
amplitudes should not artificially decrease with
dimension. Normalization alone, however, does not
prevent concentration in particular regions of the
domain. An appropriate sampling strategy is still
needed to resolve these regions.
The constructions in this section ensure that the
trial functions satisfy the homogeneous lateral
boundary conditions. Satisfying these conditions,
however, does not guarantee that the approximation
space can represent the solution accurately.
The next section addresses this problem by constructing
a compact spatial basis adapted to the differential
operator and the prescribed data.
\section{Operator-adapted enrichment and compression}
\label{sec:methodcompact}

We now describe Steps 2 and 3 of BRACE-PDE, which determine
the spatial basis functions in \eqref{eq:overview-ansatz}.
Although the constructions in Section~\ref{sec:boundary}
ensure that the trial functions satisfy the boundary
conditions, they do not guarantee that these functions
can accurately represent the solution of a particular PDE.
In Step 2, we generate candidate spatial functions from the
prescribed data through shifted inverse actions of the
differential operator. In Step 3, we compress these functions
using both their values and their differential actions to
obtain a compact approximation space.

\subsection{Why the approximation space must depend on the operator}

Recall from the correction equation \eqref{eq:correction}
that the unknown correction satisfies
\[
    w_t+\Lop w=F,
    \qquad
    w(0,x)=w_0(x),
    \qquad
    w|_{\Sig}=0.
\]
An effective spatial approximation space should therefore
account for the initial correction $w_0$, the lifted forcing
$F$, and the spatial differential operator $\Lop$.

Consider a time-independent spatial operator $\Lop$ for
which $-\Lop$ generates a strongly continuous semigroup
on the spatial function space $X$.
For $w_0\in X$ and $F\in L^1(0,T;X)$, Duhamel's formula
gives the mild solution
\begin{equation}\label{eq:duhamel}
    w(t)
    =
    e^{-t\Lop}w_0
    +
    \int_0^t e^{-(t-s)\Lop}F(s)\,\mathrm ds.
\end{equation}
The first term describes the evolution of the initial
correction, while the integral describes the accumulated
effect of the forcing function.

As illustrated by the two-mode example in Section 2.4,
a space that accurately represents the prescribed data
may not adequately represent their evolution under
$e^{-t\Lop}$. Additional spatial directions may therefore
be needed.
Although Duhamel's formula provides a foundation for
exponential time differencing methods, we use it here
to motivate the construction of a spatial approximation
space rather than to discretize the time evolution
directly.

\paragraph{Shifted inverse actions}

Let $\xi$ denote a spatial input function obtained
from the initial correction or forcing function.
For a positive shift $\sigma$ such that
$\Lop+\sigma\Iop$ is invertible under homogeneous
Dirichlet conditions, consider the auxiliary problem
\begin{equation}\label{eq:shifted-auxiliary-problem}
    (\Lop+\sigma\Iop)q=\sigma\xi,
    \qquad q|_{\partial\Omega_d}=0,
\end{equation}
where $\Iop$ denotes the identity operator.
The solution of this stationary elliptic problem is
$q=R_\sigma\xi$, where
\begin{equation}\label{eq:resolvent}
    R_\sigma
    =
    \sigma(\Lop+\sigma\Iop)^{-1}
\end{equation}
is the normalized resolvent operator.
Suppose, for illustration, that $\Lop$ admits an
eigenfunction expansion with
$\Lop\phi_m=\lambda_m\phi_m$. For an input function
$\xi=\sum_m\xi_m\phi_m$, we have
\[
    R_\sigma\xi
    =
    \sum_m
    \frac{\sigma}{\lambda_m+\sigma}
    \xi_m\phi_m.
\]
The shifted inverse action modifies the relative
amplitudes of the spatial modes according to their
associated eigenvalues. Repeated applications generate
the candidate functions
\[
    R_\sigma\xi,\quad
    R_\sigma^2\xi,\quad
    \ldots,\quad
    R_\sigma^K\xi.
\]
These functions provide different combinations of
the spatial modes present in the prescribed input.
Their purpose is to enrich the approximation space
without first solving the original time-dependent PDE.

\paragraph{An alternative representation using the Cayley transform}

An alternative to repeated resolvent actions is obtained
through the Cayley transform
\[
    C_\sigma
    =
    (\Lop-\sigma\Iop)
    (\Lop+\sigma\Iop)^{-1}
    =
    \Iop-2R_\sigma.
\]
The corresponding candidate functions are
\[
    R_\sigma\xi,\quad
    C_\sigma R_\sigma\xi,\quad
    \ldots,\quad
    C_\sigma^{K-1}R_\sigma\xi.
\]
For a fixed shift $\sigma$, the two representations
generate the same space in exact arithmetic. Indeed,
\[
    C_\sigma^{k-1}R_\sigma\xi
    =
    \sum_{j=0}^{k-1}
    \binom{k-1}{j}
    (-2)^jR_\sigma^{j+1}\xi.
\]
Since this transformation is triangular with nonzero
diagonal coefficients,
\[
\begin{aligned}
    &\Span\{R_\sigma\xi,\ldots,R_\sigma^K\xi\}
     =
    \Span\{R_\sigma\xi,\ldots,
    C_\sigma^{K-1}R_\sigma\xi\}.
\end{aligned}
\]
Although the two representations have the same
approximation capacity at a fixed shift and number
of actions, their numerical conditioning, sensitivity
to inexact auxiliary solves and subsequent compression
may differ.

Repeated shifted inverse actions are closely related
to rational Krylov approximation \cite{guettel2013}.
The contribution of BRACE-PDE lies in combining these
actions with boundary-constrained approximation,
graph-norm compression and sequential space--time
residual recovery.

\paragraph{Connection with the time-dependent solution}

The relationship between shifted inverse actions and
the evolution operator in \eqref{eq:duhamel} can be
expressed through the following semigroup representations.

\begin{proposition}[Semigroup representations of shifted actions]
\label{prop:laplace}

Suppose that $-\Lop$ generates a strongly continuous
semigroup satisfying
\[
    \|e^{-s\Lop}\|\leq Me^{\omega s}.
\]
Let $\sigma>0$ with $\sigma>\omega$.
For $\xi\in X$ and $k\geq1$,
\begin{align}
    R_\sigma^k\xi
    &=
    \frac{\sigma^k}{(k-1)!}
    \int_0^\infty
    s^{k-1}e^{-\sigma s}
    e^{-s\Lop}\xi\,\mathrm ds,
    \label{eq:laplace-power}\\
    C_\sigma^{k-1}R_\sigma\xi
    &=
    \int_0^\infty
    \sigma e^{-\sigma s}
    L_{k-1}(2\sigma s)
    e^{-s\Lop}\xi\,\mathrm ds,
    \label{eq:laplace-cayley}
\end{align}
where
\[
    L_n(z)
    =
    \sum_{j=0}^{n}
    \binom{n}{j}\frac{(-z)^j}{j!}
\]
is the Laguerre polynomial. Both integrals converge
as Bochner integrals in $X$.

\end{proposition}

The proof is given in \ref{app:proof-prop-laplace}.

Proposition~\ref{prop:laplace} shows that the shifted
actions contain weighted information about the evolution
of the prescribed input under the spatial operator.
This provides a mathematical motivation for using
these functions to approximate the time-dependent
correction. It does not, however, guarantee that a
small number of shifted actions is sufficient for
every PDE.

\subsection{Working spaces and compression of the prescribed data}

We now describe a numerical construction of the
shifted inverse actions.
Let
\[
    \mathcal W_{m_0}
    =
    \Span\{\varphi_1,\ldots,\varphi_{m_0}\}
\]
be a finite-dimensional working space whose functions
satisfy
\[
    \varphi_j|_{\partial\Omega_d}=0,
    \qquad j=1,\ldots,m_0.
\]
The functions $\varphi_j$ are used to approximate
the auxiliary solutions and should be distinguished
from the final compressed basis functions $\psi_j$.

\paragraph{Scattered sampling of the working functions}

Let $\{x_i\}_{i=1}^{N}$ be spatial training points
in $\Omega_d$. Define the value and differential-action
matrices
\[
    (V_0)_{ij}=\varphi_j(x_i),
    \qquad
    (D_0)_{ij}=(\Lop\varphi_j)(x_i),
\]
where $V_0,D_0\in\mathbb R^{N\times m_0}$.
For positive spatial sampling weights $w_i$, define
\[
    W=\diag\left(
        \frac{w_1}{N},\ldots,\frac{w_N}{N}
    \right).
\]
The weights are chosen to approximate integration
with respect to the normalized spatial measure $\mu$.
These matrices are used to evaluate weighted
approximation errors and differential residuals
without requiring a full tensor grid.

\paragraph{Sampling the prescribed forcing function}

To construct input directions for the auxiliary
problems, we evaluate the lifted forcing function
$F$ at selected times. For example, we may use
Chebyshev-distributed times
\[
    \tau_\ell
    =
    \frac{T}{2}
    \left(
        1-\cos\frac{\pi\ell}{\ell_{\max}}
    \right),
    \qquad
    \ell=0,\ldots,\ell_{\max}.
\]
The spatial functions $F(\tau_\ell,\cdot)$ are
referred to as forcing snapshots. Their sampled
values form the matrix
\[
    S_{i\ell}=F(\tau_\ell,x_i).
\]
When $F=0$ and $w_0$ is nonzero, we instead form
$S$ from the sampled values of $w_0$.
More generally, both the initial correction and
forcing snapshots may be included when both are
nonzero.
All input directions are obtained from the prescribed
PDE data, not from snapshots of the unknown solution.

\paragraph{Compression of the prescribed data}

Forcing snapshots at different times may have similar
spatial profiles. To avoid solving separate auxiliary
problems for redundant directions, we compute the
thin singular value decomposition
\[
    W^{1/2}S=U_S\Sigma_S Z_S^\top.
\]
Retaining $k_s$ singular values above a prescribed
relative threshold, we define
\begin{equation}\label{eq:source-compression}
    S_c=S Z_{S,k_s}\Sigma_{S,k_s}^{-1},
\end{equation}
where $Z_{S,k_s}$ contains the retained right
singular vectors and $\Sigma_{S,k_s}$ contains
the corresponding positive singular values.
In exact arithmetic,
\[
    S_c^\top W S_c=\mathcal I_{k_s},
\]
where $\mathcal I_{k_s}$ is the identity matrix
of order $k_s$.
The columns of $S_c$ represent normalized,
linearly independent input directions in the
sampled space. The same linear combinations of
the original prescribed functions are used when
evaluating these directions at other spatial
locations.
We also project these directions onto the working
space by solving
\begin{equation}\label{eq:anchor-projection}
    B_0
    =
    \arg\min_B
    \left\|W^{1/2}(V_0B-S_c)\right\|_F^2,
\end{equation}
where $\|\cdot\|_F$ denotes the Frobenius norm.
The projected functions are retained as initial
candidates for the enriched approximation space.
When necessary, the working dictionary may first
be conditioned using the graph-based procedure
described below.

\subsection{Numerical solution of the shifted problems}
\label{sec:providers}

\paragraph{Sampled least-squares construction}

To approximate the solution of
\eqref{eq:shifted-auxiliary-problem}, we seek
\[
    q(x)=\sum_{j=1}^{m_0}b_j\varphi_j(x).
\]
The homogeneous boundary conditions are satisfied
automatically, and the sampled values and
differential actions of $q$ are represented by
$V_0b$ and $D_0b$, respectively.
For all compressed input directions simultaneously,
we solve
\begin{equation}\label{eq:shift-ls}
    B_1
    =
    \arg\min_B
    \left\|
        W^{1/2}
        \left[
            (D_0+\sigma V_0)B-\sigma S_c
        \right]
    \right\|_F^2.
\end{equation}
Each column of $B_1$ defines the coefficients of
an approximate first shifted inverse action.
The system is solved using a scaled singular
value decomposition of $W^{1/2}(D_0+\sigma V_0)$,
without forming the normal equations.

\paragraph{Repeated shifted inverse actions}

The outputs of the first shifted solves can serve
as inputs to subsequent auxiliary problems.
For repeated resolvent actions, we obtain
\[
    B_k
    =
    \arg\min_B
    \left\|
        W^{1/2}
        \left[
            (D_0+\sigma V_0)B
            -\sigma V_0 B_{k-1}
        \right]
    \right\|_F^2,
    \qquad k=2,\ldots,K.
\]
For the Cayley representation, the corresponding
recurrence is
\[
    B_k
    =
    \arg\min_B
    \left\|
        W^{1/2}
        \left[
            (D_0+\sigma V_0)B
            -(D_0-\sigma V_0)B_{k-1}
        \right]
    \right\|_F^2.
\]
For a fixed shift, the left-hand matrix remains
unchanged, allowing its factorization to be reused
for successive right-hand sides.

The projected input functions and the functions
obtained from the repeated actions form a collection
of boundary-admissible candidates
\(
    \{q_1,\ldots,q_m\}.
\)
The accuracy of the auxiliary solves is examined
by evaluating their shifted residuals at independent
spatial locations. These residuals provide numerical
diagnostics for the accuracy of the shifted actions,
but do not by themselves establish continuous
error bounds.

\paragraph{Alternative auxiliary solvers}

Sampled least squares provides one realization of
the shifted inverse actions. When the operator has
additional structure, alternative auxiliary solvers
may be more efficient.

For example, separated spatial factors or independent
coordinate blocks allow the semigroup representations
in Proposition~\ref{prop:laplace} to be used directly
when the corresponding semigroup actions are available.
Operators involving known ridge directions may instead
admit specialized working dictionaries and integration
procedures.
Although these implementations differ, their common
objective is to construct boundary-admissible
approximations of the shifted inverse actions.
They do not constitute a single general-purpose
high-dimensional elliptic solver.
The auxiliary solvers and numerical parameters used
in the experiments are given in
\ref{sec:provider-details}.

\subsection{Equilibration and graph-norm compression}

The enrichment procedure may generate many candidate
functions, some of which are nearly linearly dependent.
Our final task is to reduce this collection without
discarding directions that are important for the
PDE residual.
Compression based only on function values may discard
a function with a small $L^2$ norm but a significant
differential action. Since the correction equation
involves both quantities, we include both in the
compression procedure.

\paragraph{Graph norm}

Define the graph norm
\[
    \|v\|_{\mathcal G}^2
    =
    \|v\|_{L^2(\mu)}^2
    +
    \eta^2\|\Lop v\|_{L^2(\mu)}^2,
\]
where $\eta>0$ controls the relative weight assigned
to the differential action.
If $\Lop$ has units of inverse time, then $\eta$
has units of time.
For the candidate functions $\{q_1,\ldots,q_m\}$,
define
\[
    V_{ij}=q_j(x_i),
    \qquad
    D_{ij}=(\Lop q_j)(x_i),
\]
where $V,D\in\mathbb R^{N\times m}$.
These matrices describe the enriched candidates,
rather than the preliminary working dictionary.
For $v=\sum_{j=1}^{m}a_jq_j$, the sampled graph
norm satisfies
\[
    \|v\|_{\mathcal G,N}^2
    =
    \|W^{1/2}Va\|_2^2
    +
    \eta^2\|W^{1/2}Da\|_2^2.
\]
Introducing the stacked matrix
\begin{equation}\label{eq:graph-matrix}
    \mathsf X
    =
    \begin{bmatrix}
        W^{1/2}V\\
        \eta W^{1/2}D
    \end{bmatrix}
\end{equation}
gives
\[
    \|v\|_{\mathcal G,N}=\|\mathsf Xa\|_2.
\]
Compression of this matrix therefore accounts for
both the function values and their differential
actions.

\paragraph{Equilibration of candidate functions}

To prevent differences in the magnitudes of the
candidate functions from dominating the compression,
we define
\[
    s_j=\|\mathsf X_{:j}\|_2.
\]
Columns with negligible graph norm are discarded,
using the threshold $10^{-12}\max_j s_j$ in the
implementation. After discarding these columns
and relabeling the remaining candidates, we form
the equilibrated matrix
\[
    \mathsf X_e
    =
    \mathsf X\diag(s_j^{-1}).
\]

\paragraph{Construction of the final spatial basis}

Compute the thin singular value decomposition
\[
    \mathsf X_e=U\Sigma T^\top.
\]
Let $T_r$ and $\Sigma_r$ denote the retained right
singular vectors and positive singular values.
The retained rank $r$ is determined using a
numerical singular value threshold and, when
specified, an upper limit on the final dimension.
Define the transformation
\begin{equation}\label{eq:graphtransform}
    C=\diag(s_j^{-1})T_r\Sigma_r^{-1},
    \qquad
    V_r=VC,
    \qquad D_r=DC.
\end{equation}
The compressed spatial basis functions are
\begin{equation}\label{eq:final-spatial-basis}
    \psi_j(x)
    =
    \sum_{\ell=1}^{m}C_{\ell j}q_\ell(x),
    \qquad j=1,\ldots,r.
\end{equation}
Since the candidate functions satisfy homogeneous
Dirichlet conditions, their linear combinations
also satisfy
\(
    \psi_j|_{\partial\Omega_d}=0.
\)
Moreover, by linearity of $\Lop$,
\[
    (\Lop\psi_j)(x)
    =
    \sum_{\ell=1}^{m}
    C_{\ell j}(\Lop q_\ell)(x).
\]
The same transformation must therefore be applied
to both the value and differential-action matrices.
The construction gives $\mathsf XC=U_r$, so
\[
\begin{aligned}
    V_r^\top WV_r+\eta^2D_r^\top WD_r
    &=
    C^\top\mathsf X^\top\mathsf XC
    =
    \mathcal I_r.
\end{aligned}
\]
Hence, the compressed functions are orthonormal
with respect to the sampled graph inner product,
although they need not be orthonormal with respect
to the sampled value inner product alone.
When differential actions are evaluated numerically,
this identity holds for the assembled matrices.
It does not establish the accuracy of the underlying
numerical differential actions. Likewise, a small
retained rank does not by itself guarantee
approximation accuracy. These issues are examined
in Section~\ref{sec:enrichment-theory}.

\paragraph{Computational cost of basis construction}

Let $N$ denote the number of spatial assembly points,
$m_0$ the dimension of the working space, $n_t$
the number of input snapshots, and $m$ the number
of candidate functions before graph compression.
For tall matrices, the dense thin singular value
decompositions used in source compression, each
shifted factorization and final graph compression
have respective computational costs
\[
    O(Nn_t^2),
    \qquad
    O(Nm_0^2),
    \qquad
    O(Nm^2).
\]
These costs depend on the sampled working and
candidate spaces rather than on the size of a
full tensor discretization.

For repeated actions with a fixed shift, the
shifted factorization can be reused, although
each new right-hand side still incurs computational
work. The final compressed basis is constructed
once and reused on successive time intervals,
so graph compression is not repeated during
temporal recovery.
The total cost also includes data sampling,
differential-operator evaluations and the
construction of the preliminary working space.
Consequently, the computational advantage depends
on the sizes of the spaces required to achieve
the desired accuracy, and not solely on the
retained rank $r$.

\begin{algorithm}[htbp]
\caption{Operator-adapted spatial basis construction}
\label{alg:spatial-construction}
\begin{algorithmic}[1]

\Require Differential operator $\Lop$, correction data
$w_0$ and $F$, spatial assembly rule, admissible working
space, shifts $\{\sigma_\ell\}$, action depths,
graph weight $\eta$, rank cap $r_{\max}$ and tolerance
$\varepsilon_{\mathrm{svd}}$.

\Ensure Spatial basis $\{\psi_j\}_{j=1}^{r}$ and
matrices $V_r,D_r$.

\State Construct input directions from prescribed
initial and source data.

\State Compress sampled input directions to obtain
$S_c$, when applicable.

\State Initialize the candidate space with the
prescribed or projected anchor functions, when applicable.

\For{each selected shift $\sigma$}
    \For{each input direction $h$}

        \State Approximate the shifted problem
        $(\Lop+\sigma\Iop)q_1=\sigma h$.

        \State Append $q_1$ to the candidate space.

        \For{$k=2,\ldots,K_\sigma$}

            \State Compute the next resolvent or
            Cayley action using $q_{k-1}$.

            \State Append $q_k$ to the candidate space.

        \EndFor
    \EndFor
\EndFor

\State Evaluate the candidate value and differential-action
matrices $V$ and $D$.

\State Construct the sampled graph matrix
\[
    \mathsf X=
    \begin{bmatrix}
    W^{1/2}V\\
    \eta W^{1/2}D
    \end{bmatrix}.
\]

\State Discard negligible columns and equilibrate
the remaining columns.

\State Compute the thin SVD of the equilibrated matrix.

\State Determine $r$ using the specified tolerance
and the rank cap $r_{\max}$.

\State Construct the transformation $C$ using
\eqref{eq:graphtransform}.

\State Set $V_r=VC$ and $D_r=DC$ and construct
the corresponding spatial functions $\psi_j$.

\State \Return $\{\psi_j\}_{j=1}^{r},V_r,D_r$.

\end{algorithmic}
\end{algorithm}
\FloatBarrier

Algorithm~\ref{alg:spatial-construction} summarizes
the construction of the compact spatial approximation
space. The numerical realization of the shifted
actions depends on the available working dictionary
and the structure of the differential operator. Having constructed the compact spatial basis
$\{\psi_1,\ldots,\psi_r\}$, we now determine the
time-dependent coefficients in
\[
    w_h(t,x)=\sum_{j=1}^{r}c_j(t)\psi_j(x).
\]
The next section describes Step 4 of BRACE-PDE:
sequential space--time residual minimization.
\section{Sequential space--time residual minimization}
\label{sec:slabs}

Having constructed a compact spatial approximation space
in Steps 2 and 3, we now describe Step 4 of BRACE-PDE:
determining the time-dependent coefficients by minimizing
the PDE residual on successive time intervals.
Let
\[
    S_r=\Span\{\psi_1,\ldots,\psi_r\}
\]
denote the spatial approximation space constructed in
Section~\ref{sec:methodcompact}. Since each spatial
basis function satisfies homogeneous Dirichlet conditions,
the approximation
\[
    w_h(t,x)=\sum_{j=1}^{r}c_j(t)\psi_j(x)
\]
automatically satisfies the homogeneous lateral boundary
conditions. The remaining task is to determine the
coefficients $c_j(t)$ so that the correction equation
\eqref{eq:correction} is satisfied as accurately as possible.

\subsection{Temporal approximation on successive intervals}

Rather than determining the coefficient functions over
the entire time interval simultaneously, we divide
$[0,T]$ into a sequence of subintervals,
\(
    0=t_0<t_1<\cdots<t_{n_{\mathrm{slab}}}=T.
\)
Let
\(
    I_n=[t_n,t_{n+1}],
    \Delta t_n=t_{n+1}-t_n
\)
denote the $n$th interval and its length.
On each interval, we approximate the coefficient functions
using polynomials of degree $p_t$. To enforce continuity
between consecutive intervals, we introduce the shifted
Legendre basis
\[
    \theta_{k,n}(t)
    =
    P_k\left(
        \frac{2(t-t_n)}{\Delta t_n}-1
    \right)-(-1)^k,
    \qquad k=1,\ldots,p_t,
\]
where $P_k$ is the Legendre polynomial of degree $k$.
Since $P_k(-1)=(-1)^k$, these functions satisfy
$\theta_{k,n}(t_n)=0$. We therefore represent the
coefficient functions by
\[
    c_j(t)
    =
    c_{j,n}
    +
    \sum_{k=1}^{p_t}
    a_{jk,n}\theta_{k,n}(t),
\]
where $c_{j,n}$ is the known coefficient value at the
beginning of the interval and $a_{jk,n}$ are the unknowns.
The resulting approximation on $I_n$ is
\begin{equation}\label{eq:slab-expansion}
    w_h(t,x)
    =
    \sum_{j=1}^{r}\psi_j(x)
    \left[
        c_{j,n}
        +
        \sum_{k=1}^{p_t}
        a_{jk,n}\theta_{k,n}(t)
    \right].
\end{equation}
The left endpoint value is thus fixed independently
of the unknown coefficients $a_{jk,n}$.

\paragraph{Initial condition and continuity}

If $G$ satisfies the prescribed initial condition,
then $w_0=0$, and we set $c_{j,0}=0$ for all $j$.
Otherwise, the initial coefficient vector is obtained
by projecting $w_0$ onto the spatial space $S_r$:
\[
    \min_{\boldsymbol c_0}
    \left\|
        w_0-\sum_{j=1}^{r}c_{j,0}\psi_j
    \right\|_{L^2(\mu)}^2.
\]
Numerically, this projection is approximated using
the available weighted spatial quadrature.
After determining the coefficients on $I_n$, the
outgoing coefficient values are given by
\[
    c_{j,n+1}
    =
    c_{j,n}
    +
    \sum_{k=1}^{p_t}
    a_{jk,n}\theta_{k,n}(t_{n+1}).
\]
These values initialize the next interval.
The resulting approximation is continuous in time,
although its time derivative may be discontinuous
at the interval interfaces.

\subsection{Assembly and reduction of the residual system}

For $t\in I_n$, define the strong residual of the
correction equation by
\begin{equation}\label{eq:local-strong-residual}
    \mathcal R_n(t,x)
    =
    \partial_t w_h(t,x)
    +\Lop w_h(t,x)
    -F(t,x).
\end{equation}
Substituting \eqref{eq:slab-expansion} gives
\begin{equation}\label{eq:expanded-slab-residual}
\begin{aligned}
    \mathcal R_n(t,x)
    ={}&
    \sum_{j=1}^{r}\sum_{k=1}^{p_t}
    a_{jk,n}
    \bigl[
        \psi_j(x)\theta'_{k,n}(t)
        +(\Lop\psi_j)(x)\theta_{k,n}(t)
    \bigr]
    +
    \sum_{j=1}^{r}
    c_{j,n}(\Lop\psi_j)(x)
    -F(t,x).
\end{aligned}
\end{equation}
Since the incoming coefficients $c_{j,n}$ are known,
the residual is an affine function of the $rp_t$
unknown coefficients $a_{jk,n}$.

\paragraph{Sampled residual minimization}

Recall the spatial value and differential-action
matrices constructed in Section~\ref{sec:methodcompact}:
\[
    (V_r)_{ij}=\psi_j(x_i),
    \qquad
    (D_r)_{ij}=(\Lop\psi_j)(x_i),
\]
where $V_r,D_r\in\mathbb R^{N\times r}$.
Let $t_{n,\ell}$, $\ell=1,\ldots,n_q$, denote the
temporal quadrature nodes on $I_n$, with normalized
quadrature weights $\omega_\ell>0$.
The unknown coefficients are determined by
\begin{equation}\label{eq:slab-objective}
    \min_{\{a_{jk,n}\}}
    \sum_{\ell=1}^{n_q}
    \sum_{i=1}^{N}
    \frac{\omega_\ell w_i}{N}
    \left|
        \mathcal R_n(t_{n,\ell},x_i)
    \right|^2,
\end{equation}
where $w_i$ are the spatial sampling weights.
The objective approximates the squared residual
norm under the normalized space--time measure on
$I_n$. Multiplying the objective by $\Delta t_n$
gives the corresponding physical-time normalization
without changing its minimizers.

\paragraph{Matrix formulation}

Define the weighted temporal value and derivative
matrices by
\[
\begin{aligned}
    (T_t)_{\ell k}
    &=
    \sqrt{\omega_\ell}\,
    \theta_{k,n}(t_{n,\ell}),\\
    (D_t)_{\ell k}
    &=
    \sqrt{\omega_\ell}\,
    \theta'_{k,n}(t_{n,\ell}),
\end{aligned}
\]
where the derivative is taken with respect to
physical time:
\[
    \theta'_{k,n}(t)
    =
    \frac{2}{\Delta t_n}
    P_k'\left(
        \frac{2(t-t_n)}{\Delta t_n}-1
    \right).
\]
Let $\boldsymbol c_n$ denote the known incoming
coefficient vector, and let $\boldsymbol a_n$
collect the unknown coefficients $a_{jk,n}$ with
the spatial index varying first.
Using the spatial weight matrix $W$ defined in
Section~\ref{sec:methodcompact}, the residual
minimization problem becomes
\begin{equation}\label{eq:local-ls-system}
    \min_{\boldsymbol a_n}
    \|\mathsf A_n\boldsymbol a_n-\boldsymbol b_n\|_2^2,
\end{equation}
where
\begin{equation}\label{eq:local-residual-matrix}
    \mathsf A_n
    =
    D_t\otimes(W^{1/2}V_r)
    +
    T_t\otimes(W^{1/2}D_r).
\end{equation}
Here, $\otimes$ denotes the Kronecker product.
Writing the sampled forcing vector as
\[
    \boldsymbol F(t)
    =
    \begin{bmatrix}
        F(t,x_1)&\cdots&F(t,x_N)
    \end{bmatrix}^{\top},
\]
the block of $\boldsymbol b_n$ associated with
the temporal node $t_{n,\ell}$ is
\[
    \sqrt{\omega_\ell}\,W^{1/2}
    \left[
        \boldsymbol F(t_{n,\ell})
        -D_r\boldsymbol c_n
    \right].
\]
The matrix $\mathsf A_n$ has $Nn_q$ rows and
$rp_t$ columns.

\paragraph{QR reduction of the residual system}

Although graph compression reduces the number
of spatial basis functions, the residual matrix
may still contain many spatial rows.
To reduce its size, we compute an economic QR
factorization of the combined weighted spatial
matrices:
\begin{equation}\label{eq:residual-qr}
    W^{1/2}[V_r\ D_r]
    =
    Q[R_V\ R_D],
\end{equation}
where the columns of $Q$ are orthonormal.
Consequently,
\[
    W^{1/2}V_r=QR_V,
    \qquad
    W^{1/2}D_r=QR_D.
\]
Both weighted spatial matrices are thus represented
in a common space of dimension at most $\min(N,2r)$.
At a given time $t$, the weighted spatial residual
can be decomposed as
\[
\begin{aligned}
    &W^{1/2}
    \left[
        V_r\boldsymbol c'(t)
        +D_r\boldsymbol c(t)
        -\boldsymbol F(t)
    \right]
    =
    Q\left[
        R_V\boldsymbol c'(t)
        +R_D\boldsymbol c(t)
        -Q^\top W^{1/2}\boldsymbol F(t)
    \right]
    -
    (\mathcal I_N-QQ^\top)
    W^{1/2}\boldsymbol F(t).
\end{aligned}
\]
The two terms on the right-hand side are orthogonal,
and the second term is independent of the unknown
coefficients. Therefore, minimizing the norm of the
first term is equivalent to minimizing the full
weighted residual.

Applying this reduction at every temporal quadrature
node gives the reduced least-squares matrix
\begin{equation}\label{eq:reduced-residual-matrix}
    \widehat{\mathsf A}_n
    =
    D_t\otimes R_V
    +
    T_t\otimes R_D.
\end{equation}
The corresponding right-hand-side blocks are
\[
    \sqrt{\omega_\ell}
    \left[
        Q^\top W^{1/2}\boldsymbol F(t_{n,\ell})
        -R_D\boldsymbol c_n
    \right].
\]
The reduced system has at most
$n_q\min(N,2r)$ rows and $rp_t$ unknowns, while
preserving the minimizers of the original weighted
least-squares problem.

\paragraph{Numerical solution of the reduced system}

In the implementation, we use
\[
    n_q=\max(12,2p_t+2)
\]
Gauss--Legendre quadrature nodes per interval.
The reduced least-squares matrix is equilibrated
by column scaling and solved using a truncated
singular value decomposition with relative threshold
$10^{-12}$.
For a uniform time partition and a time-independent
spatial operator, the reduced matrix is identical
on every interval. Its factorization can therefore
be computed once and reused throughout temporal
recovery, with only the right-hand side changing.
The QR reduction preserves the original sampled
least-squares problem before numerical truncation.
It does not replace the independent evaluation
of the PDE residual at validation points.
Algorithm~\ref{alg:sequential-recovery}
summarizes the sequential residual minimization
procedure used to determine the time-dependent
coefficients. For nonuniform intervals,
the temporal matrices are updated according to the
interval length.
\begin{algorithm}[htbp]
\caption{Sequential space--time residual minimization}
\label{alg:sequential-recovery}
\begin{algorithmic}[1]

\Require Lifting function $G$, initial correction $w_0$,
forcing $F$, spatial basis $\{\psi_j\}_{j=1}^{r}$,
matrices $V_r,D_r$, weight matrix $W$,
time partition $\{t_n\}$ and temporal degree $p_t$.

\Ensure Numerical solution $u_h(t,x)$.

\If{$w_0=0$}
    \State Set $c_0=0$.
\Else
    \State Compute $c_0$ by weighted least-squares
    projection of $w_0$ onto the spatial basis.
\EndIf

\State Compute the economic QR factorization
\[
    W^{1/2}[V_r\ D_r]=Q[R_V\ R_D].
\]

\For{$n=0,\ldots,n_{\mathrm{slab}}-1$}

    \State Construct the shifted Legendre basis
    on $I_n=[t_n,t_{n+1}]$.

    \State Evaluate the temporal matrices $T_t,D_t$
    at the Gauss--Legendre quadrature nodes.

    \State Assemble the reduced residual matrix
    \[
        \widehat{\mathcal A}_n
        =D_t\otimes R_V+T_t\otimes R_D.
    \]

    \State Assemble the right-hand side using
    $F$ and the incoming coefficient vector $c_n$.

    \State Solve the reduced least-squares problem
    using column scaling and truncated SVD.

    \State Recover the coefficient functions
    \[
        c_j(t)=c_{j,n}+
        \sum_{k=1}^{p_t}a_{jk,n}\theta_{k,n}(t).
    \]

    \State Update the outgoing coefficients
    $c_{j,n+1}=c_j(t_{n+1})$.

\EndFor

\State Construct the numerical solution
\[
    u_h(t,x)=G(t,x)+
    \sum_{j=1}^{r}c_j(t)\psi_j(x).
\]

\State \Return $u_h$.

\end{algorithmic}
\end{algorithm}

\subsection{Computational cost of sequential recovery}

The cost of generating and compressing the spatial
basis was discussed in Section~\ref{sec:methodcompact}.
We now consider the additional cost of determining
the time-dependent coefficients.
After graph compression, the spatial matrices
$V_r$ and $D_r$ have $N$ rows and $r$ columns.
For a tall matrix, the QR factorization in
\eqref{eq:residual-qr} requires $O(Nr^2)$ operations.
The reduced residual matrix has at most
$n_q\min(N,2r)$ rows and $rp_t$ columns.
For a fixed temporal polynomial degree, its dense
factorization therefore requires at most cubic
work in $r$, with quadratic storage.
The retained spatial rank is consequently important
in controlling the cost of temporal recovery.

For a uniform time partition, the same factorization
is reused across all $n_{\mathrm{slab}}$ intervals.
The remaining work on each interval consists of
evaluating the forcing function, assembling the
right-hand side, solving the reduced system, and
updating the outgoing coefficient vector.
Different interval lengths may require additional
factorizations.
Although a compact spatial basis reduces the cost
of temporal recovery, the total computational
cost of BRACE-PDE must also include data sampling,
differential-action evaluations, auxiliary solves,
and graph-norm compression. We therefore distinguish
basis construction from temporal recovery when
reporting computational performance.
The method does not imply dimension-independent
complexity for arbitrary high-dimensional PDEs.

\subsection{Sampled Galerkin recovery}
\label{sec:sampled-galerkin}

For comparison with the proposed residual minimization,
we also consider a sampled Galerkin formulation.
Using the same spatial basis and sampling weights,
the coefficient system is
\[
    \boldsymbol c'(t)+\mathsf L_N\boldsymbol c(t)
    =\boldsymbol f_N(t),
\]
where
\[
    \mathsf L_N
    =(W^{1/2}V_r)^\dagger W^{1/2}D_r,
    \qquad
    \boldsymbol f_N
    =(W^{1/2}V_r)^\dagger W^{1/2}\boldsymbol F.
\]

If the operator-action matrix is perturbed from
$D_r$ to $D_r+E$, while the value matrix remains fixed,
then
\begin{equation}
\label{eq:projected-operator-perturbation}
    \|\Delta\mathsf L_N\|_2
    \le
    \frac{\|W^{1/2}E\|_2}
    {s_{\min}(W^{1/2}V_r)},
\end{equation}
assuming that $W^{1/2}V_r$ has full column rank.
For a fixed truncated pseudoinverse, the denominator
is replaced by the smallest retained singular value.

This estimate shows that errors in the numerical
operator actions may be amplified by an ill-conditioned
spatial value matrix. We integrate the resulting
coefficient system using the Crank--Nicolson method
and evaluate the solution by piecewise linear
interpolation in time. The corresponding amplification
matrix is
\[
    \left(\mathcal I_r+
    \frac{\Delta t}{2}\mathsf L_N\right)^{-1}
    \left(\mathcal I_r-
    \frac{\Delta t}{2}\mathsf L_N\right).
\]
Eigenvalues of $\mathsf L_N$ with negative real parts
can therefore lead to numerical instability.
For nonnormal matrices, finite-time amplification
may also occur even when the spectral radius of
the amplification matrix does not exceed one.
\section{Stability, error analysis and convergence}
\label{sec:continuoustheory}
The accuracy of BRACE-PDE depends on the lifting function,
the approximation properties of the spatial trial space,
the sampling rule, and the accuracy of the differential
actions used in residual minimization.

We first establish continuous stability estimates that
relate the solution error to the PDE residual and the
errors in the prescribed data. We then investigate the
conditions under which sampled residual minimization
provides a reliable approximation of the continuous
residual problem. Finally, we examine the effects of
inexact differential actions, auxiliary solves, and
graph-norm compression.
The proofs of the theoretical results are collected
in \ref{sec:proofs}.

\subsection{Continuous residual stability}
Let $X=L^2(\mu)$, where $\mu$ is the normalized spatial
measure introduced in Section~\ref{sec:model}.
Unless otherwise specified, $\|\cdot\|$ denotes the
norm in $X$, and integration in time is unnormalized.
Define the solution error and the true PDE residual by
\[
    e=u_h-u,
    \qquad
    \mathcal R_h=\Dop u_h-f.
\]
Since $u_h=G+w_h$ and $F=f-\Dop G$, we have
\[
    \mathcal R_h=\Dop w_h-F.
\]
Thus, the residual of the correction equation is also
the residual of the original PDE.

\paragraph{Energy stability with exact lateral data}
Suppose that the numerical solution satisfies the
prescribed lateral boundary conditions exactly.
The error then satisfies
\[
    \Dop e=\mathcal R_h,
    \qquad e|_{\Sig}=0.
\]
The initial error may be nonzero if the initial correction
has been projected onto a finite-dimensional spatial space.
Assume that
\[
    e\in L^2(I;H_0^1(\Omega_d)),
    \qquad
    e_t\in L^2(I;H^{-1}(\Omega_d)),
    \qquad
    \mathcal R_h\in L^2(I;X).
\]
These assumptions ensure that the error has a continuous
representative in $X$ and satisfies the energy identity.
The continuous slabwise approximation constructed in
Section~\ref{sec:slabs} is compatible with these assumptions
when its spatial functions have the required regularity.
Continuity at slab interfaces prevents additional jump
terms from appearing in the weak time derivative.
Define
\[
    c_-=\|\max(-c,0)\|_\infty,
    \qquad
    K_E=\frac{\|b\|_\infty^2}{\alpha}+2c_-+1,
\]
where $\alpha$ is the uniform ellipticity constant.
We measure the error using the energy norm
\begin{equation}\label{eq:energy-norm}
    \|e\|_{\mathcal E}^2
    =
    \sup_{0\leq t\leq T}\|e(t)\|^2
    +
    \alpha\int_0^T\|\nabla e(t)\|^2\,\mathrm dt.
\end{equation}

\begin{theorem}[Energy and contractive residual estimates]
\label{thm:energy}

Under the bounded coefficient and ellipticity assumptions
of Section~\ref{sec:model}, suppose that the error satisfies
the regularity assumptions above and that the numerical
solution has exact lateral boundary data. Then
\begin{equation}\label{eq:energylong}
    \|e\|_{\mathcal E}
    \leq
    \sqrt{2}e^{K_ET/2}
    \left(
        \|e(0)\|^2
        +
        \int_0^T\|\mathcal R_h(t)\|^2\,\mathrm dt
    \right)^{1/2}.
\end{equation}
If, additionally, $b$ is spatially in $W^{1,\infty}$ and
\(
    c-\frac12\nabla\cdot b\geq-\gamma, \gamma\geq0,
\)
then for $0\leq t_*\leq t\leq T$,
\begin{align}
    \|e(t)\|^2
    &\leq
    e^{(2\gamma+1)t}
    \left(
        \|e(0)\|^2
        +
        \int_0^t\|\mathcal R_h(s)\|^2\,\mathrm ds
    \right),
    \label{eq:gammaenergy}\\
    \|e(t)\|
    &\leq
    e^{\gamma(t-t_*)}\|e(t_*)\|
    +
    \int_{t_*}^{t}
    e^{\gamma(t-s)}
    \|\mathcal R_h(s)\|\,\mathrm ds.
    \label{eq:contractlong}
\end{align}
\end{theorem}
The proof is given in
\ref{app:proof-thm-energy}.

Theorem~\ref{thm:energy} separates the initial error
from the error generated by the residual during the
subsequent evolution. When
$c-\frac12\nabla\cdot b\geq0$, we may take $\gamma=0$
in \eqref{eq:contractlong}, so the residual contributes
additively over time without an exponential growth factor.
For the normalized space--time measure $\nu$,
\[
    \|\mathcal R_h\|_{L^2(I;X)}
    =
    \sqrt T\|\mathcal R_h\|_{L^2(\nu)}.
\]
Consequently, when the initial error is zero,
\[
    \|e\|_{\mathcal E}
    \leq
    \sqrt{2T}e^{K_ET/2}
    \|\mathcal R_h\|_{L^2(\nu)}.
\]
Under the contractive sign condition, we also obtain
\[
    \sup_{0\leq t\leq T}\|e(t)\|
    \leq
    T\|\mathcal R_h\|_{L^2(\nu)}.
\]
Although the latter bound has no explicit dependence
on the spatial dimension, the residual, trial-space
approximation properties and PDE coefficient bounds
may all depend on the dimension.

\paragraph{Approximate boundary lifts and nonzero trace defects}

When an approximate lifting function is used, a small
interior PDE residual alone is insufficient to establish
solution accuracy. The following estimates account
separately for the errors in the prescribed data.

\begin{proposition}[Pointwise residual and trace control]
\label{prop:sup}

Suppose that the comparison principle applies to
\eqref{eq:modelcompact} and that the error is continuous
on the closed space--time cylinder, with the regularity
required for comparison in its interior.
Define the maximum trace error by
\[
    \delta_{\mathrm{tr}}
    =
    \max\left\{
        \|u_h(0)-u_0\|_\infty,
        \|u_h|_{\Sig}-g\|_{L^\infty(\Sig)}
    \right\},
\]
and let
\(
    R_\infty=\|\mathcal R_h\|_{L^\infty(\Q)}.
\)
Then
\[
    \|u_h-u\|_{L^\infty(\Q)}
    \leq
    e^{c_-T}
    \left(\delta_{\mathrm{tr}}+TR_\infty\right).
\]

\end{proposition}

The proof is given in
\ref{app:proof-prop-sup}.

For a continuous slabwise approximation, the comparison
argument may also be applied successively on the time
slabs, provided the required comparison assumptions
hold on each slab.
Since our numerical experiments primarily use weighted
RMS errors, we also require an estimate involving the
$L^2$ norm of the interior residual.

\begin{proposition}[Spatial RMS with approximate trace]
\label{prop:rms}

Let $\delta_{\mathrm{tr}}$ be defined as in
Proposition~\ref{prop:sup}.
Suppose that the homogeneous problem
\[
    \Dop z=0,
    \qquad
    z(0,x)=u_h(0,x)-u_0(x),
    \qquad
    z|_{\Sig}=u_h|_{\Sig}-g
\]
admits a solution to which the comparison principle
applies.
Assume that $e-z$ belongs to the energy class of
Theorem~\ref{thm:energy} and that
$\mathcal R_h\in L^2(I;X)$. Then
\[
\begin{aligned}
    \sup_{0\leq t\leq T}\|e(t)\|
    \leq{}&
    e^{c_-T}\delta_{\mathrm{tr}}
    +
    \sqrt{2}e^{K_ET/2}
    \left(
        \int_0^T\|\mathcal R_h(t)\|^2\,\mathrm dt
    \right)^{1/2}.
\end{aligned}
\]
Under the additional contractive sign condition with
$\gamma=0$, the last term can be replaced by
\(
    \int_0^T\|\mathcal R_h(t)\|\,\mathrm dt.
\)
\end{proposition}

The proof is given in
\ref{app:proof-prop-rms}.

If the correction has zero lateral trace, the boundary
error is precisely the error of the lifting function.
Consequently, the pair-averaged lifting estimate
\eqref{eq:paireddefect} can be used directly to bound
the lateral contribution to $\delta_{\mathrm{tr}}$.
More generally, if the spatial basis functions satisfy
only approximate boundary conditions, with
\[
    \|\psi_j\|_{L^\infty(\partial\Omega_d)}
    \leq\epsilon_{\partial,j},
\]
then
\[
    \|u_h-g\|_{L^\infty(\Sig)}
    \leq
    \|G-g\|_{L^\infty(\Sig)}
    +
    \sum_{j=1}^{r}
    \|c_j\|_{L^\infty(0,T)}
    \epsilon_{\partial,j}.
\]
Thus, trace errors in individual basis functions may
be amplified by their time-dependent coefficients.
The bounds $\epsilon_{\partial,j}$ must hold on the
continuous boundary; finite boundary tests alone
do not establish such bounds.

\subsection{Sampling stability and residual norm equivalence}
\label{sec:norm-equivalence}

The preceding estimates relate the continuous PDE
residual to the solution error. Since BRACE-PDE
minimizes the residual at finitely many evaluation
points, we now identify conditions under which the
sampled norm adequately represents the continuous norm.

\paragraph{The augmented residual space}

Using the slabwise representation
\eqref{eq:slab-expansion}, define the incoming function
\[
    w_{\mathrm{in},n}(x)
    =
    \sum_{j=1}^{r}c_{j,n}\psi_j(x)
\]
and the variation space
\[
    V_n^0
    =
    \Span\{
        \psi_j(x)\theta_{k,n}(t):
        1\leq j\leq r,\;
        1\leq k\leq p_t
    \}.
\]
Every variation has zero lateral trace and vanishes
at the beginning of $I_n$. The affine correction
space on this interval is therefore
\[
    \mathcal A_n=w_{\mathrm{in},n}+V_n^0.
\]
If singular value truncation or another numerical
restriction reduces the feasible coefficient space,
we use the corresponding realized variation space.

For $v\in\mathcal A_n$, define the true residual
\[
    R(v)=\Dop v-F.
\]
Writing $v=w_{\mathrm{in},n}+v^0$, where $v^0\in V_n^0$,
gives
\[
    R(v)
    =
    \Dop v^0-(F-\Dop w_{\mathrm{in},n}).
\]
Consequently, all possible residuals belong to the
augmented residual space
\begin{equation}\label{eq:augmented-long}
    \mathcal Y_n
    =
    \Span\left(
        \Dop V_n^0,\,
        F-\Dop w_{\mathrm{in},n}
    \right).
\end{equation}
The additional forcing direction is essential:
controlling the norm only on $\Dop V_n^0$ does
not necessarily control the full PDE residual.

\paragraph{Sampled and continuous residual norms}

Let $z_{n,\ell}$ denote the space--time evaluation
points on $I_n$, with positive weights
$\omega_{n,\ell}$. Define
\[
    \|q\|_{N,n}^2
    =
    \sum_\ell
    \omega_{n,\ell}|q(z_{n,\ell})|^2,
    \qquad q\in\mathcal Y_n.
\]
We assume that pointwise evaluation is well defined
for the chosen function representatives.
The sampled and continuous norms must employ the
same temporal normalization. For the product rule
in Section~\ref{sec:slabs}, the physical-time weights
are
\[
    \omega_{n,i\ell}
    =
    \Delta t_n\frac{w_i}{N}\omega_\ell,
\]
where the temporal quadrature weights $\omega_\ell$
sum to one. Multiplication by $\Delta t_n$ does
not change the minimizers on a fixed interval.
We seek constants $0<m_n\leq M_n$ such that
\begin{equation}\label{eq:normeqlong}
    m_n\|q\|_{L^2(I_n;X)}^2
    \leq
    \|q\|_{N,n}^2
    \leq
    M_n\|q\|_{L^2(I_n;X)}^2,
    \qquad q\in\mathcal Y_n.
\end{equation}
When these inequalities hold, a small sampled
residual implies a small continuous residual.

\paragraph{Gram matrix characterization}

Let $\{y_j\}$ be a linearly independent basis of
$\mathcal Y_n$. Define the continuous and sampled
Gram matrices by
\[
\begin{aligned}
    \mathsf H_{ij}
    &=
    \langle y_i,y_j\rangle_{L^2(I_n;X)},\\
    (\mathsf H_N)_{ij}
    &=
    \sum_\ell
    \omega_{n,\ell}
    y_i(z_{n,\ell})y_j(z_{n,\ell}).
\end{aligned}
\]
For $q=\sum_j b_jy_j$, the continuous and sampled
squared norms are
\(
    \boldsymbol b^\top\mathsf H\boldsymbol b,
    \boldsymbol b^\top\mathsf H_N\boldsymbol b,
\)
respectively. Hence, \eqref{eq:normeqlong} is
equivalent to
\[
    m_n\Iop
    \preceq
    \mathsf H^{-1/2}
    \mathsf H_N
    \mathsf H^{-1/2}
    \preceq
    M_n\Iop.
\]
The best constants $m_n$ and $M_n$ are the smallest
and largest eigenvalues of this normalized Gram
matrix. A small condition number of the sampled
design matrix alone does not establish continuous
norm equivalence.

In practice, suppose that a positive definite
reference quadrature Gram matrix $\mathsf H_0$
satisfies
\[
    (1-\zeta)\mathsf H_0
    \preceq
    \mathsf H
    \preceq
    (1+\zeta)\mathsf H_0,
    \qquad 0\leq\zeta<1.
\]
If the normalized sampled Gram matrix
$\mathsf H_0^{-1/2}\mathsf H_N\mathsf H_0^{-1/2}$
has eigenvalues between $\lambda_->0$ and
$\lambda_+$, then valid constants in
\eqref{eq:normeqlong} are
\[
    m_n=\frac{\lambda_-}{1+\zeta},
    \qquad
    M_n=\frac{\lambda_+}{1-\zeta}.
\]
The low-dimensional verification study uses
high-order Gauss quadrature to approximate the
continuous Gram matrix. Unless $\zeta$ is
independently certified, the resulting constants
are empirical rather than rigorous continuous
bounds.

\begin{figure}[htbp]
    \centering
    \includegraphics[width=.65\linewidth]
        {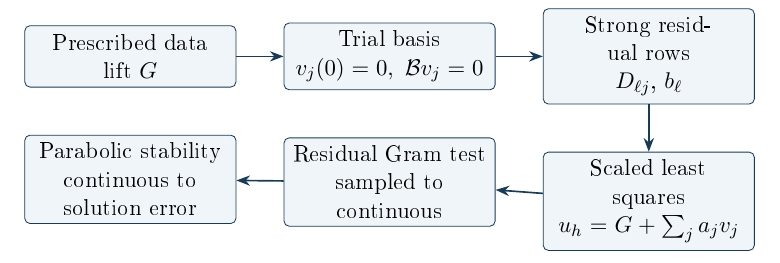}
    \caption{Residual minimization on one time interval
    and its connection to solution error estimation.
    Continuous stability and sampled norm equivalence
    are required to relate the numerical residual fit
    to the solution error.}
    \label{fig:method}
\end{figure}

For the normalized product rule and the same
unreduced coefficient representation used in
Section~\ref{sec:slabs}, the physically weighted
design and right-hand side are
\[
    \mathsf A_n^{\mathrm{phys}}
    =
    \sqrt{\Delta t_n}\mathsf A_n,
    \qquad
    \boldsymbol b_n^{\mathrm{phys}}
    =
    \sqrt{\Delta t_n}\boldsymbol b_n.
\]
The normalized and physical-time formulations
therefore have the same minimizers.
Figure~\ref{fig:method} illustrates the connection
between the sampled residual fit, norm equivalence
and continuous stability.

\paragraph{A probabilistic condition for sampling stability}

The following result provides a sufficient sampling
condition for a fixed finite-dimensional residual
space. The result draws on stability estimates for randomized
and weighted least-squares approximation
\cite{cohen2013,cohenmigliorati} and matrix
concentration inequalities \cite{tropp}.

\begin{theorem}[Leverage sampling of the augmented residual space]
\label{thm:leverage}

Let $\mathcal Y$ be a fixed finite-dimensional
function space of dimension $m_{\mathrm{res}}\geq1$,
with a basis
$\zeta_1,\ldots,\zeta_{m_{\mathrm{res}}}$
orthonormal with respect to a normalized reference
measure $\nu_n$, which may be continuous or defined
by a fixed discrete quadrature.
Define the leverage sampling density by
\[
    p_{\mathrm{lev}}(z)
    =
    \frac{1}{m_{\mathrm{res}}}
    \sum_{j=1}^{m_{\mathrm{res}}}|\zeta_j(z)|^2.
\]
Take $N_{\mathrm{res}}$ independent samples $z_\ell$
from $p_{\mathrm{lev}}\,\mathrm d\nu_n$, with weights
\(
    \omega_\ell
    =
    \frac{1}{
        N_{\mathrm{res}}p_{\mathrm{lev}}(z_\ell)
    }.
\)
For $0<\epsilon,\delta<1$, if
\[
    N_{\mathrm{res}}
    \geq
    \frac{3m_{\mathrm{res}}}{\epsilon^2}
    \log\left(
        \frac{2m_{\mathrm{res}}}{\delta}
    \right),
\]
then, with probability at least $1-\delta$,
the following inequalities hold simultaneously
for every $q\in\mathcal Y$:
\[
\begin{aligned}
    (1-\epsilon)\|q\|_{L^2(\nu_n)}^2
    &\leq
    \sum_{\ell=1}^{N_{\mathrm{res}}}
    \omega_\ell|q(z_\ell)|^2
    \leq
    (1+\epsilon)\|q\|_{L^2(\nu_n)}^2.
\end{aligned}
\]

\end{theorem}

The proof is given in
\ref{app:proof-thm-leverage}.

For residual minimization on $I_n$, the relevant
space is the augmented residual space $\mathcal Y_n$,
rather than the spatial trial space $S_r$ alone.
For the normalized continuous measure
\[
    \mathrm d\nu_n
    =
    \frac{1}{\Delta t_n}\,
    \mathrm dt\,\mathrm d\mu,
\]
multiplying both squared norms by $\Delta t_n$
gives the physical-time convention in
\eqref{eq:normeqlong}.
Theorem~\ref{thm:leverage} provides a sufficient
sampling condition, not a description of the
sampling rules used in all our experiments.
Exact leverage densities may be expensive to
construct, and the mixture sampling and scrambled
Sobol rules considered here do not generally follow
the independent leverage sampling law.

For a discrete reference quadrature, the theorem
controls the quadrature norm rather than the
continuous norm. For adaptively constructed spaces,
it may be applied conditionally using fresh fitting
samples independent of the space construction.
It does not apply automatically when the same
samples are used to construct and fit the space.

\subsection{Error estimates and convergence}
\label{sec:operator-perturbation}

The preceding sampling estimates concern the true
PDE residual. In practice, numerical differentiation,
approximate operator actions and forcing interpolation
may introduce errors into the residual minimization
problem.

\paragraph{Inexact differential actions and forcing values}

Suppose that the implemented action of a spatial
basis function satisfies
\[
    \widehat\Lop\psi_j
    =
    \Lop\psi_j+\delta_j,
\]
where $\delta_j$ is the differential-action error.
Let $\widehat F$ denote the implemented forcing
function.
For an approximation
\[
    v(t,x)=\sum_{j=1}^{r}c_j(t)\psi_j(x),
\]
the true and implemented residuals are
\[
    R(v)=\Dop v-F,
    \qquad
    \widehat R(v)
    =
    \partial_t v+\widehat\Lop v-\widehat F.
\]
Their difference is
\begin{equation}\label{eq:residual-perturbation}
    \widehat R(v)-R(v)
    =
    \sum_{j=1}^{r}c_j(t)\delta_j
    +(F-\widehat F).
\end{equation}
The differential-action contribution satisfies
\begin{equation}\label{eq:actionerrlong}
    \left\|
        \sum_{j=1}^{r}c_j\delta_j
    \right\|_{L^2(I_n;X)}
    \leq
    \sum_{j=1}^{r}
    \|c_j\|_{L^2(I_n)}\|\delta_j\|.
\end{equation}
At the spatial evaluation points, define
$\Delta_{ij}=\delta_j(x_i)$.
The implemented differential-action matrix satisfies
\[
    D_r=D_r^{\mathrm{true}}+\Delta,
\]
and the squared sampled spatial norm of the
differential-action error is
\[
    \boldsymbol c(t)^\top
    \Delta^\top W\Delta
    \boldsymbol c(t).
\]
These relations show that the effect of numerical
differentiation errors depends not only on the
accuracy of the individual differential actions,
but also on the coefficients multiplying them.

\paragraph{Conditional quasi-optimality on one time interval}

We now combine the residual perturbation estimate
with the sampling stability condition
\eqref{eq:normeqlong}.

\begin{theorem}[Conditional slab quasi-optimality with inexact actions]
\label{thm:inexactslab}

For the realized affine correction space $\mathcal A_n$,
assume that \eqref{eq:normeqlong} holds on the true
augmented residual space $\mathcal Y_n$, with $m_n>0$.
For each $v\in\mathcal A_n$, define
\[
    d_n(v)=\|\widehat R(v)-R(v)\|_{N,n}.
\]
Suppose that $w_h\in\mathcal A_n$ satisfies
\[
    \|\widehat R(w_h)\|_{N,n}
    \leq
    \inf_{v\in\mathcal A_n}
    \|\widehat R(v)\|_{N,n}
    +\varepsilon_n,
\]
where $\varepsilon_n\geq0$ is the algebraic
minimization tolerance.
Then, for every $v\in\mathcal A_n$,
\begin{equation}\label{eq:inexactslablong}
\begin{aligned}
    \|R(w_h)\|_{L^2(I_n;X)}
    \leq{}&
    \sqrt{\frac{M_n}{m_n}}
    \|R(v)\|_{L^2(I_n;X)}
    +
    \frac{
        d_n(w_h)+d_n(v)+\varepsilon_n
    }{\sqrt{m_n}}.
\end{aligned}
\end{equation}
In particular, for exact differential actions,
forcing values and residual minimization,
\[
    \|R(w_h)\|_{L^2(I_n;X)}
    \leq
    \sqrt{\frac{M_n}{m_n}}
    \inf_{v\in\mathcal A_n}
    \|R(v)\|_{L^2(I_n;X)}.
\]

\end{theorem}

The proof is given in
\ref{app:proof-thm-inexactslab}.

The theorem identifies three factors controlling
residual recovery: the approximation properties of
the realized trial space, the quality of sampling,
and the accuracy of the implemented residual.
The comparison is conditional on the prescribed
incoming value on $I_n$; every comparison function
must satisfy the same incoming value as $w_h$.

\paragraph{One-slab approximation with exact lifting}

For the global space--time construction used in
our low-dimensional verification study, the same
argument gives a direct solution error estimate.

\begin{theorem}[One-slab global discrete residual approximation]
\label{thm:globaldiscrete}
Let the initial and lateral lifting be exact, and
let $V_h\subset\ker\mathcal T$ be the homogeneous
space--time trial space used to construct
$u_h=G+w_h$, where $w_h\in V_h$.
Define
\[
    \mathcal Y=\Span(\Dop V_h,F).
\]
Suppose that the squared sampled norm satisfies
\[
    A_s\|q\|_{L^2(\nu)}^2
    \leq
    \|q\|_N^2
    \leq
    B_s\|q\|_{L^2(\nu)}^2,
    \qquad q\in\mathcal Y,
\]
where $0<A_s\leq B_s$ and $\nu$ is the normalized
space--time measure.
Assume that the differential actions are exact,
the sampled right-hand side differs from the
prescribed right-hand side by at most $\eta_F$
in the normalized weighted Euclidean norm, and
the computed residual norm is within
$\varepsilon_{\mathrm{alg}}$ of its feasible
minimum. Then
\[
\begin{aligned}
    \|u-u_h\|_{\mathcal E}
    \leq
    \sqrt{2T}e^{K_ET/2}
    \Bigg[
        &\sqrt{\frac{B_s}{A_s}}
        \inf_{v\in V_h}
        \|F-\Dop v\|_{L^2(\nu)}
        +
        \frac{
            2\eta_F+\varepsilon_{\mathrm{alg}}
        }{\sqrt{A_s}}
    \Bigg].
\end{aligned}
\]
If the contractive sign condition holds with
$\gamma=0$, the same bracket multiplied by $T$
bounds $\sup_{0\leq t\leq T}\|u-u_h\|$.

\end{theorem}

The proof is given in
\ref{app:proof-thm-globaldiscrete}.

\paragraph{Global error propagation and convergence}

For the sequential approximation, we combine the
local quasi-optimality estimates with the continuous
energy stability estimate to obtain a bound over
the complete time interval.

\begin{corollary}[Global energy stability and joint refinement]
\label{cor:refinement}

Let $u_h=G+w_h$ be a continuous slabwise approximation
with exact lateral boundary data, satisfying the
assumptions of Theorems~\ref{thm:energy} and
\ref{thm:inexactslab} on the relevant intervals.
For each $I_n$, choose a feasible comparison function
$v_n\in\mathcal A_n$ and define
\[
\begin{aligned}
    \mathfrak B_n
    ={}&
    \sqrt{\frac{M_n}{m_n}}
    \|R(v_n)\|_{L^2(I_n;X)}
    +
    \frac{
        d_n(w_h)+d_n(v_n)+\varepsilon_n
    }{\sqrt{m_n}}.
\end{aligned}
\]
Then
\begin{equation}\label{eq:global-long}
    \|u_h-u\|_{\mathcal E}
    \leq
    \sqrt{2}e^{K_ET/2}
    \left(
        \|e(0)\|^2+\sum_n\mathfrak B_n^2
    \right)^{1/2}.
\end{equation}
For a sequence of refined approximations with
uniformly bounded PDE stability constants,
if the initial projection error tends to zero and
\(
    \sum_n\mathfrak B_n^2\longrightarrow0,
\)
then the numerical solution converges in the
energy norm.
Sufficient conditions include uniform boundedness
of $M_n/m_n$, feasible comparison functions satisfying
\[
    \sum_n
    \|R(v_n)\|_{L^2(I_n;X)}^2
    \longrightarrow0,
\]
and
\[
    \sum_n
    \frac{
        [d_n(w_h)+d_n(v_n)+\varepsilon_n]^2
    }{m_n}
    \longrightarrow0.
\]

\end{corollary}

The proof is given in
\ref{app:proof-cor-refinement}.

Under the contractive sign condition with $\gamma=0$,
\eqref{eq:contractlong} gives the sharper local estimate
\[
\begin{aligned}
    \|e(t_{n+1})\|
    &\leq
    \|e(t_n)\|
    +
    \sqrt{\Delta t_n}
    \|R(w_h)\|_{L^2(I_n;X)}
    \leq
    \|e(t_n)\|
    +
    \sqrt{\Delta t_n}\,\mathfrak B_n.
\end{aligned}
\]
This separates the inherited error from the additional
error generated on the current interval.
Summing the contributions and applying the
Cauchy--Schwarz inequality gives
\[
    \sup_{0\leq t\leq T}\|e(t)\|
    \leq
    \|e(0)\|
    +
    \sqrt T
    \left(\sum_n\mathfrak B_n^2\right)^{1/2}.
\]
For $\gamma>0$, the exponential factors in
\eqref{eq:contractlong} must be retained.

These convergence estimates are conditional on
the realized affine spaces. A comparison trajectory
that does not agree with the computed incoming
value is not automatically feasible.
The results therefore do not establish a global
best approximation over an unconstrained
space--time dictionary.

\paragraph{Approximation requirements for convergence}

The preceding estimates require the approximation
space, sampling rule and differential actions to
be sufficiently accurate.
For example, in the global space--time construction,
suppose that the exact correction can be written as
\[
    u-G=t\chi p,
\]
where $p$ is sufficiently smooth.
Tensor-product Bernstein polynomials can approximate
$p$ together with the required derivatives
\cite{bernstein}. The product rule established in
Section~\ref{sec:boundary} then transfers this
approximation to the PDE residual norm.

This example establishes a sufficient approximation
condition, but not a dimension-independent
convergence rate, since full tensor-product
polynomial spaces grow exponentially with dimension.
The purpose of operator adaptation and graph-norm
compression is to construct smaller spaces that
retain the approximation properties needed for
accurate residual recovery. We now examine the
errors introduced in constructing these spaces.

\subsection{Accuracy of the auxiliary solves and graph compression}
\label{sec:enrichment-theory}

The preceding estimates concern the accuracy of the
numerical solution for a given approximation space.
In BRACE-PDE, however, the spatial approximation space
is itself constructed numerically through shifted inverse
actions and graph-norm compression.
Two additional sources of approximation error must
therefore be considered. First, the auxiliary shifted
problems are solved only approximately, and their
errors may accumulate under repeated operator actions.
Second, the compression procedure removes directions
from the collection of candidate functions, which may
affect the accuracy of the resulting approximation.

We examine these two effects separately. Throughout
this subsection, $\|\cdot\|$ denotes the norm in the
spatial Hilbert space $X$, unless otherwise specified.
The resulting estimates describe the effects of
inexact auxiliary actions and graph truncation.
They do not establish that an arbitrary high-dimensional
solution can be represented accurately in a prescribed
low-dimensional space.

\paragraph{Accuracy of a single shifted inverse action}
Recall that a candidate spatial function is generated
from an input direction $\xi$ by solving
\[
    (\Lop+\sigma\mathcal I)q=\sigma\xi.
\]
In practice, this auxiliary problem is solved
approximately in a finite-dimensional working space.
The following proposition quantifies the effect of
the resulting auxiliary residual on both the function
and its differential action.

\begin{proposition}[Positive self-adjoint single-shift estimate]
\label{prop:single-shift}
Suppose that $\Lop$ is self-adjoint with spectrum
bounded below by $\lambda_0\geq0$.
For $\sigma>0$, let
\[
    q=R_\sigma\xi
    =
    \sigma(\Lop+\sigma\mathcal I)^{-1}\xi.
\]
Then
\[
    \|q\|
    \leq
    \frac{\sigma}{\lambda_0+\sigma}\|\xi\|,
    \qquad
    \|\Lop q\|\leq\sigma\|\xi\|.
\]
Suppose that an approximate auxiliary solution
$\widetilde q\in D(\Lop)$ satisfies
\[
    (\Lop+\sigma\mathcal I)\widetilde q
    =
    \sigma\xi+\rho,
\]
where $\rho$ is the auxiliary residual defect.
Then the error $e_q=\widetilde q-q$ satisfies
\[
    \|e_q\|
    \leq
    \frac{\|\rho\|}{\lambda_0+\sigma},
    \qquad
    \|\Lop e_q\|\leq\|\rho\|.
\]
Furthermore, for a scalar temporal coefficient
function $a\in H^1(I)$,
\[
\begin{aligned}
    \|\Dop(ae_q)\|_{L^2(I;X)}
    \leq
    \left(
        \frac{\|a'\|_{L^2(I)}}{\lambda_0+\sigma}
        +
        \|a\|_{L^2(I)}
    \right)\|\rho\|.
\end{aligned}
\]
\end{proposition}

The proof is given in
\ref{app:proof-prop-single-shift}.

The proposition shows that the auxiliary residual
controls both the error in the generated spatial
function and the error in its differential action.
The latter is particularly important in our method,
since the PDE residual depends on $\Lop q$ as well
as on the function $q$ itself. The final inequality
connects the accuracy of the auxiliary solve directly
to its contribution to the space--time residual.

\paragraph{Accuracy of repeated shifted inverse actions}
In the enrichment procedure described in
Section~\ref{sec:methodcompact}, an auxiliary solution
may be used as the input for another shifted problem.
Consequently, errors introduced in earlier auxiliary
solves may affect subsequent candidate functions.
We now examine how these errors propagate under
repeated applications of the normalized resolvent
$R_\sigma$.

\begin{proposition}[Inexact repeated inverse actions]
\label{prop:repeated-actions}

Let $\Lop$ be a closed operator on a Hilbert space
$X$, and suppose that $-\sigma$ belongs to its
resolvent set, with $\sigma>0$. Define
\[
    \kappa
    =
    \|(\Lop+\sigma\mathcal I)^{-1}\|.
\]
Starting from an input function $q_0=\xi$, let the
exact repeated inverse actions be defined by
\[
    q_j
    =
    R_\sigma q_{j-1}
    =
    \sigma(\Lop+\sigma\mathcal I)^{-1}q_{j-1}.
\]
Suppose that the numerical approximations
$\widetilde q_j\in D(\Lop)$ satisfy
\[
    (\Lop+\sigma\mathcal I)\widetilde q_j
    =
    \sigma\widetilde q_{j-1}+\rho_j,
\]
where $\rho_j$ denotes the residual defect of the
$j$th auxiliary solve.
For $e_j=\widetilde q_j-q_j$, we have
\begin{align*}
    \|e_j\|
    &\leq
    (\sigma\kappa)^j\|e_0\|
    +
    \kappa
    \sum_{\ell=1}^{j}
    (\sigma\kappa)^{j-\ell}\|\rho_\ell\|,\\
    \|\Lop e_j\|
    &\leq
    \sigma\|e_{j-1}-e_j\|+\|\rho_j\|.
\end{align*}
\end{proposition}

The proof is given in
\ref{app:proof-prop-repeated-actions}.

The first term in the error bound describes the
propagation of the error in the initial input
function. The summation describes the accumulated
effects of residual defects introduced by the
successive auxiliary solves.
For distinct shifts $\sigma_j$, define
\[
    \kappa_j
    =
    \|(\Lop+\sigma_j\mathcal I)^{-1}\|,
    \qquad
    \beta_j=\sigma_j\kappa_j.
\]
Applying the corresponding one-step estimate
successively gives
\[
\begin{aligned}
    \|e_j\|
    \leq{}&
    \left(\prod_{i=1}^{j}\beta_i\right)\|e_0\|
    +
    \sum_{\ell=1}^{j}
    \kappa_\ell\|\rho_\ell\|
    \prod_{i=\ell+1}^{j}\beta_i,
\end{aligned}
\]
where an empty product is interpreted as one.
Even when the normalized resolvent is nonexpansive,
the errors introduced by successive auxiliary
solves may accumulate. For example, when
$\sigma\kappa\leq1$, we obtain the simpler estimate
\[
    \|e_j\|
    \leq
    \|e_0\|
    +
    \kappa\sum_{\ell=1}^{j}\|\rho_\ell\|.
\]
Thus, increasing the number of shifted actions may
enrich the approximation space, but it also introduces
additional numerical errors that must be controlled.

\paragraph{Accuracy of repeated Cayley actions}
The Cayley representation introduced in
Section~\ref{sec:methodcompact} provides an alternative
way to generate candidate functions from shifted
auxiliary solves.
The following corollary describes the propagation
of errors under repeated Cayley actions.

\begin{corollary}[Inexact Cayley actions]
\label{cor:cayley-actions}

Under the resolvent assumptions of
Proposition~\ref{prop:repeated-actions}, let
$q_0,\widetilde q_0\in D(\Lop)$ and define
\[
    q_j=C_\sigma q_{j-1},
\]
where
\[
    C_\sigma
    =
    (\Lop-\sigma\mathcal I)
    (\Lop+\sigma\mathcal I)^{-1}.
\]
Suppose that the numerical approximations
$\widetilde q_j\in D(\Lop)$ satisfy
\[
    (\Lop+\sigma\mathcal I)\widetilde q_j
    =
    (\Lop-\sigma\mathcal I)\widetilde q_{j-1}
    +\rho_j.
\]
For $e_j=\widetilde q_j-q_j$, $j\geq1$, we have
\begin{align*}
    \|e_j\|
    &\leq
    \|C_\sigma\|^j\|e_0\|
    +
    \kappa\sum_{\ell=1}^{j}
    \|C_\sigma\|^{j-\ell}\|\rho_\ell\|,\\
    \|\Lop(e_j-e_{j-1})\|
    &\leq
    \sigma\|e_j+e_{j-1}\|+\|\rho_j\|.
\end{align*}
If $\Lop$ is accretive, then
\(
    \|C_\sigma\|\leq1.
\)
\end{corollary}

The proof is given in
\ref{app:proof-cor-cayley-actions}.

For the Cayley candidate functions used in our
enrichment procedure, the starting function is
$q_0=R_\sigma\xi$. The error in its numerical
approximation can be estimated from the residual
of the initial shifted inverse action.
The corollary shows that the propagation of
subsequent auxiliary errors depends on the norm
of the Cayley transform. In the absence of
accretivity, its contractivity cannot be assumed.
These estimates involve the true auxiliary
residual defects in the spatial function space.
A small sampled training residual does not
automatically establish that the corresponding
continuous residual is small. This is why the
auxiliary residuals are also evaluated at
independent spatial locations in our numerical
investigation.

\paragraph{Effect of graph-norm compression}
The repeated auxiliary actions generate a collection
of boundary-admissible candidate functions
$\{q_1,\ldots,q_m\}$. As described in
Section~\ref{sec:methodcompact}, these functions are
equilibrated and compressed using the sampled
graph norm.
Recall that the graph matrix is
\[
    \mathsf X
    =
    \begin{bmatrix}
        W^{1/2}V\\
        \eta W^{1/2}D
    \end{bmatrix},
\]
where $V$ and $D$ contain the sampled candidate
values and their differential actions.
After removing candidates with negligible graph
norm, let
\[
    s_j=\|\mathsf X_{:j}\|_2
\]
denote the column norms for the remaining candidates.
The equilibrated functions are
\(
    q_j^{\mathrm e}=\frac{q_j}{s_j}.
\)
The corresponding sampled graph matrix is
\(
    \mathsf X_e
    =
    \mathsf X\diag(s_j^{-1}).
\)
Suppose that the singular value decomposition of
$\mathsf X_e$ is given by
\[
    \mathsf X_e=U\Sigma T^\top.
\]
Let $T_r$ contain the retained right singular
vectors, and define the orthogonal projection
\[
    \Pi_r=T_rT_r^\top.
\]
The following result quantifies the effect of
discarding the remaining directions on the
space--time residual.

\begin{proposition}[Graph truncation and residual consistency]
\label{prop:graph-truncation}
Let $X=L^2(\mu)$ and let
$\{q_1^{\mathrm e},\ldots,q_m^{\mathrm e}\}$
be the equilibrated boundary-admissible candidates,
with $q_j^{\mathrm e}\in D(\Lop)$.
Assume that the entries of the differential-action
block of $\mathsf X_e$ are obtained from the actual
operator actions of the equilibrated functions.
Suppose that the sampled graph norm satisfies
the lower norm-equivalence bound
\[
    a_g
    \left(
        \|v\|^2+\eta^2\|\Lop v\|^2
    \right)
    \leq
    \|v\|_N^2+\eta^2\|\Lop v\|_N^2,
\]
for every function
\(
    v\in
    \Span\{
        q_1^{\mathrm e},\ldots,q_m^{\mathrm e}
    \},
\)
where $a_g>0$, $\eta>0$, and $\|\cdot\|_N$ is
the weighted sampled spatial norm.
Consider a candidate-space approximation on a
time interval $I_n$,
\[
    w_{\mathrm{cand}}(t,x)
    =
    \sum_{j=1}^{m}a_j(t)q_j^{\mathrm e}(x),
\]
where
$\boldsymbol a\in H^1(I_n;\mathbb R^m)$.
Let
\[
    w_{\mathrm{comp}}(t,x)
    =
    \sum_{j=1}^{m}
    [\Pi_r\boldsymbol a(t)]_j
    q_j^{\mathrm e}(x)
\]
denote its projection onto the compressed spatial
space, and define the truncation error
\[
\begin{aligned}
    \delta w
    &=
    w_{\mathrm{cand}}-w_{\mathrm{comp}}
    =
    \sum_{j=1}^{m}
    [(\mathcal I_m-\Pi_r)\boldsymbol a]_j
    q_j^{\mathrm e}.
\end{aligned}
\]
Then
\[
\begin{aligned}
    \|\Dop\delta w\|_{L^2(I_n;X)}
    \leq
    a_g^{-1/2}\gamma_{r+1}
    \left(
        \|\boldsymbol a'\|_{L^2(I_n)}
        +
        \eta^{-1}\|\boldsymbol a\|_{L^2(I_n)}
    \right),
\end{aligned}
\]
where $\gamma_{r+1}$ is the first discarded singular
value of $\mathsf X_e$. It is taken to be zero
when the discarded singular spectrum is empty
or consists only of zeros.
\end{proposition}

The proof is given in
\ref{app:proof-prop-graph-truncation}.

Proposition~\ref{prop:graph-truncation} shows that
the contribution of graph truncation to the PDE
residual depends on three quantities: the first
discarded singular value, the sampled-to-continuous
graph norm equivalence, and the magnitudes of the
candidate-space coefficient functions and their
time derivatives.
Thus, a small discarded singular value alone
does not guarantee that the compressed spatial
space provides a sufficiently accurate approximation.
The original candidate space must have adequate
approximation power, and the sampled graph norm
must represent the continuous graph norm reliably.

When the differential-action matrix is evaluated
approximately, additional operator-action errors
must also be accounted for. The sampled matrix
should not be regarded as an exact representation
of the continuous graph norm without justification.
At the beginning of a time interval, the same
argument gives
\[
    \|\delta w(t_n)\|
    \leq
    a_g^{-1/2}\gamma_{r+1}
    \|\boldsymbol a(t_n)\|.
\]
This estimate describes the change in the incoming
value caused by graph truncation.
Since the temporal recovery imposes the incoming
coefficient values at the beginning of each
interval, a direct projection onto the compressed
space need not preserve an arbitrary incoming
function exactly. Any approximation comparison
with the constrained slab minimizer must therefore
use a feasible function with the same prescribed
incoming value.

Together, the preceding estimates identify how
inexact auxiliary actions and graph truncation can
affect the residual of the numerical solution.
They also clarify why the generation of an effective
candidate space, the accuracy of the differential
actions, and the quality of spatial sampling must
all be considered in the numerical assessment
of BRACE-PDE.
\section{Numerical verification}
\label{sec:verify}

Before investigating the performance of BRACE-PDE for
high-dimensional PDEs, we verify several components
of the boundary-aware residual formulation in settings
where independent numerical evaluation is relatively
inexpensive.
The verification studies examine four questions:
the accuracy and computational cost of boundary lifting,
the relationship between the PDE residual and the
solution error, the effect of sampling on residual
stability, and the approximation properties of different
trial dictionaries.

These experiments use the global boundary-constrained
space--time construction introduced in
Section~\ref{sec:boundary}, without operator-adapted
enrichment or sequential time recovery.
This allows us to examine the individual components
of the residual approximation before introducing
the full BRACE-PDE algorithm.
Additional experimental definitions, quadrature rules,
sampling parameters and results are provided in
\ref{sec:verification-details}.

\subsection{Boundary-lifting accuracy and cost}

We first compare the exact lifting construction in
Theorem~\ref{thm:exactlift} with the pair-averaged
approximation introduced in
Section~\ref{sec:boundary}.
Consider the compatible initial and lateral boundary
data on $\Omega_d=(-1,1)^d$ and $0\leq t\leq1$,
\[
    u_0(x)
    =
    1+\frac{1}{d}\sum_{i=1}^{d}x_i,
\]
and
\[
    g(t,x)
    =
    u_0(x)
    +
    t\sum_{\{i,j\}\in\mathcal P}x_i^2x_j^2,
    \qquad x\in\partial\Omega_d,
\]
where
\[
    \mathcal P
    =
    \left\{
        \{i,i+d/2\}:i=1,\ldots,d/2
    \right\},
\]
and $d$ is even.
The corresponding boundary discrepancy is
\[
    h(t,x)
    =
    t\sum_{\{i,j\}\in\mathcal P}x_i^2x_j^2.
\]
The product interactions in these data allow us to
examine the boundary error introduced when only
selected coordinate pairs are used in the extension.
For the $m=d/2$ selected pairs, the mixed derivatives
appearing in Proposition~\ref{prop:pairdefect}
satisfy
\[
    \partial_i^2\partial_j^2h=4t,
    \qquad \{i,j\}\in\mathcal P.
\]
Since each coordinate belongs to exactly one selected
pair, the analytical boundary-error bound becomes
\[
    \|g-\widetilde G\|_{L^\infty(\Sig)}
    \leq
    \frac{m-1}{m}
    =
    1-\frac{2}{d}.
\]

\begin{table}[htbp]
\centering
\small
\setlength{\tabcolsep}{5pt}
\renewcommand{\arraystretch}{1.12}

\caption{Comparison of exact and pair-averaged lifting for
boundary data with mixed coordinate interactions.
Query counts are per evaluation point.
The analytical bound for the exact extension is zero.}
\label{tab:num-lifts}

\begin{tabular}{@{}r rr rrr@{}}
\toprule
& \multicolumn{2}{c}{Exact extension}
& \multicolumn{3}{c}{Pair-averaged extension} \\
\cmidrule(lr){2-3}
\cmidrule(lr){4-6}
$d$ & Queries & Observed defect
& Queries & Observed defect & Bound \\
\midrule
2 & 8
  & $2.220\times10^{-16}$
  & 8
  & $2.220\times10^{-16}$ & 0 \\
4 & 80
  & $1.332\times10^{-15}$
  & 16
  & $4.874\times10^{-1}$ & 0.500 \\
6 & 728
  & $1.421\times10^{-14}$
  & 24
  & $6.301\times10^{-1}$ & 0.667 \\
8 & 6,560
  & $8.90\times10^{-14}$\textsuperscript{$\dagger$}
  & 32
  & $6.454\times10^{-1}$ & 0.750 \\
\bottomrule
\end{tabular}

\par\smallskip
\begin{minipage}{0.95\linewidth}
\footnotesize
\textsuperscript{$\dagger$}
Result obtained from a separate independent verification.
\end{minipage}
\end{table}
Table~\ref{tab:num-lifts} compares the largest observed
lateral discrepancy, evaluated using 512 test points
per face, with this analytical bound.
The query counts follow from the exact and approximate
lifting constructions developed in Section~\ref{sec:boundary}.
The exact extension reproduces the prescribed boundary
values to numerical roundoff in the reported tests.
In contrast, although pair averaging substantially
reduces the number of queries, its observed boundary
error becomes significant for the interacting data.
In eight dimensions, the approximate extension requires
only 32 queries per point, but its observed discrepancy
is approximately $0.65$.

These results illustrate the limitation established in
Proposition~\ref{prop:pairdefect}: reducing the number
of boundary queries does not necessarily preserve
boundary accuracy.
The complete independent lifting recheck is provided
in \ref{sec:verification-details} and the
supplementary material.
For the high-dimensional PDE experiments, we therefore
use supplied lifting functions satisfying the prescribed
lateral data or homogeneous lateral boundary conditions.
This avoids introducing additional boundary errors into
the assessment of operator-adapted approximation.

\subsection{Residual stability and approximation in two dimensions}

We next investigate the relationship between the PDE
residual, approximation properties of the trial space,
and solution error, as established in
Theorem~\ref{thm:energy}.
Consider the diffusion--reaction equation
\begin{equation}\label{eq:verification-pde}
\begin{aligned}
    u_t-\Delta u+u
    &=f_q,
    &&(x,y)\in\Omega_2,\quad 0<t<1,\\
    u(t,x,y)
    &=e^{-t}(1+x^2+y^2),
    &&(x,y)\in\partial\Omega_2,\\
    u(0,x,y)
    &=1+x^2+y^2,
    &&(x,y)\in\overline{\Omega}_2,
\end{aligned}
\end{equation}
where $\Omega_2=(-1,1)^2$.
We use the exact lifting function
\[
    G(t,x,y)=e^{-t}(1+x^2+y^2)
\]
and the boundary mask
\[
    \chi(x,y)=(1-x^2)(1-y^2).
\]
The manufactured solution is constructed as
\[
    u_q(t,x,y)
    =
    G(t,x,y)+t\chi(x,y)q(t,x,y),
\]
with the prescribed forcing
\[
    f_q
    =
    (\partial_t-\Delta+1)u_q.
\]
We consider two choices of the function $q$:
\[
\begin{aligned}
    q_{\mathrm{poly}}(t,x,y)
    &=1-t,\\
    q_{\mathrm{smooth}}(t,x,y)
    &=e^{0.3t}
    \sin\left(\frac{\pi x}{2}\right)
    \cos\left(\frac{\pi y}{2}\right).
\end{aligned}
\]
The first provides a polynomial reproduction test,
while the second requires approximation of a
nonpolynomial smooth function.
Following \eqref{eq:space-time-trial}, we construct
the homogeneous trial space
\[
    V_h
    =
    \Span\left\{
        t\chi(x,y)t^kx^iy^j:
        0\leq k\leq p_t,\;
        i+j\leq p_s
    \right\}.
\]
Here, $p_t$ and $p_s$ denote the temporal polynomial
degree before multiplication by $t$ and the total
spatial polynomial degree before multiplication by
$\chi$, respectively.
The number of trial coefficients is
\(
    M=(p_t+1)\binom{p_s+2}{2}.
\)
The coefficients are determined by weighted residual
minimization using an order-12 tensor Gauss quadrature
rule. Independent higher-order quadrature and 201
time slices are used to estimate the residual norm
and energy error.

For this PDE, $A=\mathcal I_2$, $b=0$, $c=1$ and
$\alpha=1$, giving $K_E=1$.
Since the lifting function is exact, the initial
and lateral errors vanish. The energy estimate
\eqref{eq:energylong} therefore gives
\[
    \|e\|_{\mathcal E}
    \leq
    C_E\|\mathcal R_h\|_{L^2(I;X)},
    \qquad
    C_E=\sqrt{2}e^{1/2}.
\]
Let $R_M$ and $E_M$ denote the independently estimated
residual norm and energy error, respectively.
Table~\ref{tab:num-energy} compares these quantities
with the predicted residual-based error bound.

\begin{table}[htbp]
    \centering
    \small
    \setlength{\tabcolsep}{4pt}
    \renewcommand{\arraystretch}{1.12}
    \caption{Residual-to-energy stability verification for
    polynomial trial spaces. Here $R_M$ and $E_M$ are the
    independently estimated residual norm and energy error,
    respectively, with $C_E=\sqrt{2}e^{1/2}$ and
    $\eta_M=E_M/(C_ER_M)$. The theoretical criterion is
    $\eta_M\leq1$. Ratios are omitted for errors at
    numerical roundoff.}
    \label{tab:num-energy}
    \begin{tabular}{@{}lrrrrrrr@{}}
        \toprule
        Test & $p_t$ & $p_s$ & $M$
        & $R_M$ & $E_M$ & $C_ER_M$ & $\eta_M$\\
        \midrule
        Polynomial & 0 & 0 & 1
        & $5.588\times10^{-1}$
        & $1.739\times10^{-1}$
        & $1.303\times10^{0}$
        & $0.1335$\\

        Polynomial & 1 & 0 & 2
        & $1.047\times10^{-15}$
        & $4.148\times10^{-16}$
        & $2.441\times10^{-15}$
        & --\\

        Polynomial & 3 & 3 & 40
        & $1.049\times10^{-14}$
        & $2.299\times10^{-15}$
        & $2.446\times10^{-14}$
        & --\\

        Smooth & 0 & 0 & 1
        & $2.850\times10^{0}$
        & $6.977\times10^{-1}$
        & $6.645\times10^{0}$
        & $0.1050$\\

        Smooth & 1 & 0 & 2
        & $2.850\times10^{0}$
        & $6.977\times10^{-1}$
        & $6.645\times10^{0}$
        & $0.1050$\\

        Smooth & 3 & 3 & 40
        & $3.091\times10^{-1}$
        & $3.688\times10^{-2}$
        & $7.208\times10^{-1}$
        & $0.0512$\\
        \bottomrule
    \end{tabular}
\end{table}

The polynomial correction belongs to the trial space
as soon as $(p_t,p_s)=(1,0)$, and both the residual
and solution error decrease to numerical roundoff.
For the smooth solution, increasing the trial-space
dimension reduces both the residual and the energy
error.
All reported estimates are consistent with the
residual-based stability bound. These are numerical
estimates of the continuous norms rather than
rigorously certified error bounds.
The results also illustrate the role of spatial
approximation: increasing the temporal degree alone
from $p_t=0$ to $p_t=1$, while keeping $p_s=0$,
does not improve the approximation of the smooth
solution in this experiment.

\subsection{Sampling stability and joint refinement}

The preceding experiment uses sufficiently accurate
quadrature to examine the approximation properties
of the trial space.
We now investigate how the choice and number of
sample points affect residual minimization.
As discussed in Section~\ref{sec:norm-equivalence},
full column rank of the sampled least-squares
matrix does not guarantee that the sampled norm
adequately represents the continuous residual norm.

\paragraph{Sampling stability for a fixed trial space}

We fix the polynomial trial space for the smooth
test problem at $M=30$ and compare four sampling
strategies:
\begin{enumerate}\itemsep -0.1mm
    \item[(1)] uniform independent and identically
    distributed (IID) sampling;
    \item[(2)] scrambled Sobol sampling;
    \item[(3)] cell-weighted IID sampling;
    \item[(4)] Gauss-leverage sampling.
\end{enumerate}
The corresponding augmented residual space
\(
    \mathcal Y=\Span(\Dop V_h,F)
\)
has dimension 31. Using a high-order Gauss quadrature
to construct the reference Gram matrix $\mathsf H_0$,
we require
\[
    0.5\mathcal I
    \preceq
    \mathsf H_0^{-1/2}
    \mathsf H_N
    \mathsf H_0^{-1/2}
    \preceq
    1.5\mathcal I.
\]
This is the numerical Gram stability criterion
used in the experiment.
Each sample size is tested using 64 randomized
replicates.

\begin{figure}[htbp]
    \centering
    \includegraphics[width=.90\linewidth]
        {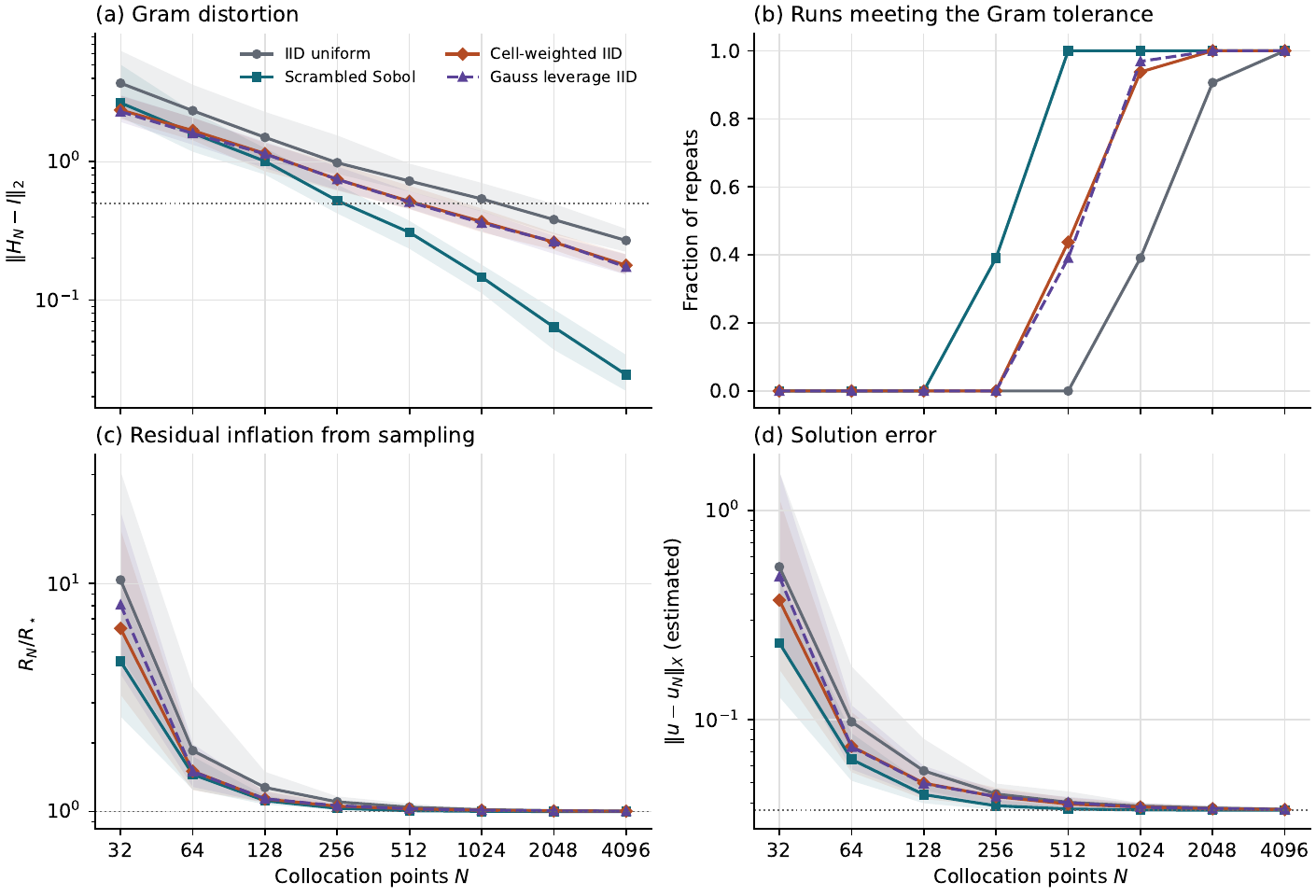}
    \caption{Comparison of four sampling strategies
    for a fixed trial space with $M=30$:
    (a) Gram distortion;
    (b) observed frequency of satisfying the Gram criterion;
    (c) residual relative to the reference minimum;
    and (d) energy error.
    Curves show medians, except in panel~(b), which shows
    observed fractions. Shaded bands represent the
    10th--90th percentiles.
    Dotted lines indicate the distortion tolerance and
    the corresponding reference values.}
    \label{fig:sampling-stability-fixed-space}
\end{figure}

At $N=32$, the uniform IID fits have full column
rank, but their median estimated continuous
residual is $10.37$ times the reference minimum.
At $N=512$, all 64 scrambled Sobol fits satisfy
the Gram criterion, with a median residual ratio
of $1.009$.
Figure~\ref{fig:sampling-stability-fixed-space}
shows the behavior of the four sampling strategies.
The results show that sampling stability depends
on both the number and distribution of the
evaluation points.

Theorem~\ref{thm:leverage} provides a probabilistic
sampling condition for the discrete reference
measure used in Gauss-leverage sampling.
The observed effectiveness of scrambled Sobol
sampling in this experiment is an empirical
result rather than a consequence of that theorem.

\paragraph{Joint refinement of the trial space and sampling rule}

Increasing the dimension of the trial space can
improve approximation accuracy, but may also
require additional sampling points to maintain
residual stability.
We consider polynomial trial spaces of dimensions
$M=30$, 63 and 108. For each space, let $R_\star$
denote the reference residual minimum and $E_\star$
the energy error of the corresponding
residual-minimizing fit.
Table~\ref{tab:coupled-refinement} reports empirical
sample-count thresholds for near-reference
accuracy and for satisfaction of the Gram
stability criterion. The detailed accuracy
and replicate-success criteria are given in
\ref{sec:verification-details}. As the trial-space dimension increases, the
reference residual and energy error decrease,
while the number of sample points needed to
maintain Gram stability generally increases.
For $M=108$ and $N=2048$, all 64 scrambled
Sobol fits attain the accuracy target, although
only 30 satisfy the Gram criterion.
This distinction is important: the Gram condition
controls every direction in the augmented residual
space, whereas the observed solution error
concerns only the particular fitted function.
These results support the joint-refinement
conditions in Corollary~\ref{cor:refinement}.
Enlarging the approximation space alone does
not ensure accurate residual recovery unless
the sampling rule also adequately resolves
that space.
\begin{table}[htbp]
    \centering
    \small
    \setlength{\tabcolsep}{4pt}
    \renewcommand{\arraystretch}{1.12}
    \caption{Empirical sample-count thresholds for
    near-reference accuracy and Gram stability.
    The quantities $R_\star$ and $E_\star$ denote
    the residual norm and energy error of the
    reference residual-minimizing fit in each
    trial space.}
    \label{tab:coupled-refinement}
    \begin{tabular}{@{}rccrrrr@{}}
        \toprule
        & & &
        \multicolumn{2}{c}{Uniform IID}
        & \multicolumn{2}{c}{Scrambled Sobol}\\
        \cmidrule(lr){4-5}
        \cmidrule(lr){6-7}
        $M$ & $R_\star$ & $E_\star$
        & Accuracy & Gram
        & Accuracy & Gram\\
        \midrule
        30
        & $3.093\times10^{-1}$
        & $3.690\times10^{-2}$
        & 2,048 & 4,096
        & 512 & 512\\

        63
        & $2.552\times10^{-2}$
        & $2.418\times10^{-3}$
        & 4,096 & 16,384
        & 1,024 & 2,048\\

        108
        & $1.178\times10^{-3}$
        & $9.732\times10^{-5}$
        & 4,096 & 32,768
        & 2,048 & 4,096\\
        \bottomrule
    \end{tabular}
\end{table}

\subsection{Choice of trial dictionary}
Finally, we examine the effect of the trial
dictionary on approximation accuracy.
For the smooth manufactured solution considered
above, we compare polynomial dictionaries,
cubic polyharmonic spline (PHS) dictionaries~\cite{wendland2005},
and polynomial-enriched PHS dictionaries.
All three constructions use the same boundary
mask and the same prescribed number of
approximation coefficients.
Table~\ref{tab:num-phs} presents the resulting
energy errors for three trial-space sizes.
For this smooth manufactured solution, the
polynomial dictionary provides the most accurate
approximation among the three tested constructions.
This does not imply that polynomials are generally
more accurate than radial basis functions.
The performance of the PHS dictionaries also
depends on center placement and coordinate scaling.
The degree-refinement and center-design procedures
are described in \ref{sec:verification-details}.
The original scripts for the sampling stability,
coupled refinement and dictionary comparison
experiments are included in the accompanying
repository. Independent reruns reproduce the
reported numerical results to the specified
numerical tolerances.

\begin{table}[htbp]
    \centering
    \small
    \setlength{\tabcolsep}{5pt}
    \renewcommand{\arraystretch}{1.12}
    \caption{Energy errors for different trial
    dictionaries at equal trial-space sizes.
    The PHS results are medians over three
    center designs.}
    \label{tab:num-phs}
    \begin{tabular}{@{}rccc@{}}
        \toprule
        $M$
        & Polynomial
        & Cubic PHS
        & Enriched PHS\\
        \midrule
        30
        & $3.690\times10^{-2}$
        & $6.559\times10^{-2}$
        & $7.117\times10^{-2}$\\

        63
        & $2.418\times10^{-3}$
        & $2.913\times10^{-2}$
        & $2.708\times10^{-2}$\\

        108
        & $9.732\times10^{-5}$
        & $1.606\times10^{-2}$
        & $1.622\times10^{-2}$\\
        \bottomrule
    \end{tabular}
\end{table}

Taken together, the verification studies illustrate
the importance of accurate boundary lifting,
residual stability, adequate sampling and the
approximation properties of the trial dictionary.
The requirements for satisfying the boundary
conditions, representing the solution and
accurately minimizing its residual are distinct.
In the following section, we investigate whether
the operator-adapted enrichment and compression
procedures developed in Section~\ref{sec:methodcompact}
can construct sufficiently accurate compact
spatial approximation spaces for high-dimensional
parabolic equations.

\FloatBarrier
\section{High-dimensional numerical experiments}
\label{sec:highdim}
Having verified the boundary-constrained residual formulation
in Section~\ref{sec:verify}, we now investigate the performance
of BRACE-PDE on nine high-dimensional linear parabolic
benchmark problems. Table~\ref{tab:benchmark-overview}
summarizes the governing equations, prescribed data and
principal numerical challenges.
The benchmarks range from classical diffusion equations
to heterogeneous transport--diffusion--reaction equations
with overlapping coordinate interactions. They allow us
to examine when operator-adapted enrichment improves
the spatial approximation and when simpler constructions
are already sufficient.
We first describe the comparison methods and experimental
protocol, followed by the individual benchmark definitions
and their numerical results.
\begin{table}[htbp]
    \centering
    \small
    \setlength{\tabcolsep}{4pt}
    \renewcommand{\arraystretch}{1.2}

    \caption{Overview of the nine benchmark problems.
    IC and BC denote initial and Dirichlet boundary
    conditions, respectively. All problems are posed
    on $\Omega_d=(-1,1)^d$ with $T=1$.}
    \label{tab:benchmark-overview}

    \resizebox{\linewidth}{!}{%
    \begin{tabular}{@{}lllll@{}}
        \toprule
        Benchmark
        & Type of PDE
        & IC
        & BC
        & Main numerical challenge\\
        \midrule

        B1
        & Heat equation
        & Smooth, nonzero
        & Homogeneous
        & Multimode decay\\

        B2
        & Forced reaction--diffusion
        & Smooth, nonzero
        & Homogeneous
        & Oscillatory forcing\\

        B3
        & Correlated diffusion with drift
        & Smooth, nonzero
        & Nonhomogeneous
        & Mixed derivatives and lifting\\

        B4
        & Multicomponent reaction--diffusion
        & Zero
        & Homogeneous
        & Triple-coordinate interactions\\\hline

        B5
        & Heat equation
        & Nonsmooth
        & Homogeneous
        & Initial projection and smoothing\\

        B6
        & Absorbing advection--diffusion
        & Localized product
        & Homogeneous
        & Transport and absorption\\

        B7
        & Heterogeneous anisotropic diffusion
        & Zero
        & Homogeneous
        & Variable diffusion and ridge structure\\

        B8
        & Correlated block Fokker--Planck
        & Gaussian product
        & Nonhomogeneous
        & Correlated density evolution\\

        B9
        & Coupled transport--diffusion--reaction
        & Zero
        & Homogeneous
        & Overlapping coordinate interactions\\

        \bottomrule
    \end{tabular}%
    }
\end{table}
All benchmarks are posed on $\Omega_d=(-1,1)^d$ with $T=1$.
We retain the space--time notation $\Q=(0,T)\times\Omega_d$ and $\Sig=(0,T)\times\partial\Omega_d$.
The governing equation is $\Dop u=u_t+\Lop u=f$,
and the numerical approximation is $u_h=G+w_h$,
where the lifted forcing is $F=f-\Dop G$ and the initial
correction is $w_0=u_0-G(0,\cdot)$.
All methods have access to the prescribed PDE data; the reference
solution is reserved for validation and the identified diagnostics.

\paragraph{Comparison spaces and temporal recovery}
We compare the original restricted structured dictionary, the
earlier union of source-informed and operator-adapted functions
(SI--OA), and three constructions of shifted directions:
S uses one inverse action per shift, MS uses more distinct
shifts with one action at each, and R uses repeated inverse
actions. A numerical suffix denotes the requested rank cap,
not the attained rank. The SI--OA comparator is described in~\ref{sec:legacy-spaces}. The structured comparator is
not a full tensor-product discretization. All entries of
Table~\ref{tab:brace8} use strong residual recovery, as described
in Section~\ref{sec:slabs}. For the separate recovery comparisons,
we fix the spatial basis and also apply sampled Galerkin
projection with Crank--Nicolson time integration
(Section~\ref{sec:sampled-galerkin}). This distinguishes the
effects of spatial construction from those of temporal recovery.

\paragraph{Error measures}
Let $x_i^v$ be independent spatial validation points with
weights $\omega_i^v$, and $t_j$ the temporal validation nodes with
weights $\gamma_j$. The reported relative space--time RMS error is
\begin{equation}\label{eq:hd-rms}
    E_{\rm rel}
    =
    \frac{
        \left(\sum_{ij}\omega_i^v\gamma_j
        |u_h(t_j,x_i^v)-u(t_j,x_i^v)|^2\right)^{1/2}
    }{
        \left(\sum_{ij}\omega_i^v\gamma_j
        |u(t_j,x_i^v)|^2\right)^{1/2}
    }.
\end{equation}
Here $u$ denotes the reference solution, evaluated analytically
or through an independently constructed reference approximation.
The weights target the normalized space--time measure $\nu$.
We also report the relative lift-only error
$E_{\rm lift}=\|u-G\|_{L^2(\nu)}/\|u\|_{L^2(\nu)}$
and, when the denominator is nonzero, the correction-relative error
$E_{\rm corr}=\|u_h-u\|_{L^2(\nu)}/\|u-G\|_{L^2(\nu)}$,
estimated by independent validation quadrature. These additional
measures distinguish accurate correction recovery from a small
correction relative to the full solution. The empirical errors
are not certified energy-norm bounds of Theorem~\ref{thm:energy}.

\subsection*{Numerical settings}

Table~\ref{tab:simulation-parameters} summarizes the
principal numerical parameters used in the main
high-dimensional experiments. The spatial assembly
and validation rules are constructed independently.
For B7, the operator-adapted basis is constructed
using deterministic conditional-moment integration
rather than ordinary scattered spatial sampling.
All main BRACE-PDE experiments for B1--B8 use
temporal polynomial degree $p_t=8$ and 32 time
intervals. The time partition is uniform, except
for the enriched approximations of B5, for which
a quadratically graded partition is used to resolve
the reduced regularity near the initial time.

\begin{table}[htbp]
\centering
\small
\setlength{\tabcolsep}{5pt}
\renewcommand{\arraystretch}{1.15}
\caption{Numerical parameters for the principal
high-dimensional experiments.}
\label{tab:simulation-parameters}

\begin{tabular}{@{}llrrccc@{}}
\toprule
Benchmark & Dimension
& Training & Validation
& $p_t$ & Slabs & Rank cap \\
\midrule
B1--B5 & 8       & 2048 & 4096 & 8 & 32 & 32, 64 \\
B1--B5 & 16, 32  & 4096 & 4096 & 8 & 32 & 32, 64 \\
B6     & 8       & 8192 & 8192 & 8 & 32 & 32, 64 \\
B7     & 8       & $*$  & 4096 & 8 & 32 & 32, 64 \\
B8     & 8       & 4096 & 8192 & 8 & 32 & 32, 64 \\
B6, B8 & 32, 50, 100
                 & 4096 & 4096 & 8 & 32 & 32, 64 \\
B7     & 32, 50, 100
                 & $*$  & 4096 & 8 & 32 & 32, 64 \\
B9     & 8, 16   & 4096 & 4096 & 6 & 16 & 64 \\
B9 refinement & 8, 16
                 & 8192 & 8192 & 6 & 16 & 64 \\
\bottomrule
\end{tabular}

\medskip
\begin{minipage}{0.95\linewidth}
\footnotesize
$*$ Deterministic conditional-moment assembly using
512 midpoint nodes per coordinate. The randomized
fixed-sine and SI--OA comparisons for B7 use 4096
training points in eight dimensions.
Rank caps refer to the enriched spaces, not the
full fixed-dictionary or direct Galerkin controls.
\end{minipage}
\end{table}

For B1--B8, the randomized experiments use seeds
314, 414 and 514. In the deterministic B7 construction,
these seeds affect only the independent validation
quadratures. Solution errors are evaluated using
96 Gauss--Legendre time nodes, with additional
endpoint evaluations.
The residual minimization uses
$n_q=\max(12,2p_t+2)$ quadrature nodes on each time
interval and an SVD tolerance of $10^{-12}$.
The sampled Galerkin comparisons under the main
protocol use 2048 Crank--Nicolson time steps.
The parameters for constructing the operator-adapted
basis are given in Table~\ref{tab:auxiliary-parameters}.

\paragraph{Computational implementation}
The numerical methods are implemented in Python
using NumPy and SciPy for numerical linear algebra,
quadrature and differential operator evaluations.
The main high-dimensional experiment driver uses
single-threaded BLAS execution. The source code,
experimental configurations and numerical records
are available in the accompanying GitHub repository.
The archived software environment for the main
high-dimensional experiments uses Python 3.12.16,
NumPy 2.3.5, and SciPy 1.17.0, with single-threaded
BLAS execution. The software dependencies and
experimental configurations are provided in the
accompanying repository.

\begin{table}[htbp]
    \centering
    \small
    \setlength{\tabcolsep}{4pt}
    \renewcommand{\arraystretch}{1.12}

    \caption{Median relative RMS errors for Benchmarks
B1--B8 in eight dimensions using three fixed seeds
(314, 414 and 514). For the deterministic
conditional-moment construction in B7, the seeds
generate independent validation quadratures.
All methods use strong residual recovery.
The numerical suffix indicates the prescribed
spatial rank cap.}
    \label{tab:brace8}
    \begin{tabular}{@{}lrrrrrr@{}}
        \toprule
        Problem & Fixed sine & SI--OA
        & S32 & MS32 & R32 & R64\\
        \midrule
        B1 & $3.16\times10^{-13}$ & $3.48\times10^{-5}$ & $7.59\times10^{-4}$ & $2.09\times10^{-7}$ & $1.88\times10^{-8}$ & $1.88\times10^{-8}$\\
        B2 & $1.87\times10^{-9}$ & $1.13\times10^{-2}$ & $8.86\times10^{-4}$ & $8.91\times10^{-4}$ & $1.32\times10^{-3}$ & $1.87\times10^{-9}$\\
        B3 & $5.15\times10^{-16}$ & $7.93\times10^{-7}$ & $1.71\times10^{-13}$ & $1.39\times10^{-13}$ & $3.22\times10^{-8}$ & $7.90\times10^{-14}$\\
        B4 & $3.09\times10^{-1}$ & $2.89\times10^{-6}$ & $1.53\times10^{-2}$ & $1.57\times10^{-2}$ & $9.63\times10^{-3}$ & $3.41\times10^{-8}$\\
        B5 & $6.55\times10^{-3}$ & $6.55\times10^{-3}$ & $1.31\times10^{-3}$ & $2.04\times10^{-5}$ & $2.04\times10^{-5}$ & $2.04\times10^{-5}$\\
        B6 & $1.84\times10^{0}$ & $1.84\times10^{0}$ & $1.53\times10^{-1}$ & $1.86\times10^{-3}$ & $1.33\times10^{-6}$ & $6.34\times10^{-7}$\\
        B7 & $5.97\times10^{-1}$ & $5.19\times10^{-1}$ & $1.19\times10^{-9}$ & $1.19\times10^{-9}$ & $1.37\times10^{-9}$ & $1.19\times10^{-9}$\\
        B8 & $6.32\times10^{-1}$ & $5.41\times10^{-1}$ & $6.51\times10^{-3}$ & $3.56\times10^{-4}$ & $3.16\times10^{-4}$ & $1.16\times10^{-5}$\\
        \bottomrule
        \end{tabular}
\end{table}

Table~\ref{tab:brace8} summarizes the eight-dimensional
results for Benchmarks B1--B8. We compare a fixed sine
dictionary, the earlier combined source-informed and
operator-adapted space (SI--OA), and three enrichment
strategies within BRACE-PDE. The fixed sine dictionary
contains 141 spatial basis functions involving
single-coordinate modes and selected pairwise
interactions. It is constructed independently of
the prescribed data and differential operator.
In contrast, SI--OA and BRACE-PDE use the prescribed
data and operator to construct their approximation
spaces. The three BRACE-PDE enrichment strategies
are single inverse actions (S), single inverse actions
at multiple distinct shifts (MS), and repeated inverse
actions (R). The numerical suffix indicates the
maximum number of spatial basis functions retained
after compression. The actual rank may be smaller,
depending on the numerical rank of the candidate space.
All methods use strong residual recovery, allowing us
to examine how the construction of the spatial
approximation space affects solution accuracy.
Each randomized experiment is repeated using three fixed
random seeds (314, 414 and 514) to examine the sensitivity
of the numerical results to sampling. The prescribed
PDEs and their initial and boundary conditions remain
unchanged. For B7, the conditional-moment construction used in
BRACE-PDE is deterministic, and the three seeds generate
independent validation quadratures. The SI--OA construction
instead uses randomized tilted sampling to generate its
spatial approximation space. The details of the SI--OA
construction are given in \ref{sec:legacy-spaces}.
This comparison is included for all eight benchmarks
in Table~\ref{tab:brace8}.

The following subsections describe the individual
benchmark problems and examine how the accuracy of
the spatial approximation depends on the structure
of the differential operator and the prescribed data.

\subsection{Common modal definitions for B1--B5}\label{sec:benchmark-notation}
Benchmarks B1--B5 share a modal construction. For the diagonal diffusion cases, define
\begin{equation}\label{eq:bench-a}
 a_i=\frac{\widetilde a_i}{\sum_{j=1}^d\widetilde a_j},\qquad
 \widetilde a_i=\frac12+\frac{i-1}{d-1}\quad(d\ge2),
 \qquad a_1=1\quad(d=1).
\end{equation}
Thus $\sum_i a_i=1$. Let $\boldsymbol k=(k_1,\ldots,k_d)$ be a positive integer multi-index and define the normalized sine products
\begin{equation}\label{eq:bench-phi}
 \phi_{\boldsymbol k}(x)=\prod_{i=1}^d\sqrt{2}\sin\!\left(\frac{\pi k_i(x_i+1)}{2}\right).
\end{equation}
These products are orthonormal with respect to normalized Lebesgue measure $2^{-d}\,\dd x$ and vanish on $\partial\Omega_d$. Let $\mathcal K_d$ be the ordered list containing the ground mode $(1,\ldots,1)$, followed by single-coordinate modifications $k_i=2,4,6,8$ (in increasing coordinate order), followed by modifications $(k_{2j-1},k_{2j})=(2,3)$ on disjoint pairs $j=1,\ldots,\lfloor d/2\rfloor$. Unmodified indices are one. The number of modes is $J_d=1+4d+\lfloor d/2\rfloor$. Write $\phi_m$ for the $m$th product, indexed from $m=0$ to $J_d-1$.

To generate the amplitudes reproducibly, initialize NumPy's \texttt{default\_rng} with seed $20261214+d$ and draw $J_d$ standard normal variates using its \texttt{normal} method. The first draw is replaced by two and the entire vector is normalized in Euclidean norm. Denote the resulting coefficients by $\beta_m$, and define
\begin{equation}\label{eq:bench-common}
\begin{aligned}
    U_0(x)&=\sum_{m=0}^{J_d-1}\beta_m\phi_m(x),\quad
    \omega_m=2\pi\bigl(1+(m\bmod 16)\bigr),\quad
    \lambda_m^{(c)}=c+\frac{\pi^2}{4}\sum_{i=1}^d a_i k_{m,i}^2.
\end{aligned}
\end{equation}
For the diagonal operator $\Lop_c=-\sum_i a_i\partial_{x_ix_i}+c$, one has $\mathcal L_c\phi_m=\lambda_m^{(c)}\phi_m$. Here $U_0$ denotes the common smooth modal initial profile, not the initial data for every benchmark. The fixed generator seed defines the PDE and is distinct from the training seeds 314, 414 and 514. The exact modal amplitudes and eigenvalues are not supplied to the solver as basis-selection information.

\subsection{Classical smooth equations (B1--B3)}

The first three problems test diffusion, oscillatory forcing,
mixed derivatives, drift and nonhomogeneous Dirichlet conditions
in a setting where the reference spatial modes lie in the
restricted structured dictionary. These problems establish
whether operator-adapted enrichment adds value when a conventional
spatial approximation space is already well suited to the data.

\subsubsection{Benchmark 1 (B1): Homogeneous heat equation}\label{sec:bench-heat}
Consider the unforced heat equation with nonzero smooth multimode initial data:
\begin{equation}\label{eq:bench-heat}
\begin{aligned}
 \partial_tu-\sum_{i=1}^d a_i\partial_{x_ix_i}u&=0 &&\text{in }\Q,\\
 u(t,x)&=0 &&\text{on }\Sig,\\
 u(0,x)&=U_0(x) &&\text{in }\Omega_d.
\end{aligned}
\end{equation}
The exact solution and supplied time-independent lift are
\begin{equation}\label{eq:bench-heat-exact}
 u(t,x)=\sum_{m=0}^{J_d-1}\beta_m e^{-\lambda_m^{(0)}t}\phi_m(x),\qquad G(t,x)=U_0(x).
\end{equation}
The lift has exact initial and lateral traces, so $w_0=0$ and
$F=-\Lop_0 U_0$. This is an unforced PDE, but its correction
equation has a nonzero lifted forcing. The reaction and drift
vanish, so the contractive sign condition of
Theorem~\ref{thm:energy} holds. The reference tests the recovery
of several exponential decay modes; the alignment with the
structured dictionary and the normalization $\sum_i a_i=1$
are important when interpreting the dependence on dimension.

\subsubsection{Benchmark 2 (B2): Forced reaction--diffusion equation}\label{sec:bench-reaction}
We retain the same diagonal diffusion and initial profile, and introduce a unit reaction coefficient and time-dependent forcing:
\begin{equation}\label{eq:bench-reaction}
\begin{aligned}
 \partial_tu-\sum_{i=1}^d a_i\partial_{x_ix_i}u+u&=f_R(t,x) &&\text{in }\Q,\\
 u(t,x)&=0 &&\text{on }\Sig,\\
 u(0,x)&=U_0(x) &&\text{in }\Omega_d,
\end{aligned}
\end{equation}
where
\begin{equation}
 f_R(t,x)=0.3\sum_{m=0}^{J_d-1}\beta_m\sin(\omega_mt)\phi_m(x).
\end{equation}
With $\lambda_m=\lambda_m^{(1)}$, solving the scalar forced evolution equation for each mode gives
\begin{equation}\label{eq:bench-reaction-exact}
\begin{aligned}
 u(t,x)&=\sum_{m=0}^{J_d-1}q_m(t)\phi_m(x),\\
 q_m(t)&=\beta_m e^{-\lambda_m t}
 +0.3\beta_m\frac{\lambda_m\sin(\omega_m t)-\omega_m\cos(\omega_m t)
 +\omega_m e^{-\lambda_m t}}{\lambda_m^2+\omega_m^2}.
\end{aligned}
\end{equation}
The supplied lift is again $G=U_0$, so $w_0=0$ and
$F=f_R-\Lop_1 U_0$. The spatial modes are the same
as in B1, but the forcing contains sixteen prescribed
frequencies in the tested high-dimensional cases. This
makes B2 a more demanding test of temporal approximation;
the positive reaction coefficient also satisfies the
contractive condition in Theorem~\ref{thm:energy}.

\subsubsection{Benchmark 3 (B3): Correlated diffusion with drift and nonhomogeneous Dirichlet data}\label{sec:bench-correlated}
Define the symmetric diffusion tensor and drift by
\begin{equation}\label{eq:bench-corr-coef}
\begin{aligned}
 D&=\diag\!\left(0.45+0.45\frac{i-1/2}{d}\right)_{i=1}^d,
 &v_i&=\frac{(-1)^{i-1}}{\sqrt d},\\
 A&=D+0.45vv^\top, &b_i&=\frac{0.15\cos(i)}{\sqrt d}.
\end{aligned}
\end{equation}
Let $g_0(x)=1+d^{-1}\sum_i x_i^2$ and $G(t,x)=e^{-t}g_0(x)$. The problem is
\begin{equation}\label{eq:bench-correlated}
\begin{aligned}
 \partial_tu-\sum_{i,j=1}^d A_{ij}\partial_{x_ix_j}u
 +\sum_{i=1}^d b_i\partial_{x_i}u+u&=f_C(t,x) &&\text{in }\Q,\\
 u(t,x)&=e^{-t}g_0(x) &&\text{on }\Sig,\\
 u(0,x)&=g_0(x) &&\text{in }\Omega_d.
\end{aligned}
\end{equation}
For zero-based mode index $m$, put $\gamma_m=0.3$ for even $m$ and $\gamma_m=-0.4$ for odd $m$. The manufactured solution is
\begin{equation}\label{eq:bench-corr-exact}
 u(t,x)=G(t,x)+\sum_{m=0}^{J_d-1}\beta_m t e^{\gamma_m t}\phi_m(x).
\end{equation}
Writing $\Lop_C=-\operatorname{tr}(A\nabla^2)+b^\top\nabla+1$, the prescribed forcing is explicitly
\begin{equation}\label{eq:bench-corr-force}
\begin{aligned}
 f_C(t,x)={}&e^{-t}\left(-\frac{2\operatorname{tr}(A)}{d}+\frac{2b^\top x}{d}\right)
 +\sum_{m=0}^{J_d-1}\beta_m e^{\gamma_m t}
 \left[(1+\gamma_mt)\phi_m(x)+t\Lop_C\phi_m(x)\right].
\end{aligned}
\end{equation}
The spatial derivatives in $\Lop_C\phi_m$ are determined by \eqref{eq:bench-phi}: a second derivative in one coordinate multiplies $\phi_m$ by $-(\pi k_{m,i}/2)^2$, while a first or mixed derivative replaces the corresponding sine factors by their analytical derivatives. This definition avoids divisions by zero at modal nodes and faces. Since $A$ is constant, the displayed nondivergence operator equals the divergence-form operator of Section~\ref{sec:model}. The rank-one term generates genuine mixed derivatives for $d\ge2$. Because the supplied lift satisfies both traces, $w_0=0$ and
the lifted forcing is $F=f_C-\Dop G$. This problem tests
nonhomogeneous lifting and the mixed differential actions
needed in graph compression. The constant drift and unit
reaction also satisfy the contractive sign condition.
Its two smooth temporal factors and alignment with the
structured dictionary make it favorable to that comparator.

\begin{figure}[htbp]\centering
\includegraphics[width=0.7\linewidth]{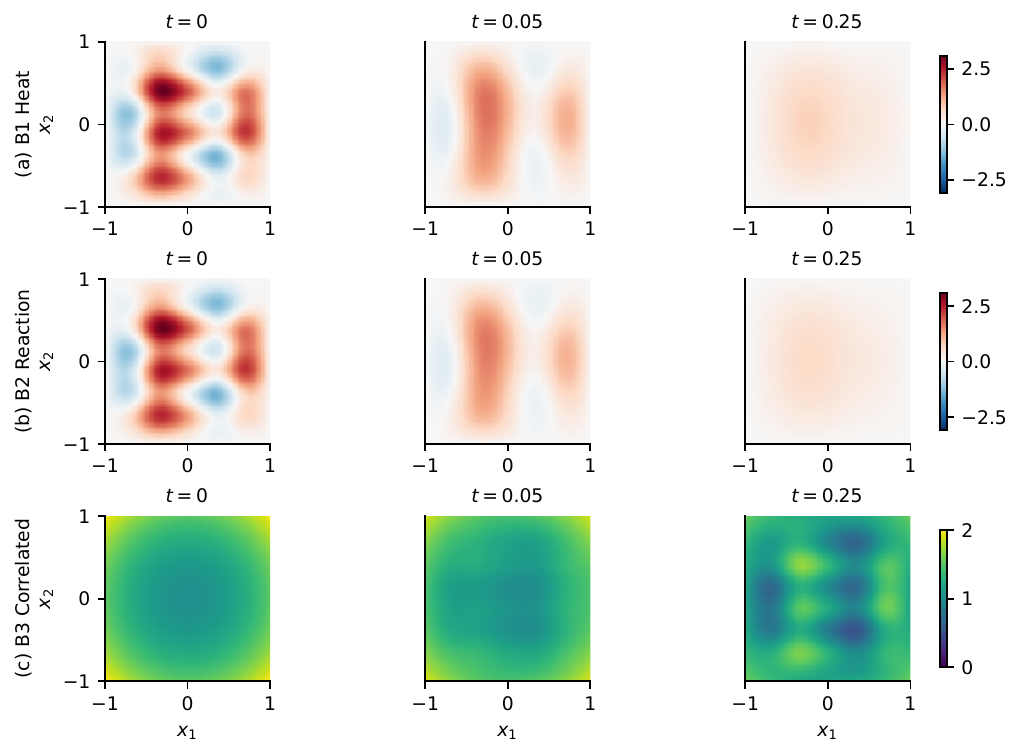}
\caption{Reference time profiles: (a) homogeneous heat, (b) forced reaction--diffusion, and (c) correlated diffusion with nonhomogeneous traces. All are in 2D.}
\label{fig:profiles1}
\end{figure}
\subsubsection{Results}

The fixed sine space contains the spatial modes used
to construct the reference solutions of B1--B3.
As shown in Table~\ref{tab:brace8}, the fixed sine
space produces smaller errors than the enriched
spaces for B1 and B3, and achieves the same accuracy
as R64 for B2. These results illustrate that operator
adaptation is not necessarily advantageous when a
suitable approximation space is already available.

The very small errors observed for B1 can be explained
by the scaling of the diffusion coefficients.
Since these coefficients sum to one, the modal decay
rate for a mode with a fixed number of nonunit indices
satisfies
\begin{equation}
    \lambda_m^{(0)}
    =
    \frac{\pi^2}{4}
    +
    \frac{\pi^2}{4}
    \sum_{k_{m,i}\ne1}a_i(k_{m,i}^2-1)
    =
    \frac{\pi^2}{4}+O(d^{-1}),
\end{equation}
provided that the modal indices remain bounded and
$a_i=O(d^{-1})$. As the spatial dimension increases,
these modal decay rates approach a common value,
making their temporal evolution increasingly similar.
The reference solution of B3 also has a relatively
simple temporal structure, involving only two smooth
temporal profiles. These properties help explain
the high accuracy observed for B1 and B3, but do not
imply that general parabolic PDEs become easier to
solve in higher dimensions.

These results are consistent with
Theorem~\ref{thm:inexactslab}, which relates the
residual recovery error to the approximation
properties of the chosen trial space. Operator
adaptation does not necessarily produce a better
approximation space than a predefined dictionary
that already contains the relevant spatial modes.

Benchmark B2 is more demanding because its
time-dependent forcing contains multiple frequencies.
Both the retained spatial rank and the temporal
resolution can influence its accuracy. In higher
dimensions, Table~\ref{tab:brace-original-scale}
shows that Galerkin recovery using the fixed sine
space produces smaller errors than the enriched
residual method. In a separate 32-dimensional
experiment using the fixed sine space, increasing
the number of time intervals from 16 to 32 while
keeping the temporal polynomial degree at six
reduced the relative error from $1.13\times10^{-5}$
to $2.11\times10^{-7}$ (seed 42).
This result demonstrates the influence of temporal
resolution, although the experiment was conducted
under different settings from the later enrichment
comparisons.

\FloatBarrier

\subsection{Missing spatial interactions and nonsmooth initial data (B4--B5)}

The next two benchmarks test distinct limitations of restricted
spatial spaces. B4 contains triple-coordinate interactions absent
from the original structured dictionary, while B5 has a nonsmooth
initial profile requiring a broader spatial representation.
These examples help distinguish approximation error from the
initial projection and residual-recovery errors in
Corollary~\ref{cor:refinement}.

\subsubsection{Benchmark 4 (B4): Nonseparable multicomponent reaction--diffusion equation}\label{sec:bench-nonsep}
To test interactions outside the prescribed single- and disjoint-pair-coordinate dictionary, extend $\mathcal K_d$ by consecutive triple modifications $(k_i,k_{i+1},k_{i+2})=(2,3,2)$, for $i=1,\ldots,d-2$ when $d\ge3$. Denote the ordered extended list by $\mathcal K_d^+$ and its cardinality by $J_d^+=J_d+\max(d-2,0)$. Regenerate and normalize $\beta_m$ by the rule in Section~\ref{sec:benchmark-notation} on this extended list; define $\omega_m$ and $\lambda_m^{(1)}$ by \eqref{eq:bench-common} for the extended modes. We solve
\begin{equation}\label{eq:bench-nonsep}
\begin{aligned}
 \partial_tu-\sum_{i=1}^d a_i\partial_{x_ix_i}u+u&=f_N(t,x) &&\text{in }\Q,\\
 u(t,x)&=0 &&\text{on }\Sig,\\
 u(0,x)&=0 &&\text{in }\Omega_d,
\end{aligned}
\end{equation}
with the explicitly prescribed forcing and exact solution
\begin{equation}\label{eq:bench-nonsep-exact}
\begin{aligned}
 f_N(t,x)&=\sum_{m=0}^{J_d^+-1}\beta_m\left[\omega_m\cos(\omega_mt)
       +\lambda_m^{(1)}\sin(\omega_mt)\right]\phi_m(x),\\
 u(t,x)&=\sum_{m=0}^{J_d^+-1}\beta_m\sin(\omega_mt)\phi_m(x).
\end{aligned}
\end{equation}
Here $G=0$, $w_0=0$ and $F=f_N$. The exact spatial solution is not contained in the restricted structured dictionary when nonzero triple components are present. Sixteen distinct prescribed temporal frequencies occur in the tested high-dimensional cases. Although the solution is a finite sum of separable products, the triple-coordinate interactions are not represented by the restricted structured dictionary. We use ``nonseparable'' as the benchmark label in this restricted-dictionary sense, not as a claim that the solution has no separated representation. The prescribed forcing contains information about the missing interactions, which the SI construction may exploit. This is not a test of arbitrary nonseparable functions.

\subsubsection{Benchmark 5 (B5): Heat equation with nonsmooth initial data}\label{sec:bench-nonsmooth}
The fifth problem has the same diffusion coefficients as Benchmark~1 but a tent-shaped initial profile:
\begin{equation}\label{eq:bench-nonsmooth}
\begin{aligned}
 \partial_tu-\sum_{i=1}^d a_i\partial_{x_ix_i}u&=0, \text{in }\Q,\\
 u(t,x)&=0, \text{on }\Sig,\\
 u(0,x)&=(1-|x_1|)\prod_{i=2}^d\sqrt{2}\cos(\pi x_i/2), \text{in }\Omega_d.
\end{aligned}
\end{equation}
The initial function is continuous but has a kink at $x_1=0$. For $t>0$, the Fourier-series solution is
\begin{equation}\label{eq:bench-nonsmooth-exact}
\begin{aligned}
 u(t,x)&=\sum_{k=1,3,5,\ldots}^{\infty}\eta_k e^{-\nu_k t}
 \sqrt{2}\sin\!\left(\frac{\pi k(x_1+1)}{2}\right)
 \prod_{i=2}^d\sqrt{2}\cos\!\left(\frac{\pi x_i}{2}\right),
\end{aligned}
\end{equation}
where \( \eta_k =\frac{8\sin(k\pi/2)}{\sqrt{2}\pi^2 k^2},
 \nu_k=\frac{\pi^2}{4}\left[1+a_1(k^2-1)\right].
\)
The implemented positive-time reference truncates the series at odd frequency $k=255$, whereas the reference at $t=0$ is the exact tent. The solver uses $G=0$, so $F=0$ and $w_0=u_0$. It projects the initial profile onto its spatial approximation space as described in Section~\ref{sec:slabs}; this is an exact lateral lift, not an exact initial lift. The initial projection contributes through $\|e(0)\|$ in Theorem~\ref{thm:energy} and Corollary~\ref{cor:refinement}. The source-informed (SI) branch is inapplicable because the lifted source vanishes. The separate initial discrepancy and reference truncation must therefore be taken into account. This benchmark tests initial spatial regularity and the limitations of a fixed smooth dictionary, rather than only smooth temporal recovery.

\begin{figure}[htbp]\centering
\includegraphics[width=0.97\linewidth]{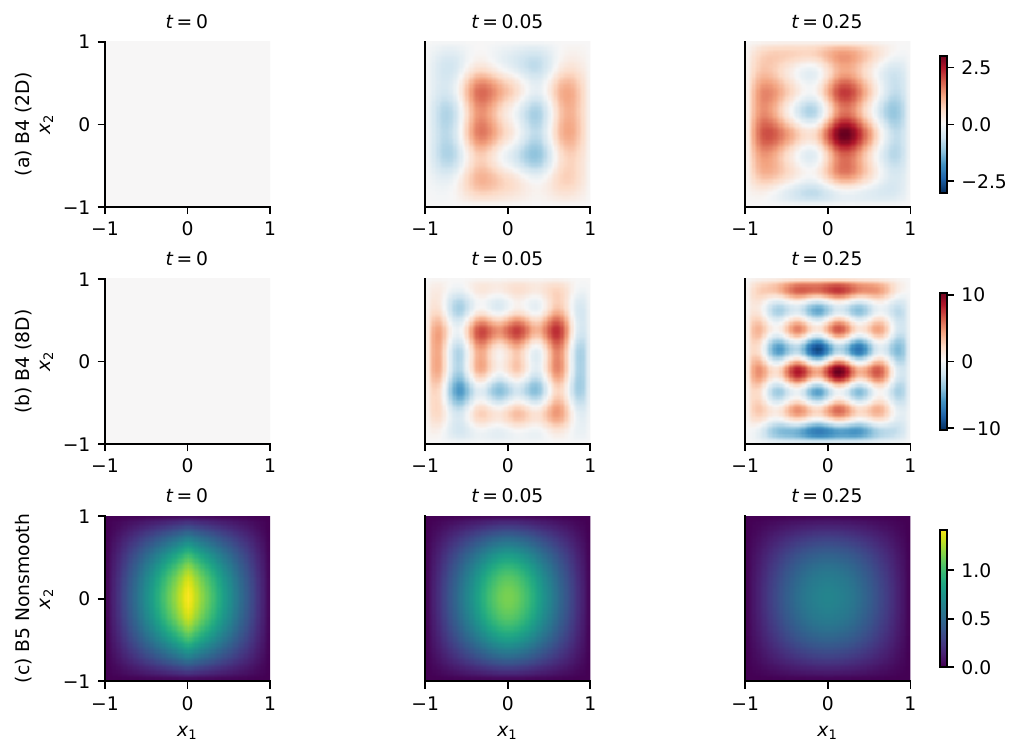}
\caption{Reference profiles: (a) B4 in 2D, where triple interactions do not occur; (b) B4 actual 8D slice; and (c) B5 in 2D, including the tent initial data and subsequent smoothing.}
\label{fig:profiles2}
\end{figure}
\begin{figure}[htbp]\centering
\includegraphics[width=0.97\linewidth]{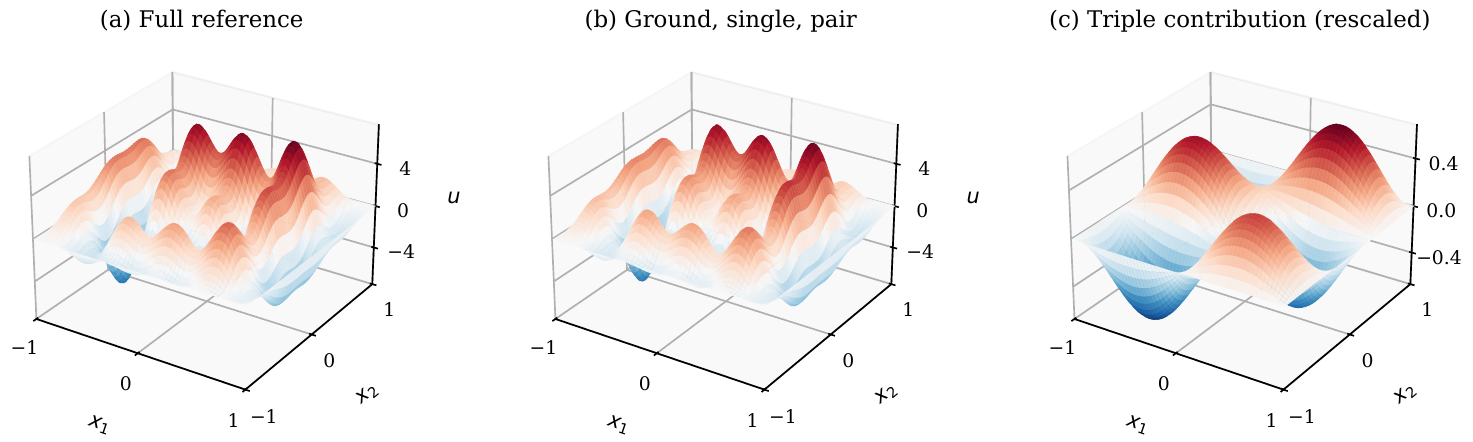}
\caption{B4 eight-dimensional slice at $t=0.05$: full reference, contribution from the restricted dictionary, and omitted triple-mode contribution (magnified scale).}
\end{figure}
\subsubsection{Results}
For B4 in eight dimensions, the structured error is $3.09\times10^{-1}$,
the earlier SI--OA error is $2.89\times10^{-6}$, and the R64 error
is $3.41\times10^{-8}$ (Table~\ref{tab:brace8}). R32, however,
has error $9.63\times10^{-3}$. The improvement at the larger rank
cannot be attributed to repeated actions alone. The richer working
dictionary includes contiguous coordinate triples.

The earlier B4 experiments also reveal a separate difficulty.
Projecting the reference values onto a rank-42 SI--OA space gives
errors of order $10^{-7}$, but the computed PDE solution has an
error of order $10^{-3}$ to $10^{-2}$. In a diagnostic that keeps the
space fixed and substitutes a reference-based operator matrix,
the error falls near the projection error. This shows why accurate
function values alone are not sufficient. A practical finite-difference
step study on the SI--OA space reduces the solution error to $3\times10^{-6}$.
Two earlier sampled Galerkin runs diverged with the small
finite-difference step, but both complete at the larger step.
The earlier four-way comparison and the associated
operator-action diagnostics are summarized in
\ref{sec:hd-results}. The complete numerical records
are available in the accompanying repository.
The observed sensitivity to numerical differentiation
is consistent with the coefficient-dependent
operator-action error in \eqref{eq:actionerrlong}
and the residual perturbation term $d_n(v)$ in
Theorem~\ref{thm:inexactslab}. The numerical instability
observed in the sampled Galerkin experiments is also
consistent with the perturbation estimate
\eqref{eq:projected-operator-perturbation}.
These results motivated the use of graph-norm
compression and more accurate operator-action
evaluation in BRACE-PDE.

\begin{table}[htbp]
\centering
\small
\setlength{\tabcolsep}{4pt}
\renewcommand{\arraystretch}{1.12}

\caption{Original benchmark dimension scaling. Median errors with repeated enrichment (cap 64); rank is the median attained rank. Structured strong recovery exceeds the fixed local coefficient limit in these dimensions; the structured Galerkin column is included as a distinct recovery baseline. Seed count describes the completed independent runs.}
\label{tab:brace-original-scale}
\par\vspace{4pt}
\begin{tabular}{lrrrrrr}\toprule
Problem & $d$ & Seeds & Structured Galerkin & Rank & Median & Maximum\\\midrule
B1 & 16 & 3 & $9.03\times10^{-7}$ & 12 & $1.31\times10^{-8}$ & $1.32\times10^{-8}$\\
B1 & 32 & 3 & $3.02\times10^{-7}$ & 11 & $9.98\times10^{-10}$ & $1.00\times10^{-9}$\\
B2 & 16 & 3 & $2.18\times10^{-6}$ & 64 & $1.37\times10^{-5}$ & $1.38\times10^{-5}$\\
B2 & 32 & 3 & $1.67\times10^{-6}$ & 64 & $5.05\times10^{-4}$ & $5.12\times10^{-4}$\\
B3 & 16 & 3 & $1.43\times10^{-8}$ & 52 & $1.05\times10^{-13}$ & $1.13\times10^{-13}$\\
B3 & 32 & 3 & $1.44\times10^{-8}$ & 52 & $1.63\times10^{-13}$ & $1.89\times10^{-13}$\\
B4 & 16 & 3 & $4.04\times10^{-1}$ & 64 & $2.16\times10^{-5}$ & $2.20\times10^{-5}$\\
B4 & 32 & 3 & $4.62\times10^{-1}$ & 64 & $7.20\times10^{-5}$ & $7.26\times10^{-5}$\\
B5 & 16 & 3 & $8.90\times10^{-3}$ & 21 & $2.59\times10^{-5}$ & $2.76\times10^{-5}$\\
B5 & 32 & 3 & $1.34\times10^{-2}$ & 21 & $5.96\times10^{-4}$ & $6.16\times10^{-4}$\\
\bottomrule\end{tabular}
\end{table}

For B5, both the structured and the earlier SI--OA space give errors
near $6.55\times10^{-3}$. The enrichment with a data-detected
active coordinate and graded time intervals reduces the R64 error
to $2.04\times10^{-5}$. Because both the spatial dictionary and time
partition change, this is not an isolated test of repeated actions.
The nonsmooth initial value is projected, and that projection error
and the positive-time reference truncation remain separate error sources.

Table~\ref{tab:brace-original-scale} gives the 16D and 32D results
for B1--B5. The structured strong residual solver exceeds the fixed
coefficient limit at these dimensions, so the comparison column is
structured Galerkin, not the same temporal recovery. For B4 the
enriched error remains below $10^{-4}$ in both dimensions, while the
B2 and B5 errors at 32D exceed $10^{-4}$. A fixed cap is not sufficient
for every problem.

\FloatBarrier

\subsection{Transport, heterogeneous diffusion and density evolution (B6--B8)}

These problems extend the investigation to a wider range of
linear parabolic operators and test different realizations
of the shifted inverse construction described in
Section~\ref{sec:providers}. B6 has independent coordinate
generators, B7 has a known shared ridge direction, and B8 has
identical correlated blocks. In each case, the spatial basis
is constructed from prescribed data and operator information
rather than from interior reference snapshots.

\subsubsection{Benchmark 6 (B6): Absorbing advection--diffusion}
\label{sec:bench-advection}

Consider the unforced advection--diffusion equation with
absorbing boundary conditions:
\begin{equation}\label{eq:bench-advection}
\begin{aligned}
    u_t-\kappa\Delta u+b\cdot\nabla u
    &=0 &&\text{in }\Q,\\
    u(t,x)&=0 &&\text{on }\Sig,\\
    u(0,x)&=\prod_{i=1}^{d}g_i(x_i)
    &&\text{in }\Omega_d.
\end{aligned}
\end{equation}
Here $\kappa=0.02$, with alternating drift coefficients
$b_i=0.6$ and $0.4$ and centers $m_i=-0.45$ and $-0.30$
for odd and even coordinates, respectively. The initial
factors are
\[
    g_i(z)=n_i^{-1}(1-z^2)
    e^{-(z-m_i)^2/(2s^2)},\qquad s=0.2,
\]
with
\[
    n_i^2=\frac12\int_{-1}^1
    (1-z^2)^2e^{-(z-m_i)^2/s^2}\,\mathrm dz.
\]
The supplied lift is $G(t,x)=u_0(x)=\prod_i g_i(x_i)$,
so $w_0=0$, $F=-\Lop G$ and $\|G\|_{L^2(\mu)}=1$.

The reference is the product $u(t,x)=\prod_{i=1}^d v_i(t,x_i)$
of the one-dimensional absorbing advection--diffusion
solutions. Let
$\Gamma_t(z)=(4\pi\kappa t)^{-1/2}e^{-z^2/(4\kappa t)}$
and define the Dirichlet heat kernel by
\[
    H_D(t,x,y)=\sum_{j\in\mathbb Z}
    [\Gamma_t(x-y+4j)-\Gamma_t(x+y+2+4j)].
\]
For $t>0$,
\begin{equation}\label{eq:bench-advection-exact}
    v_i(t,x)=
    e^{b_ix/(2\kappa)-b_i^2t/(4\kappa)}
    \int_{-1}^1 H_D(t,x,y)
    e^{-b_i y/(2\kappa)}g_i(y)\,\mathrm dy.
\end{equation}
The independent numerical reference evaluates this image
formula using truncation and refined quadrature/interpolation.
The operator-adapted candidates instead use numerical factor
semigroups of the prescribed initial data, with shifted
actions evaluated using the representations in
Proposition~\ref{prop:laplace}. This absorbing test replaced
a preliminary broad-Gaussian example whose lift was already
nearly exact at high dimension; the present definition remains
fixed across all comparisons.

\paragraph{Lift difficulty audit}
For this benchmark we can strengthen the contractive
estimate in \eqref{eq:contractlong} using the Poincar\'e
inequality on the box. This provides an independent
analytical check that the correction cannot be omitted.
For B6, $\|G\|_{L^2(\mu)}=1$. Constant drift contributes zero to the
Dirichlet energy identity, and the box Poincar\'e inequality gives
$\|u(t)\|\le e^{-\lambda_d t}$ with
$\lambda_d=\kappa d\pi^2/4$. Indeed
$\tfrac12(\|u\|^2)'=-\kappa\|\nabla u\|^2
\le-\lambda_d\|u\|^2$.
The reverse triangle inequality gives
$\|u(t)-G\|\ge1-e^{-\lambda_d t}$, and, for $T=1$,
\[
 \frac{\|u-G\|_{L^2(\nu)}}{\|u\|_{L^2(\nu)}}\ge
 \left(
 \frac{\int_0^1(1-e^{-\lambda_d t})^2\,dt}
      {\int_0^1e^{-2\lambda_d t}\,dt}
 \right)^{1/2}.
\]
Consequently, accuracy cannot be obtained merely by omitting the
correction. Table~\ref{tab:lift-audit-b6} gives the earlier independent
product-quadrature audit of this same frozen problem. It does not
report PDE solves. The audit retains the reference norm explicitly as
well as the lift-only relative error. The archived B1--B5 lift audit
also finds nontrivial corrections in $d=100$ (relative errors
$1.798$, $2.240$, $0.552$, $1$, $1$, respectively). For B5 the zero
lift is not an initial approximation and the initial projection error
must be assessed separately. No benchmark in the final suite has
been modified in response to the controlled comparison outcomes.
\begin{table}[htbp]
\centering
\small
\setlength{\tabcolsep}{4pt}
\renewcommand{\arraystretch}{1.12}

\caption{Archived B6 lift-only diagnostic in normalized space--time RMS. The last column is the analytical lower bound just derived; other values use independent product quadrature, not solver samples.}
\label{tab:lift-audit-b6}
\par\vspace{4pt}
\begin{tabular}{rrrr}\toprule
$d$ & Reference norm & Lift-only relative error & Lower bound\\\midrule
2 & 0.81717 & 1.08137 & 0.05766\\
8 & 0.51295 & 1.84881 & 0.23763\\
16 & 0.35372 & 2.68226 & 0.48812\\
32 & 0.24233 & 3.96482 & 0.99102\\
50 & 0.19161 & 5.06115 & 1.51104\\
100 & 0.13412 & 7.31702 & 2.62653\\
\bottomrule\end{tabular}\end{table}

\subsubsection{Benchmark 7 (B7): Heterogeneous anisotropic diffusion}
\label{sec:bench-heterogeneous}

\begin{figure}[htbp]\centering
\includegraphics[width=.7\linewidth]{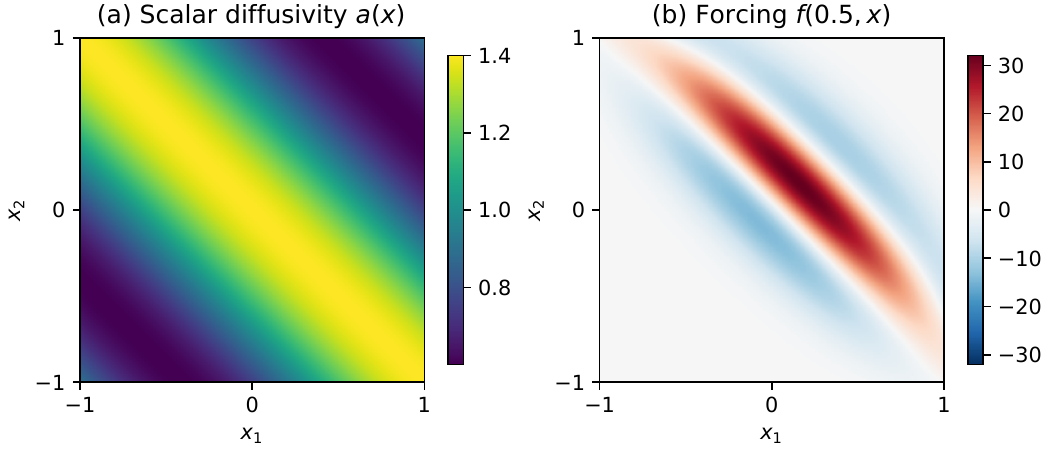}
\caption{B7: scalar component $a(z)$ of the heterogeneous diffusion and the prescribed forcing at $t=1/2$ in two dimensions. The tensor additionally contains $0.3vv^T$.}
\label{fig:b7coefficients}
\end{figure}

Let $v=d^{-1/2}(1,\ldots,1)^\top$, $z=v^\top x$ and
$a(z)=1+0.4\cos(\pi z)$. Define the heterogeneous anisotropic
diffusion tensor $A(x)=a(z)\mathcal I_d+0.3vv^\top$.
The prescribed problem is
\begin{equation}\label{eq:bench-heterogeneous}
\begin{aligned}
    u_t-\nabla\cdot(A(x)\nabla u)
    &=f_H(t,x) &&\text{in }\Q,\\
    u(t,x)&=0 &&\text{on }\Sig,\\
    u(0,x)&=0 &&\text{in }\Omega_d.
\end{aligned}
\end{equation}
The tensor is uniformly positive definite with lower
ellipticity bound $0.6$. We use the normalized mask $M_d$
defined in \eqref{eq:mask-normal} and set
\[
    H(t,z)=(1-e^{-t})e^{-12(z-0.5t)^2}.
\]
The manufactured solution is $u(t,x)=M_d(x)H(t,z)$ and
the prescribed forcing $f_H=u_t-\nabla\cdot(A\nabla u)$
is evaluated analytically. For reproducibility, write
$D_v=v\cdot\nabla$; then
\begin{align}
    f_H={}&M_dH_t
    -a\left(H\Delta M_d+2H_zD_vM_d+M_dH_{zz}\right)
    \notag\\
    &-0.3\left(HD_v^2M_d+2H_zD_vM_d+M_dH_{zz}\right)
    -a'\left(HD_vM_d+M_dH_z\right).
    \label{eq:bench-heterogeneous-force}
\end{align}
Here $a'=-0.4\pi\sin(\pi z)$,
$H_z=-24(z-0.5t)H$,
$H_{zz}=[576(z-0.5t)^2-24]H$, and
$H_t=e^{-t}e^{-12(z-0.5t)^2}+12(z-0.5t)H$.
The mask derivatives follow by differentiating the
individual quadratic factors, as in
Section~\ref{sec:boundary}, without dividing by any
boundary-vanishing factor. Figure~\ref{fig:b7coefficients}
shows the diffusion coefficient and prescribed forcing
in two dimensions.

The lift is zero, so $w_0=0$ and $F=f_H$. The numerical
provider uses the analytic forcing and the known coefficient
direction $v$; it constructs a ridge dictionary consisting
of the mask multiplied by functions of $z$, with deterministic
conditional moments for assembly. Because $b=c=0$, the
contractive condition of Theorem~\ref{thm:energy} holds.
This example tests heterogeneous diffusion with a known
shared ridge direction, not an arbitrary heterogeneous tensor.

\subsubsection{Benchmark 8 (B8): Correlated block Fokker--Planck equation}
\label{sec:bench-fokker-planck}

Let $d=2J$ and $y_j=(x_{2j-1},x_{2j})^\top$.
The drift, covariance and initial covariance matrices for
each two-dimensional block are
\[
    K=\operatorname{diag}(1.4,0.7),\qquad
    Q=\begin{pmatrix}0.224&0.04\\0.04&0.196\end{pmatrix},
    \qquad
    S_0=\begin{pmatrix}0.12&0.04\\0.04&0.18\end{pmatrix}.
\]
We prescribe the linear Fokker--Planck equation
\begin{equation}\label{eq:bench-fokker-planck}
\begin{aligned}
    u_t-\sum_{j=1}^{J}
    \left[
        \nabla_{y_j}\cdot(Ky_j u)
        +\tfrac12 Q:D^2_{y_j}u
    \right]&=0 &&\text{in }\Q,\\
    u(t,x)&=U(t,x) &&\text{on }\Sig,\\
    u(0,x)&=U(0,x) &&\text{in }\Omega_d.
\end{aligned}
\end{equation}
The off-diagonal entries of $Q$ generate mixed diffusion
within each block. In the canonical notation of
Section~\ref{sec:model}, the spatial operator is
$\Lop=\sum_j\Lop_j$, where
\[
    \Lop_j
    =
    -\tfrac12 Q:D^2_{y_j}
    -(Ky_j)\cdot\nabla_{y_j}
    -\operatorname{tr}K.
\]
The negative reaction coefficient arises from expansion
of the drift divergence, rather than from an added source.
In particular, $c-\frac12\nabla\cdot b
=-J\operatorname{tr}(K)/2$; the noncontractive version of
\eqref{eq:contractlong} is applicable under the stated
regularity assumptions, with
$\gamma=J\operatorname{tr}(K)/2$.

The prescribed data in \eqref{eq:bench-fokker-planck}
are obtained from the Gaussian product solution
$U(t,x)=\prod_{j=1}^J q_t(y_j)$.
Let $k_i=K_{ii}$, $m_0=(0.65,-0.5)^\top/\sqrt J$,
$m(t)=e^{-Kt}m_0$ and
\[
    S_{ij}(t)=S_{0,ij}e^{-(k_i+k_j)t}
    +\frac{Q_{ij}}{k_i+k_j}
    (1-e^{-(k_i+k_j)t}).
\]
Then $q_t=\varphi_{m(t),S(t)}/n$, where $\varphi$ denotes
the bivariate normal density and
$n^2=\tfrac14\int_{(-1,1)^2}\varphi_{m_0,S_0}^2\,\mathrm dy$.
The reference solution is $u=U$. This normalization
sets the initial RMS norm, not the probability mass;
the nonhomogeneous boundary conditions on the box
need not conserve the mass within that box.

Let $\mathcal E$ denote the two-dimensional Boolean
extension of the prescribed block traces and let
$r_t=q_t-\mathcal E q_t$. The lift is
\begin{equation}\label{eq:bench-fokker-planck-lift}
    G(t,x)=\prod_{j=1}^J q_t(y_j)
      -\prod_{j=1}^J r_t(y_j)
      +e^{-t}\prod_{j=1}^J r_0(y_j).
\end{equation}
Every $r_t$ vanishes on the block boundary, so the lift
has the prescribed lateral trace by construction.
At $t=0$ the final two terms cancel, giving
$G(0,x)=U(0,x)$. Consequently $w_0=0$ and $F=-\Dop G$.

The numerical provider recovers the log-quadratic block
coefficients from boundary and initial data, not from
interior reference measurements. It uses numerical
block inverse actions on the resulting lift-source
factors, following the semigroup representation in
Proposition~\ref{prop:laplace}. This construction
exploits repeated identical blocks and informative
Gaussian traces; it is not a general solver for arbitrary
Fokker--Planck equations.

\begin{figure}[htbp]\centering
\includegraphics[width=0.7\linewidth]{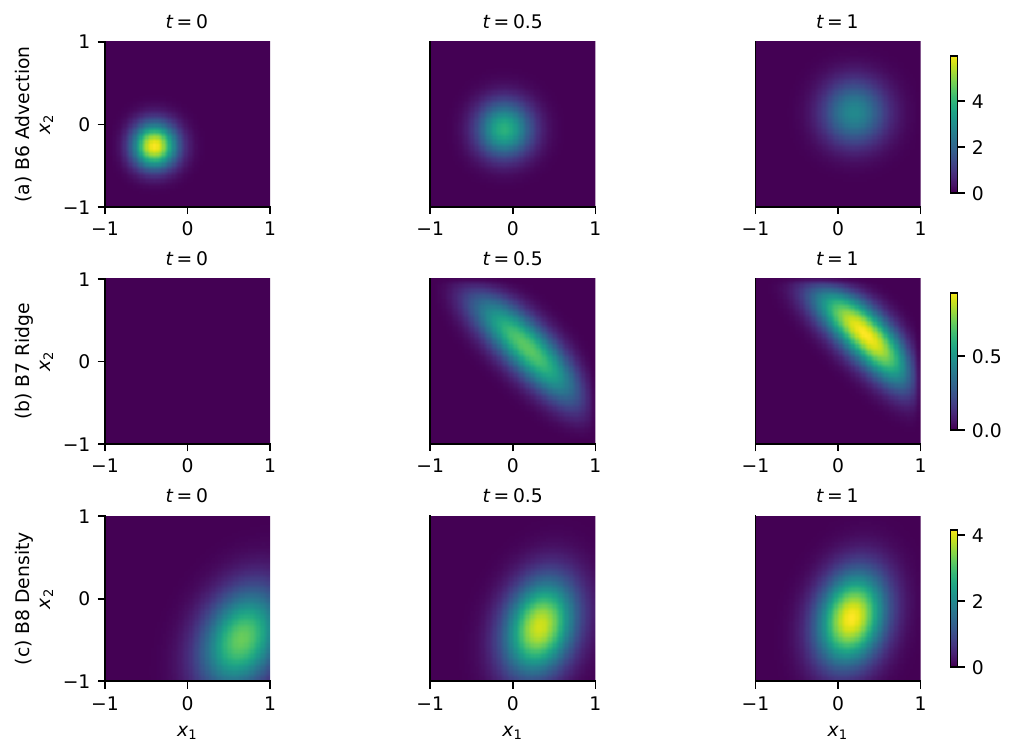}
\caption{Reference evolution: (a) absorbing advection--diffusion, (b) heterogeneous ridge diffusion, and (c) block Fokker--Planck; all in 2D. These plots illustrate structure, not comparable error or amplitude.}
\label{fig:profiles3}
\end{figure}
\begin{table}[htbp]
\centering
\small
\setlength{\tabcolsep}{4pt}
\renewcommand{\arraystretch}{1.12}

\caption{Extension problems, cap 64, strong residual recovery. Each row uses three independent runs (three validation quadratures for B7). Rank is the median attained rank; minimum and maximum are the observed error range, and lift is the median lift-only error.}
\label{tab:brace-ext-scale}
\par\vspace{4pt}
\begin{tabular}{lrrrrrrr}
\toprule
Problem & $d$ & Seeds & Rank & Median & Minimum & Maximum & Lift\\\midrule
B6 & 8 & 3 & 39 & $6.34\times10^{-7}$ & $4.75\times10^{-7}$ & $2.68\times10^{-5}$ & $1.85\times10^{0}$\\
B6 & 32 & 3 & 35 & $9.35\times10^{-7}$ & $5.12\times10^{-7}$ & $1.86\times10^{-5}$ & $3.97\times10^{0}$\\
B6 & 50 & 3 & 36 & $1.10\times10^{-6}$ & $9.23\times10^{-7}$ & $3.18\times10^{-4}$ & $5.06\times10^{0}$\\
B6 & 100 & 3 & 37 & $2.06\times10^{-6}$ & $1.76\times10^{-6}$ & $1.92\times10^{-5}$ & $7.32\times10^{0}$\\
B7 & 8 & 3 & 41 & $1.19\times10^{-9}$ & $1.18\times10^{-9}$ & $1.20\times10^{-9}$ & $1.00\times10^{0}$\\
B7 & 32 & 3 & 43 & $1.24\times10^{-9}$ & $1.23\times10^{-9}$ & $1.25\times10^{-9}$ & $1.00\times10^{0}$\\
B7 & 50 & 3 & 42 & $1.27\times10^{-9}$ & $1.26\times10^{-9}$ & $1.27\times10^{-9}$ & $1.00\times10^{0}$\\
B7 & 100 & 3 & 41 & $1.27\times10^{-9}$ & $1.27\times10^{-9}$ & $1.28\times10^{-9}$ & $1.00\times10^{0}$\\
B8 & 8 & 3 & 64 & $1.16\times10^{-5}$ & $9.28\times10^{-6}$ & $1.24\times10^{-5}$ & $5.81\times10^{-1}$\\
B8 & 32 & 3 & 64 & $2.17\times10^{-6}$ & $2.09\times10^{-6}$ & $2.29\times10^{-6}$ & $3.53\times10^{-1}$\\
B8 & 50 & 3 & 64 & $1.73\times10^{-6}$ & $1.39\times10^{-6}$ & $2.02\times10^{-6}$ & $2.27\times10^{-1}$\\
B8 & 100 & 3 & 64 & $2.19\times10^{-6}$ & $1.66\times10^{-6}$ & $5.33\times10^{-6}$ & $6.49\times10^{-2}$\\
\bottomrule\end{tabular}
\end{table}

\subsubsection{Results and dependence on dimension}
Table~\ref{tab:brace-ext-scale} reports the median and range of the
relative errors in dimensions 8, 32, 50 and 100, as well as the error
obtained by using the lift alone. For B6--B8 in 100 dimensions, the
median errors of the cap-64 space are $2.06\times10^{-6}$,
$1.27\times10^{-9}$ and $2.19\times10^{-6}$, respectively. The
corresponding lift-only errors are about $7.32$, $1$ and $0.065$.
Thus the interior correction is necessary in all three cases.
The B8 correction becomes small relative to the total solution
as dimension increases, so the correction-relative error is a
useful additional diagnostic (about $3.4\times10^{-5}$ in 100D).
The B6 error for one 50D seed is $3.18\times10^{-4}$;
we retain this result rather than claiming uniform $10^{-6}$ accuracy.
The very small B7 errors rely on a coefficient-aligned ridge
dictionary and deterministic conditional-moment assembly.

\subsubsection{Comparison with direct, structure-specific methods}
\label{sec:final-diagnostics}

A small lift-only error is not the only mechanism by which a benchmark can
become easy. Even when the lift fails, a separable generator, a known ridge
direction, or informative boundary traces may permit an alternative
approximation. We therefore perform additional model-aware controls using the
same validation seeds, point counts, importance weights and temporal
quadrature (96 Gauss nodes plus endpoints) as the original B6--B8 comparisons. The exact references remain
reserved for validation.

For B6 we solve the one-dimensional absorbing factor equations by the
numerical Chebyshev semigroup construction, then evaluate the product of those
factors. This solver uses prescribed initial data and operators but does not
perform residual recovery. For B7 we retain the complete numerically
conditioned ridge space with deterministic conditional moments and apply the
same degree-eight, 32-slab strong recovery, without shifted actions. A second
control, graph compression of equilibrated raw ridge columns capped at 64,
gives relative errors near unity: simply selecting singular directions in a raw
bank need not preserve the data-relevant subspace. For B8 the declared
block-identical Gaussian model permits reconstruction of the additive
log-quadratic from six prescribed face samples per time; the resulting
trace-only prediction needs no interior PDE solve. It is a model-aware
information control, not a generic Fokker--Planck solver.

\begin{table}[htbp]
\centering
\small
\setlength{\tabcolsep}{4pt}
\renewcommand{\arraystretch}{1.12}

\caption{Matched validation of structure-specific controls. Medians over three validation rules or seeds.
The parenthesized values in B7 indicate attained ranks. B6 and B8 controls
have no corresponding reduced spatial rank.}
\label{tab:direct-controls}
\par\vspace{4pt}
\begin{tabular}{lrrr}
\toprule
Problem & $d$ & BRACE, cap 64 & Direct control\\
\midrule
B6 & 8 & $6.34\times10^{-7}$ & $4.25\times10^{-12}$\\
B6 & 100 & $2.06\times10^{-6}$ & $3.65\times10^{-11}$\\
B7 & 8 & $1.19\times10^{-9}$ (41) & $1.19\times10^{-9}$ (105)\\
B7 & 100 & $1.27\times10^{-9}$ (41) & $1.27\times10^{-9}$ (125)\\
B8 & 8 & $1.16\times10^{-5}$ & $1.85\times10^{-15}$\\
B8 & 100 & $2.19\times10^{-6}$ & $4.74\times10^{-14}$\\
\bottomrule
\end{tabular}
\end{table}

These controls show that high-dimensional accuracy alone cannot establish
superiority. BRACE reduces the B7 attained rank by about a factor of three
at $d=100$ without a material loss of accuracy; the direct B6 and B8
controls are much more accurate. Their computational tasks differ, and the
cost observations here are not a matched end-to-end speedup claim.

\subsection{Overlapping coordinate interactions (B9)}\label{sec:b9}

The final benchmark tests a problem with overlapping
coordinate interactions rather than independent blocks
or a single known ridge direction. Its definition is
fixed across exploratory and independent confirmation
experiments.

\subsubsection{Benchmark 9 (B9): Coupled heterogeneous transport--diffusion--reaction}
\label{sec:bench-overlap}

For $d\geq8$, let $B$ denote the cyclic difference
matrix, $(Bx)_i=x_i-x_{i+1}$, with cyclic indices.
Define the variable coefficients
\begin{align}
    A(x)&=0.05\mathcal I_d+
    0.01 B^\top\operatorname{diag}(1+0.2\cos(Bx))B,
    \notag\\
    b_i(x)&=0.1\sin(\pi x_{i+1})/\sqrt d,
    \notag\\
    c(x)&=0.1+0.05\cos\left(d^{-1/2}\sum_i x_i\right).
    \label{eq:bench-overlap-coeff}
\end{align}
The problem is
\begin{equation}\label{eq:bench-overlap}
\begin{aligned}
    u_t-\nabla\cdot(A(x)\nabla u)
        +b(x)\cdot\nabla u+c(x)u
        &=f_O(t,x) &&\text{in }\Q,\\
    u(t,x)&=0 &&\text{on }\Sig,\\
    u(0,x)&=0 &&\text{in }\Omega_d.
\end{aligned}
\end{equation}
Let $m=\lfloor d/2\rfloor$ and define the interaction functions
\begin{align}
    z_1(t,x)
    &=d^{-1/2}\sum_{i=1}^d
      \cos[\pi(x_i+x_{i+1})-(1+i/d)t],\notag\\
    z_2(t,x)
    &=d^{-1/2}\sum_{i=1}^d
      \sin[\pi(x_i-x_{i+m})+2t],\notag\\
    H(t,x)&=1+0.2\sin z_1(t,x)+0.15\cos z_2(t,x).
    \label{eq:bench-overlap-interactions}
\end{align}
Using the normalized mask $M_d$ in \eqref{eq:mask-normal},
the manufactured reference is
$U(t,x)=(1-e^{-t})M_d(x)H(t,x)$ and
the prescribed forcing is $f_O=U_t+\Lop U$, with $\Lop$
the spatial operator of \eqref{eq:bench-overlap}. The exact
solution is $u=U$, the lift is zero, $w_0=0$, and $F=f_O$.

Each coordinate participates in overlapping interactions,
and the heterogeneous diffusion includes mixed derivatives.
Since $\|B\|_2\leq2$,
$0.05\mathcal I_d\preceq A(x)\preceq0.098\mathcal I_d$.
The drift satisfies $\nabla\cdot b=0$ and $c\geq0.05$,
so the contractive sign condition of
Theorem~\ref{thm:energy} holds. Also $0.65\leq H\leq1.35$
and $\|M_d\|_{L^2(\mu)}=1$. Hence
\[
    0.65(1-e^{-t})
    \leq\|U(t,\cdot)\|_{L^2(\mu)}
    \leq1.35(1-e^{-t}).
\]
This bound precludes a collapse of the spatial reference norm
with increasing dimension. Only the operator, prescribed
forcing and zero traces enter the solver; the reference is
evaluated after recovery. The forcing and trial actions are
checked using independent central finite differences in the
interior, including mixed derivatives. This is a demanding
overlapping-interaction test, not a proof of irreducible
tensor complexity.

\begin{figure}[htbp]\centering
\includegraphics[width=0.7\linewidth]{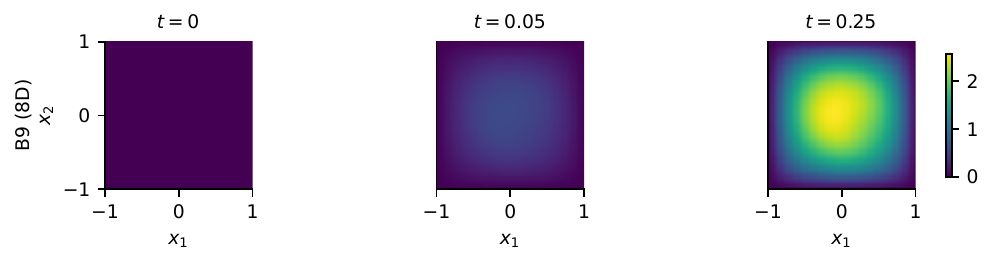}
\caption{B9 reference at three times, actual 8D slice with the same fixed coordinates; the overlapping interactions are retained.}
\end{figure}
\subsubsection{Construction of the working dictionary and numerical results}
The raw Fourier dictionary contains the normalized mask multiplied by constants,
all coordinatewise first and second harmonics, and all pairwise products of
first harmonics. The richer linear dictionary control includes all first/second
harmonic pair products. The dictionary is not selected from knowledge of the
manufactured interaction frequencies or its cyclic indices: both variants
include all pairs. In the exploratory nonlinear dictionary extension, a single
shifted action at $\sigma=d$ is applied to 33 physical forcing snapshots
at Chebyshev time nodes. After projection onto the raw dictionary, mask-normalized
profiles are centered and their top eight weighted singular directions are
retained. All products of degrees two and three of these eight profiles,
multiplied by the same mask, are appended to the raw dictionary. This is a generic
data-derived product construction; it requires an initial shifted
preparation even in the subsequent no-action control. Its operator actions
are evaluated with the chain and product rules, not by differentiating the
reference.

The preliminary 8D study at seed 314 obtains $5.62\times10^{-2}$ with the
basic rank-32 repeated space. The richer linear dictionary, rank 64 and
derivative-aware training mixture, obtains $5.60\times10^{-2}$; the
product extension gives $2.51\times10^{-2}$ with a best-projection diagnostic
of $2.32\times10^{-2}$. In the latter dictionary, subsequent zero, single and
repeated-action errors are $4.17\times10^{-2}$, $2.50\times10^{-2}$ and
$2.51\times10^{-2}$, respectively, with attained ranks 13, 52 and 64.
Switching to value-only compression or high-order projected Radau recovery
changes the repeated error only slightly. These are exploratory adjustments,
not independent confirmatory comparisons.

We keep the product dictionary fixed and test fresh seeds 614, 714 and 814 in 8D
and 16D, with 4096 training and validation points, independent
validation scrambles, the common derivative-aware training mixture, a
uniform/mask-square validation mixture and 48 Gauss time nodes for
validation. The strong recovery uses polynomial degree six and 16 slabs;
the three shifts are $d/4,d,4d$, one or four powers and a rank cap of 64.
Direct full Fourier and degree-four sparse polynomial Galerkin controls
with adaptive Radau time integration are included in 8D. These are
different numerical discretizations implemented in the same test environment,
not external software comparisons.
\begin{table}[htbp]
\centering
\small
\setlength{\tabcolsep}{4pt}
\renewcommand{\arraystretch}{1.12}

\caption{B9 confirmation: median relative RMS errors and observed seed
ranges. All groups contain three independent training/validation seeds,
with the same frozen PDE; the Galerkin controls have no shifted construction.}
\label{tab:b9-confirm}
\par\vspace{4pt}
\begin{tabular}{llrr}
\toprule
$d$ & Method & Median & Range \\
\midrule
8 & Sparse polynomial Galerkin & 0.05835 & 0.05782--0.05892\\
8 & Direct full Fourier Galerkin & 0.05543 & 0.05499--0.05640\\
8 & Product bank, single & 0.02544 & 0.02446--0.02550\\
8 & Product bank, repeated & 0.02535 & 0.02451--0.02542\\
16 & Product bank, single & 0.04386 & 0.04357--0.04401\\
16 & Product bank, repeated & 0.04403 & 0.04390--0.04423\\
\bottomrule
\end{tabular}
\end{table}

\begin{figure}[htbp]\centering
\includegraphics[width=0.7\linewidth]{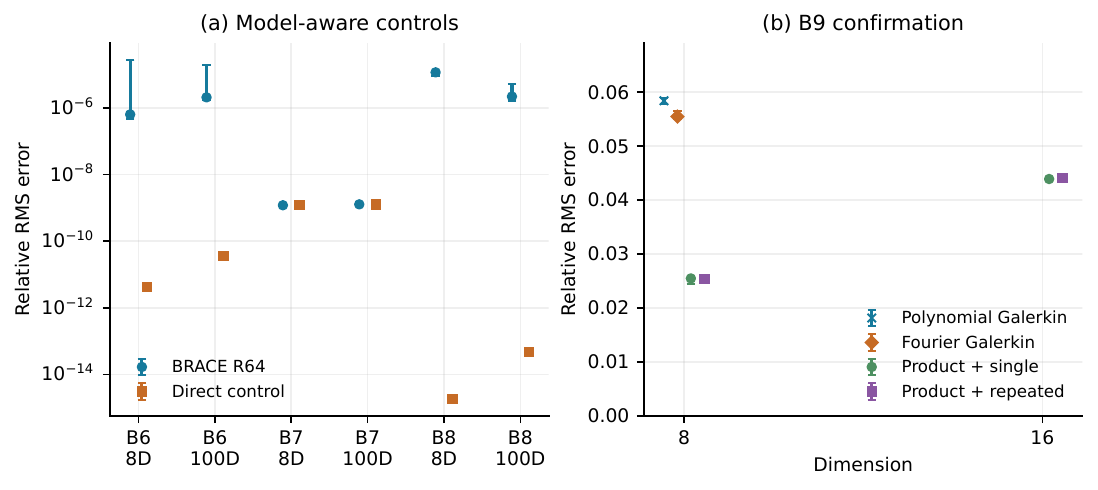}
\caption{(a) Matched structure-specific controls for B6--B8. (b) Independently confirmed B9 errors; the error floor remains substantial.}
\label{fig:controls}
\end{figure}

Table~\ref{tab:b9-confirm} shows that the product bank reduces
the median 8D error from $0.05543$ for direct Fourier Galerkin
to $0.02535$ with repeated actions, while the median error
in 16D remains $0.04403$. Single and repeated actions give
similar results in the product bank. The frozen B9 data were not
redesigned in response to these outcomes, which expose a
limitation of the available spatial generator and auxiliary solves. It gives a more discriminating test than success on
aligned structure alone, but the enriched result is still far from a
$10^{-4}$ target. The near agreement of the attained-space projection and PDE errors, together with the limited sensitivity to temporal recovery, suggests that the approximation term in Theorem~\ref{thm:inexactslab} is a major limitation. To investigate whether these errors can be reduced
without modifying the benchmark problem, we conduct
a further refinement study with 8,192 training and
validation points. Increasing the rank cap beyond
64 produces little improvement in the exploratory
study. We therefore increase the number of retained
product profiles from eight to twelve and change the
preparatory shift from $d$ to $d/4$.

\begin{table}[htbp]
\centering
\small
\renewcommand{\arraystretch}{1.15}
\caption{Parameters for the independent paired
refinement study of B9.}
\label{tab:b9-refinement-parameters}
\begin{tabular}{@{}lcc@{}}
\toprule
Parameter & Baseline & Refined \\
\midrule
Training points & 8192 & 8192 \\
Validation points & 8192 & 8192 \\
Temporal degree & 6 & 6 \\
Time intervals & 16 & 16 \\
Rank cap & 64 & 64 \\
Product degree & 3 & 3 \\
Requested product profiles & 8 & 12 \\
Preparatory shift & $d$ & $d/4$ \\
Subsequent shifts & $d/4,d,4d$ & $d/4,d,4d$ \\
Repeated actions & 4 & 4 \\
\bottomrule
\end{tabular}
\end{table}
The two configurations in
Table~\ref{tab:b9-refinement-parameters}
are evaluated using the same three independent
seeds, 1114, 1214 and 1314. The benchmark equation,
prescribed data, sampling counts and temporal
discretization remain unchanged.
\FloatBarrier

Using three new independent seeds and keeping the
attained spatial rank, sampling counts and temporal
discretization fixed, the median relative error
decreases from $1.94\%$ to $1.60\%$ in eight dimensions
and from $2.97\%$ to $2.59\%$ in sixteen dimensions.
The corresponding refined projection errors are
$1.55\%$ and $2.29\%$, respectively. These results
confirm that enriching the spatial dictionary can
improve accuracy, although the representation of
overlapping coordinate interactions remains challenging. Further temporal refinement alone is unlikely to
remove the dominant error. A substantially richer, economical nonlinear or
tensor-adapted spatial construction is required for this class.

\FloatBarrier
\subsection{When do repeated inverse actions help?}
\begin{figure}[htbp]\centering
\includegraphics[width=0.7\linewidth]{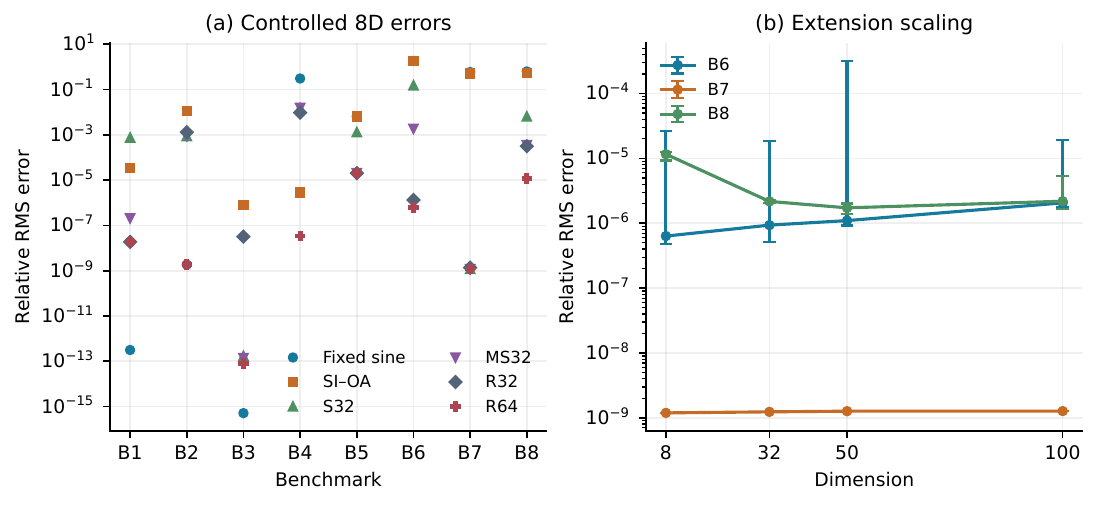}
\caption{(a) Median 8D relative RMS errors for the comparison spaces in Table~\ref{tab:brace8}. (b) Scaling of the three extension problems with fixed cap 64; vertical bars show the full observed seed range.}\label{fig:brace-scale}
\end{figure}

Increasing the number of auxiliary directions and increasing the
retained rank are different operations. Table~\ref{tab:brace8} and
Figure~\ref{fig:brace-scale} compare the single-action, many-single
and repeated-action spaces. At cap 32, repeating inverse actions
does not consistently improve accuracy. In matched attained-rank
comparisons, B6 has a median single-action to repeated-action error ratio of 0.40,
whereas B8 has a ratio of 22.2 at attained rank 32. B1 and B5 show
smaller improvements; B2, B3 and B7 do not. For B4 and B8 the
cap-64 results use additional degrees of freedom. Equal candidate
counts also need not imply equal computational work. We therefore
interpret repeated actions as one way of generating useful directions,
not as a universally superior procedure. The equality of the exact fixed-shift resolvent and Cayley spans in Section~\ref{sec:methodcompact} also emphasizes that changing a representation need not increase its approximation capacity.
\subsection{Sensitivity to rank, quadrature and temporal recovery}
\begin{figure}[htbp]\centering
\includegraphics[width=0.8\linewidth]{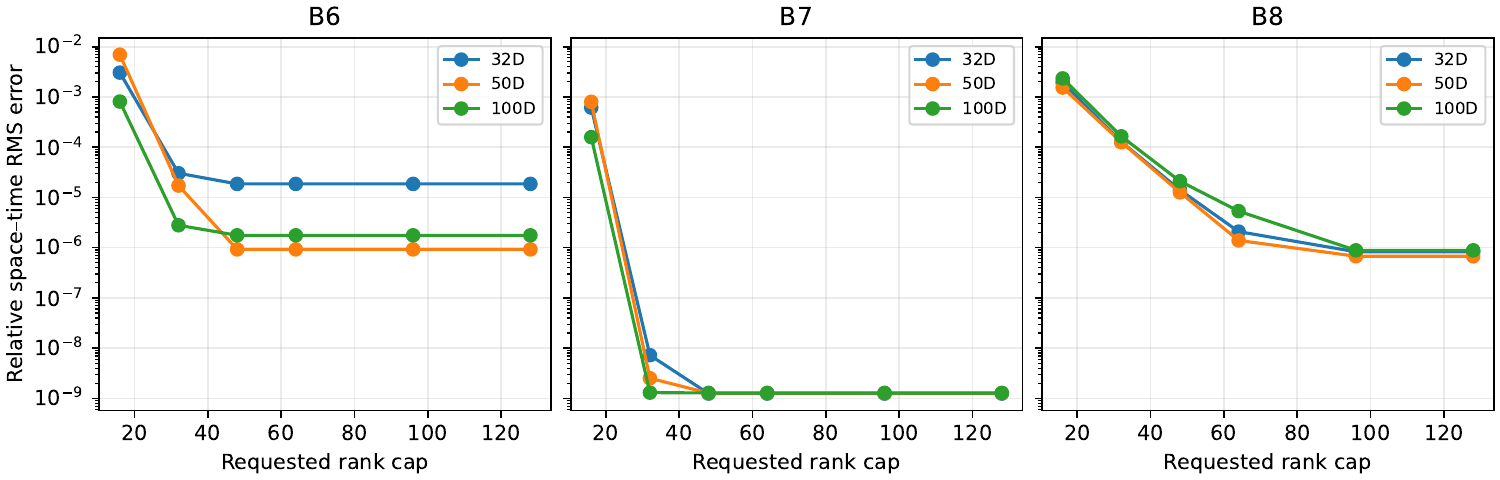}
\caption{Rank refinement at seed 314 for (a) B6, (b) B7 and (c) B8; attained ranks can saturate as the cap increases.}
\label{fig:rank}
\end{figure}

To examine compression separately, we vary the rank cap for seed 314 while keeping the raw candidate functions and validation data fixed. B6 and B7 eventually saturate the graph-compressed rank; B8 continues to improve beyond cap 64 in 32D, 50D and 100D. At 100D B6, increasing its training count from 4096 to 8192 reduces the cap-64 error from $1.76\times10^{-6}$ to $2.91\times10^{-7}$, but at 50D the same increase raises the error from $9.23\times10^{-7}$ to $6.26\times10^{-6}$ for this seed. Thus refinement of samples is not necessarily monotone. This is consistent with the conditional nature of the Gram norm equivalence in \eqref{eq:normeqlong} and the graph truncation bound in Proposition~\ref{prop:graph-truncation}: neither the number of training points nor a prescribed rank cap alone controls the continuous approximation error.
Figure~\ref{fig:rank} shows the completed rank refinements. B7's 256- and 512-node moment constructions give nearly identical cap-64 errors at tested dimensions. Its assembly is not directly comparable to ordinary point counts.

A separate recovery-only timing pilot fixes a compressed cap-64 space at 8D seed 314. Strong recovery varies $(p,\text{slabs})$ over $(4,8),(6,16),(8,32),(10,64)$; sampled Galerkin CN varies step count over 128, 512 and 2048. Both use uniform time partitions here, including B5; this differs from the grading of the main B5 experiment. Each recovery is timed three times. Table~\ref{tab:brace-timing} reports the fastest observed median process-CPU time among tested settings reaching each target. This is a hindsight comparison over a fixed grid, not an adaptive algorithm or a full solve-time comparison. Construction and compression, validation, and data assembly are excluded from these recovery times and are recorded separately. B7 is not included in this timing pilot.
\begin{table}[htbp]
\centering
\small
\setlength{\tabcolsep}{4pt}
\renewcommand{\arraystretch}{1.12}

\caption{Recovery-only 8D timing pilot (seconds of process CPU time). A dash means target not reached by any tested configuration.}\label{tab:brace-timing}
\par\vspace{4pt}
\begin{tabular}{lrrrr}\toprule
& \multicolumn{2}{c}{$10^{-4}$ target} & \multicolumn{2}{c}{$10^{-6}$ target}\\
Problem & Strong & Galerkin & Strong & Galerkin\\\midrule
B1 & 0.029 & 0.040 & 0.029 & --\\
B2 & 0.089 & 0.056 & 0.156 & --\\
B3 & 0.103 & 0.023 & 0.103 & 0.050\\
B4 & 0.241 & -- & 0.241 & --\\
B5 & 0.047 & 0.029 & -- & --\\
B6 & 0.112 & 0.084 & -- & --\\
B8 & 0.131 & 0.028 & -- & --\\
\bottomrule\end{tabular}\end{table}
The common basis control cannot demonstrate overall runtime superiority: spatial construction can dominate and the fastest recovery depends on both the target and benchmark. End-to-end comparisons with external state-of-the-art algorithms remain future work.

\FloatBarrier
\section{Conclusions and future work}

In this paper, we have developed BRACE-PDE, a
boundary-aware residual approximation framework for
high-dimensional linear parabolic equations.
The method combines boundary lifting, operator-adapted
spatial basis construction, graph-norm compression,
and sequential space--time residual minimization.
By separating the construction of the spatial basis
from the determination of the temporal coefficients,
the method reduces the time-dependent PDE to a
sequence of linear least-squares problems.

The theoretical analysis establishes the relationship
between solution accuracy and the errors arising from
boundary lifting, residual sampling, numerical
operator actions, and spatial basis compression.
In particular, satisfying the prescribed boundary
conditions exactly does not guarantee an accurate
interior solution. The approximation space must also
represent the solution and its differential actions
with sufficient accuracy, and the sampled residual
must adequately approximate the continuous residual.

The numerical investigation considers nine linear
parabolic benchmark problems with different spatial
operators, prescribed data, and solution structures.
The results demonstrate the usefulness of
operator-adapted enrichment when a predefined
dictionary does not adequately represent the solution.
Accurate approximations are obtained for absorbing
advection--diffusion, heterogeneous diffusion, and
block Fokker--Planck problems in dimensions up to 100.
The comparisons with the earlier SI--OA construction
also illustrate the benefits of the new spatial
approximation framework.

Operator adaptation, however, is not always necessary.
For problems whose solutions are already well
represented by the fixed sine dictionary, enrichment
does not necessarily improve accuracy. Similarly,
direct methods that exploit particular operator
or data structures can be more effective than
the proposed framework. These observations emphasize
that the choice of approximation space should reflect
the mathematical structure of the underlying PDE.

Two important directions remain for future work.
The first is the development of more general spatial
dictionaries capable of representing overlapping
coordinate interactions, as demonstrated by the
limitations observed in B9. The second is the
development of efficient high-dimensional auxiliary
solvers for constructing operator-adapted basis
functions. Although a small retained spatial rank
reduces the cost of temporal recovery, the overall
computational efficiency also depends on the cost
of basis construction, operator evaluation, sampling,
and compression.

Further developments may also extend the boundary-aware
framework to more general domain geometries, other
boundary conditions, and nonlinear parabolic equations.
The present work provides a mathematical and
computational foundation for these extensions.

\section*{Data and code availability}
The source code, benchmark definitions, numerical results,
and scripts for reproducing the figures and tables
presented in this paper are publicly available at
\url{https://github.com/guangmingyao/BRACE-PDE}.

\section*{Declaration of competing interest}
The author declares no competing financial interests or personal
relationships that could have influenced the work reported in this paper.

\section*{Funding}
This research did not receive any specific grant from funding
agencies in the public, commercial, or not-for-profit sectors.

\section*{Declaration of generative AI and AI-assisted
technologies in the manuscript preparation process}

During the preparation of this work, the author used
ChatGPT (OpenAI) for the design of exploratory numerical
methods, the formulation and verification of mathematical
arguments, software implementation and debugging,
numerical experimentation, post-processing, and
manuscript preparation. The author reviewed and edited
the output as needed and takes full responsibility for
the content of the published article.

\FloatBarrier
    \appendix
    \section{Proofs of the theoretical results}\label{sec:proofs}
\subsection{Proof of Theorem~\ref{thm:exactlift}}\label{app:proof-thm-exactlift}
\begin{proof}
Fix the face $x_k=\tau$ for $\tau=\pm1$. In the restriction of the
formula, the two terms indexed by a nonempty $S$ not containing $k$
and by $S\cup\{k\}$ evaluate the same trace. Indeed at this face the
weight $\lambda_k^\tau$ is one and $\lambda_k^{-\tau}$ is zero.
Their signs differ, so they cancel. All terms except
$E_{\{k\}}h$ can be paired this way; that term equals $h$ on the face.
This proves the lateral trace identity on each face including compatible
intersections. Because $h(0,\cdot)=0$, every summand is zero at the initial
time. The regularity assertion follows directly from the finite sum of
polynomial coordinate weights times restrictions of the prescribed data.
Finally, a subset of size $k$ contributes $2^k$ terms, and the binomial
identity $\sum_{k=1}^d\binom dk2^k=(1+2)^d-1$ counts the queries.
\end{proof}
\subsection{Proof of Proposition~\ref{prop:pairdefect}}\label{app:proof-prop-pairdefect}
\begin{proof}
Write $h-E_{\mathcal P}h=m^{-1}\sum_{\{i,j\}}(\Iop-B_{ij})h$ on the
chosen face. Every term for a pair containing $k$ is zero by exact trace
reproduction. For $k\notin\{i,j\}$, all values involved remain on the
face, and
\[
 \Iop-B_{ij}=\Iop-E_i-E_j+E_iE_j=(\Iop-E_i)(\Iop-E_j).
\]
For a scalar $C^2$ function on $[-1,1]$, its linear interpolant has point
error $v(x_i)-E_iv(x_i)=\tfrac12(x_i^2-1)v''(\xi)$ for an intermediate
point $\xi$ (with other variables fixed). Thus
$\|(\Iop-E_i)v\|_\infty\le\tfrac12\|\partial_{ii}v\|_\infty$.
Because $E_j$ commutes with differentiation in $x_i$ for $j\ne i$,
\[
 \|(\Iop-E_i)(\Iop-E_j)h\|_\infty
 \le \tfrac12\|(\Iop-E_j)\partial_{ii}h\|_\infty
 \le \tfrac14\|\partial_{jj}\partial_{ii}h\|_\infty.
\]
These are bounds restricted to the selected face. The triangle inequality
and averaging give \eqref{eq:paireddefect}; rescaling yields the stated
general interval factors.
\end{proof}
\subsection{Proof of Proposition~\ref{prop:laplace}}\label{app:proof-prop-laplace}
\begin{proof}
The semigroup Laplace identity gives
$(\Lop+\sigma \Iop)^{-1}h=\int_0^\infty
 e^{-\sigma s}e^{-s\Lop}h\,ds$ for $\sigma>\omega$.
For completeness, for $h\in D(\Lop)$ integration of
$-\partial_s(e^{-\sigma s}e^{-s\Lop}h)$ gives $h$; boundedness and
density extend the identity to all $h\in X$. To take $k$ powers,
expand the product of $k$ such integrals. The norm of the
integrand is bounded by $M\sigma^k e^{-(\sigma-\omega)\sum_i s_i}
\|h\|$ using the semigroup composition law, so Fubini's theorem
applies. Setting $s=\sum_i s_i$, the simplex integral contributes
$s^{k-1}/(k-1)!$. This proves \eqref{eq:laplace-power}.
Expand $C_\sigma^{k-1}R_\sigma=(\Iop-2R_\sigma)^{k-1}R_\sigma$
and insert the power formula term by term. Collecting the kernel
gives $\sigma e^{-\sigma s}\sum_{j=0}^{k-1}
\binom{k-1}{j}(-2\sigma s)^j/j!$, yielding
\eqref{eq:laplace-cayley}. The same growth condition ensures
integrability of the polynomial factors.
\end{proof}
\subsection{Proof of Theorem~\ref{thm:energy}}\label{app:proof-thm-energy}
\begin{proof}
The weak error equation is $e_t+\Lop e=\mathcal R_h$. With $y(t)=\|e(t)\|^2$,
testing the equation by $e(t)$ and integrating by parts in the
diffusion term gives
\begin{align*}
 \tfrac12y'(t)+\alpha\|\nabla e(t)\|^2
 &\le -\langle b\cdot\nabla e,e\rangle_\mu-\langle ce,e\rangle_\mu+\langle\mathcal R_h,e\rangle_\mu\\
 &\le \tfrac{\alpha}{2}\|\nabla e(t)\|^2
        +\left(\tfrac{\|b\|_\infty^2}{2\alpha}+c_-+\tfrac12\right)y(t)
        +\tfrac12\|\mathcal R_h(t)\|^2 .
\end{align*}
The second line uses Cauchy--Schwarz and Young's inequality and the
lower bound $c\ge-c_-$. In particular,
\[
 y'(t)+\alpha\|\nabla e(t)\|^2\le K_E y(t)+\|\mathcal R_h(t)\|^2.
\]
Multiplication by $e^{-K_Et}$ before integration yields
\[
 e^{-K_Et}y(t)+\alpha\int_0^t e^{-K_Es}\|\nabla e(s)\|^2\,ds
 \le y(0)+\int_0^t e^{-K_Es}\|\mathcal R_h(s)\|^2\,ds .
\]
Since $K_E\ge0$, each nonnegative term on the left is bounded
as follows:
\begin{align*}
 \sup_{0\le t\le T}y(t)&\le
 e^{K_ET}\left(y(0)+\int_0^T\|\mathcal R_h\|^2\,ds\right),\\
 \alpha\int_0^T\|\nabla e\|^2\,ds&\le
 e^{K_ET}\left(y(0)+\int_0^T\|\mathcal R_h\|^2\,ds\right).
\end{align*}
Adding proves \eqref{eq:energylong}. Under the additional divergence
condition, the zero trace eliminates the boundary term and
\[
 \langle b\cdot\nabla e,e\rangle_\mu
    =-\tfrac12\int_{\Omega_d} (\nabla\cdot b)e^2\,d\mu .
\]
Dropping the nonnegative diffusion contribution now gives
$\tfrac12y'\le\gamma y+\|\mathcal R_h\|\sqrt y$.
Young's inequality and the integrating factor
$e^{-(2\gamma+1)t}$ imply \eqref{eq:gammaenergy}.
For \eqref{eq:contractlong} set $z_\varepsilon=\sqrt{y+\varepsilon^2}$
with $\varepsilon>0$. The inequality implies
$z_\varepsilon'\le\gamma z_\varepsilon+\|\mathcal R_h\|$, since
$y/z_\varepsilon\le z_\varepsilon$ and
$\sqrt y/z_\varepsilon\le1$. Integrate from $t_*$ using
$e^{-\gamma t}$ and let $\varepsilon\downarrow0$ to obtain the
claimed norm estimate, including when $e$ vanishes.
\end{proof}
\subsection{Proof of Proposition~\ref{prop:sup}}\label{app:proof-prop-sup}
\begin{proof}
Consider the spatially constant barrier
$\Phi(t)=e^{c_-t}(\delta_{\mathrm{tr}}+tR_\infty)$. Since $c+c_-\ge0$,
\[
 \Dop\Phi=e^{c_-t}\{R_\infty+(c+c_-)(\delta_{\mathrm{tr}}+tR_\infty)\}\ge R_\infty .
\]
Both $\Phi+e$ and $\Phi-e$ have nonnegative trace on the parabolic
boundary and nonnegative differential residual because
$|\Dop e|=|\mathcal R_h|\le R_\infty$. The comparison principle (after the
exponential transform making the reaction nonnegative if necessary)
gives $\Phi\pm e\ge0$. The stated bound follows from $|e|\le\Phi$.
\end{proof}
\subsection{Proof of Proposition~\ref{prop:rms}}\label{app:proof-prop-rms}
\begin{proof}
The comparison barrier $\delta_{\mathrm{tr}} e^{c_-t}$ and its negative bound $z$
pointwise; hence its spatial RMS is also bounded by
$e^{c_-t}\delta_{\mathrm{tr}}$, because the spatial measure has total mass one.
The function $e-z$ has zero initial and lateral data and satisfies
$\Dop(e-z)=\mathcal R_h$. Apply \eqref{eq:energylong} or
\eqref{eq:contractlong} to that function and use
$\|e(t)\|\le\|z(t)\|+\|(e-z)(t)\|$.
\end{proof}
\subsection{Proof of Theorem~\ref{thm:leverage}}\label{app:proof-thm-leverage}
\begin{proof}
Write $m=m_{\mathrm{res}}$, $N=N_{\mathrm{res}}$ and let
$\boldsymbol\zeta(z)$ be the column of basis values. Orthonormality
implies that $p_{\mathrm{lev}}$ integrates to one. On its positive support,
define $Y(z)=\boldsymbol\zeta(z)\boldsymbol\zeta(z)^\top/p_{\mathrm{lev}}(z)$.
Then $Y$ is positive semidefinite, $\|Y\|_2=m$ and
$\mathbb E Y=\mathcal I_m$. Where the density is zero, all basis
values vanish and the sampling probability is zero.
The weighted Gram matrix is
\[
    H_N
    =
    \frac{1}{N}\sum_{\ell=1}^{N}Y(z_\ell)
    =
    \sum_{\ell=1}^{N}
    \omega_\ell
    \boldsymbol{\zeta}(z_\ell)
    \boldsymbol{\zeta}(z_\ell)^\top .
\]
The matrix Chernoff inequalities \cite{tropp,cohenmigliorati} give
\[
 \Pr\{\lambda_{\min}(H_N)<1-\epsilon\}
 \le m e^{-N\epsilon^2/(2m)},\qquad
 \Pr\{\lambda_{\max}(H_N)>1+\epsilon\}
 \le m e^{-N\epsilon^2/(3m)}.
\]
Their sum is bounded by $2m e^{-N\epsilon^2/(3m)}\le\delta$.
Outside these events, the sampled squared norm of
$q=\sum_j c_j\zeta_j$ lies between
$(1-\epsilon)\|\boldsymbol c\|_2^2$ and
$(1+\epsilon)\|\boldsymbol c\|_2^2$. Since the reference squared norm
equals $\|\boldsymbol c\|_2^2$, the conclusion holds simultaneously
for every $q\in\mathcal Y$.
\end{proof}
\subsection{Proof of Theorem~\ref{thm:inexactslab}}\label{app:proof-thm-inexactslab}
\begin{proof}
Every competitor and the actual fit have their true residuals in
$\mathcal Y_n$. First use its lower sampled norm bound and the triangle
inequality:
\[
 \sqrt{m_n}\|R(w_h)\|_{L^2(I_n;X)}
 \le\|R(w_h)\|_{N,n}
 \le\|\widehat R(w_h)\|_{N,n}+d_n(w_h).
\]
The minimization hypothesis then bounds the last computed residual
by $\|\widehat R(v)\|_{N,n}+\varepsilon_n$ for any admissible $v$.
Applying the triangle inequality in the other direction gives
\[
 \sqrt{m_n}\|R(w_h)\|_{L^2(I_n;X)}
 \le\|R(v)\|_{N,n}+d_n(v)+d_n(w_h)+\varepsilon_n .
\]
Use the upper sampled norm bound for $R(v)$ and divide by
$\sqrt{m_n}$. If only the weighted right-hand side has a fixed
perturbation of Euclidean norm $\eta_n$, then $d_n(v)=\eta_n$
for all competitors, so the bound contains $2\eta_n$.
The proof requires the same feasible class for the computed solution
and competitor. If SVD truncation restricts the coefficients,
either use that restricted class or include its residual excess.
\end{proof}
\subsection{Proof of Theorem~\ref{thm:globaldiscrete}}\label{app:proof-thm-globaldiscrete}
\begin{proof}
Write $\mathcal R_h=\Dop w_h-F$. The lower sampled bound,
two triangle inequalities accounting for the perturbed right-hand
side, and approximate minimization give for every $v\in V_h$
\[
 \sqrt{A_s}\|\mathcal R_h\|_{L^2(\nu)}
 \le \sqrt{B_s}\|\Dop v-F\|_{L^2(\nu)}
       +2\eta_F+\varepsilon_{\rm alg}.
\]
Take the infimum. The exact lift gives $e(0)=0$ and zero lateral
error; the energy and contractive estimates in
Theorem~\ref{thm:energy}, with physical time converted to normalized
time, prove the two bounds. 
\end{proof}
\subsection{Proof of Corollary~\ref{cor:refinement}}\label{app:proof-cor-refinement}
\begin{proof}
The true residual satisfies $R_h=R(w_h)$.
Since $w_h$ is continuous across the slab interfaces,
its weak time derivative contains no Dirac masses
at those interfaces. The orthogonal decomposition of
the time integral into the slabs gives
$\int_0^T\|\mathcal R_h\|^2\,\mathrm dt=\sum_n\|R(w_h)\|_{L^2(I_n;X)}^2\le\sum_n B_n^2$,
where Theorem~\ref{thm:inexactslab} was used on each slab. This
proves \eqref{eq:global-long} by Theorem~\ref{thm:energy}. The
sufficient refinement conditions follow from $(a+b)^2\le2(a^2+b^2)$.
\end{proof}
\subsection{Proof of Proposition~\ref{prop:single-shift}}\label{app:proof-prop-single-shift}
\begin{proof}
The spectral theorem bounds the two multiplier norms by the
suprema of $(\lambda+\sigma)^{-1}$ and
$\lambda/(\lambda+\sigma)$ on $[\lambda_0,\infty)$.
Apply these to $\sigma\xi$ for the exact action and to $\rho$ for the error, since $(\Lop+\sigma\Iop)e_q=\rho$. The last inequality
follows from $\Dop(ae_q)=a'e_q+a\Lop e_q$ and the triangle
inequality in the physical-time norm. 
\end{proof}
\subsection{Proof of Proposition~\ref{prop:repeated-actions}}\label{app:proof-prop-repeated-actions}
\begin{proof}
Subtract the exact recurrence from the numerical one to obtain
$(\Lop+\sigma \Iop)e_j=\sigma e_{j-1}+\rho_j$.
Write $A_\sigma=(\Lop+\sigma \Iop)^{-1}$. Then
$e_j=\sigma A_\sigma e_{j-1}+A_\sigma\rho_j$. Successive substitution,
or induction on $j$, gives the exact error representation
\[
 e_j=(\sigma A_\sigma)^j e_0+
     \sum_{\ell=1}^j(\sigma A_\sigma)^{j-\ell}A_\sigma\rho_\ell .
\]
The triangle inequality and $\|A_\sigma\|=\kappa$ give the first
estimate. Rearrangement gives
$\Lop e_j=\sigma(e_{j-1}-e_j)+\rho_j$, from which the second follows.
For an accretive realization, 
$\sigma\|z\|^2\le\mathrm{Re}\langle(\Lop+\sigma \Iop)z,z\rangle
\le\|(\Lop+\sigma \Iop)z\|\|z\|$; taking $z=A_\sigma h$ proves
$\sigma\kappa\le1$.
\end{proof}
\subsection{Proof of Corollary~\ref{cor:cayley-actions}}\label{app:proof-cor-cayley-actions}
\begin{proof}
Apply $(\Lop+\sigma \Iop)^{-1}$ to the difference of the two
recurrences and iterate the resulting norm inequality. Rearrangement gives
the second bound. For accretive $\Lop$ and $z\in D(\Lop)$,
$\|(\Lop-\sigma \Iop)z\|^2\le\|(\Lop+\sigma \Iop)z\|^2$ because
$\mathrm{Re}\langle\Lop z,z\rangle\ge0$; surjectivity of the shifted
operator yields the contraction inequality.
\end{proof}
\subsection{Proof of Proposition~\ref{prop:graph-truncation}}\label{app:proof-prop-graph-truncation}
\begin{proof}
Define $Z\boldsymbol z=\sum_j z_jq_j^e$.
The singular value decomposition of $\mathsf X_e$ gives
\[
 \|\mathsf X_e(\mathcal I_m-\Pi_r)\boldsymbol z\|_2^2
 =\sum_{\ell>r}\gamma_\ell^2|\boldsymbol t_\ell^\top\boldsymbol z|^2
 \le\gamma_{r+1}^2\|\boldsymbol z\|_2^2,
\]
where $\boldsymbol t_\ell$ are the right singular vectors.
The assumed lower graph bound therefore implies
\[
 a_g\left(\|Z(\mathcal I_m-\Pi_r)\boldsymbol z\|^2+
 \eta^2\|\Lop Z(\mathcal I_m-\Pi_r)\boldsymbol z\|^2\right)
 \le\gamma_{r+1}^2\|\boldsymbol z\|_2^2.
\]
The candidate functions and $\Pi_r$ are fixed on $I_n$, so
$\delta w_t=Z(\mathcal I_m-\Pi_r)\boldsymbol a'(t)$ and
$\Lop\delta w=\Lop Z(\mathcal I_m-\Pi_r)\boldsymbol a(t)$.
Apply the value bound with $\boldsymbol z=\boldsymbol a'(t)$ and
the action bound with $\boldsymbol z=\boldsymbol a(t)$, then use the
triangle inequality in $L^2(I_n;X)$ to obtain the result.
\end{proof}

    \section{Additional trial dictionaries}\label{sec:additional-dictionaries}
\label{sec:dictionary}
The polynomial dictionary used in Section~\ref{sec:verify} is the
masked monomial space described there. For the cubic polyharmonic
spline (PHS) comparison, let $z=(t,x)$, $y=B(z-z_j)$ and $r_z=\|y\|_2$,
where $z_j$ is the center and $B$ is a nonsingular coordinate scaling.
The unconstrained function is $\phi_j(z)=r_z^3$ and the constrained
function is $v_j=t\chi\phi_j$. For $r_z>0$,
\begin{equation}\label{eq:phs-global}
 \nabla_z\phi_j=3r_z B^\top y,\qquad
 \nabla_z^2\phi_j=B^\top\left(3r_z\mathcal I+
               \frac{3yy^\top}{r_z}\right)B .
\end{equation}
Both derivatives extend continuously by zero at the center, since
$\|yy^\top/r_z\|_2=r_z$. The temporal derivative and the spatial
gradient and Hessian are the corresponding components of these
expressions. Together with the mask product rule in
Section~\ref{sec:boundary}, they provide the differential actions.
The polynomial-enriched PHS dictionary concatenates polynomial and
PHS columns for residual least squares; it does not use the moment
constraints of classical augmented RBF interpolation. The numerical
settings are specified in \ref{sec:num-phs}.

The trace-constrained principle may be extended to other geometries
and boundary operators by choosing suitable lifts and homogeneous
trial functions. A zero-value mask alone does not impose a conormal
Neumann or Robin condition. For example, squaring a smooth
Dirichlet mask enforces both zero value and zero gradient, which
imposes extra constraints and may exclude valid corrections.
Such extensions require separate approximation and stability analysis
and are not used in the present experiments.

    \section{Numerical construction of the auxiliary actions}\label{sec:provider-details}
This appendix specifies the working dictionaries and the auxiliary solvers
used in the experiments. The residual minimization itself is the same
as in Section~\ref{sec:slabs}; the auxiliary action construction depends
on the available structure of each problem.

\subsection{Preliminary sine dictionaries for B1--B5}
For B1--B5 the preliminary dictionary consists of zero-trace sine
products
\[
 \varphi_{\boldsymbol k}(x)
 =\prod_{i=1}^d\sqrt2\,\sin(k_i\pi(x_i+1)/2).
\]
These functions are orthonormal for $\mu$. The fixed sine
space $\mathcal W_{p_s}$ contains the all-ones mode, the single-index
enrichments $k_i=2,\ldots,p_s+1$, and disjoint pair enrichments
$(k_i,k_j)=(a+1,b+1)$ with $a,b\ge1$ and $a+b\le p_s$.
Its count is
\begin{equation}\label{eq:structuredcount}
 m_0=1+dp_s+\lfloor d/2\rfloor p_s(p_s-1)/2 .
\end{equation}
This is a restricted dictionary of linearly growing size at fixed
$p_s$, not a full tensor space of size $(p_s+1)^d$.
For the nonseparable B4 case, the action provider augments it by
all contiguous triples with frequencies $2,3$ (eight choices per
triple of coordinates). These are generic neighboring interactions,
not a selection from the reference amplitudes. For B5, data-only
coordinate probes identify the direction of the largest departure
from the ground-sine factor. The working bank is then extended with
one-axis sine modes up to frequency 256 in that direction. The reference Fourier series in Section~8.3.2
retains only odd frequencies through 255, since
the even-frequency coefficients of the tent-shaped
initial profile vanish.
This special enrichment and graded time partition change more than
the resolvent depth alone, so the B5 ablation must be interpreted accordingly.

\subsection{Structured auxiliary solvers for B6--B9}
\paragraph{B6: separable advection--diffusion}
Because the generator is a sum of commuting coordinate generators
$\Lop_i=-\kappa\partial_{ii}+b_i\partial_i$ with absorbing traces,
a product datum $h=\prod_i h_i$ has
$e^{-s\Lop}h=\prod_i e^{-s\Lop_i}h_i$ under the product semigroup.
The numerical provider solves the one-dimensional homogeneous
Dirichlet systems on Chebyshev--Lobatto grids, taking matrix exponentials
of the interior operators and extending by zero endpoints.
The resulting one-dimensional polynomials are differentiated via
their Chebyshev coefficients. In the tensor product the action is
\[
 \Lop\prod_{i=1}^d q_i(x_i)
   =\sum_{i=1}^d (\Lop_i q_i)(x_i)\prod_{j\ne i}q_j(x_j).
\]
The implementation accumulates the product and the differential action
jointly, avoiding division by factor values that can vanish on the
boundary. The composite Gauss quadrature of \eqref{eq:laplace-power}
or \eqref{eq:laplace-cayley} gives full-space shifted candidates.
Truncating the integration interval, discretizing the auxiliary
semigroup, and graph compression all introduce errors.
None of these steps uses interior reference data; nevertheless the
factor method is exploiting known separability, and a direct factor
solver is therefore a necessary comparator.

\paragraph{B7: coefficient-aligned heterogeneous diffusion}
For the ridge coordinate $z=d^{-1/2}\sum_i x_i$ and normalized mask
$M_d$, a candidate has the form $M_d(x)H(z)$ with a piecewise
polynomial spline profile $H$. The variable tensor is
$A=a(z)\mathcal I_d+0.3vv^\top$, where $v=\nabla z$ and $a(z)$
is specified in Benchmark 7. Direct differentiation gives
\begin{align*}
 \Lop(M_dH)
 &= -M_d\{(a+0.3)H''+a'H'\}-aH\Delta M_d\\
 &\quad -\{2(a+0.3)H'+a'H\}\partial_v M_d
               -0.3 H\partial_{vv}M_d .
\end{align*}
All terms involve only four mask primitives
$P=(M_d,\Delta M_d,\partial_vM_d,\partial_{vv}M_d)^\top$
times ridge-coordinate functions. Hence, for coefficients $q(z)$ and
$r(z)$, a spatial inner product of $P^\top q(z)$ and $P^\top r(z)$
reduces, on a product midpoint rule, to a conditional sum
\[
 \sum_{z_\ell} q(z_\ell)^\top G(z_\ell)r(z_\ell),\qquad
 G(z_\ell)=\sum_{x:\,z(x)=z_\ell}w(x)P(x)P(x)^\top .
\]
The factors in each entry are products of mask values and their
one-coordinate derivatives. Collect terms according to the number of
distinct differentiated coordinates and obtain the grouped sums by
one-dimensional discrete convolution implemented with FFTs. If the
coordinate rule has $m_c$ equally spaced midpoints, possible sums
number $d(m_c-1)+1$; the algorithm never constructs $m_c^d$ nodes.
Square-root factors of the $4\times4$ conditional Gram matrices
supply virtual weighted residual rows, with numerical negative
eigenvalues clipped and small bins dropped according to the
documented tolerance. This is a discretized structured-moment
integration, not an exact continuous norm equivalence theorem.
It uses the known coefficient direction and factored forcing, treating
the ridge dictionary as given by the problem model; the raw full-space
ridge comparator separates this structural advantage from enrichment.

\paragraph{B8: block Fokker--Planck}
For the block-diagonal generator and compatible trace model, lifted
forcing admits a sum of products of two-dimensional block profiles,
with one differentiated or forcing block per term. Solve each block
homogeneous auxiliary evolution numerically using a Chebyshev
discretization, and combine block semigroup values through
\eqref{eq:laplace-power}. A product term
$\prod_{\ell=1}^J q_\ell(y_\ell)$ has operator action equal to
$\sum_{\ell=1}^J(\Lop_\ell q_\ell)(y_\ell)\prod_{j\ne\ell}q_j(y_j)$.
For a sum of products the operation is linear. Differentiated block
polynomials are evaluated independently of the shifted identity, so
that a residual check is not simply a tautology. The prescribed
source/trace factorization and equality of blocks are important
assumptions, not properties of a general Fokker--Planck equation.
Forcing values used in time recovery are interpolated from the
prescribed source samples, while residual and error checks at validation
times use direct prescribed data. The trace-only comparator in Section~\ref{sec:highdim}
tests whether the declared Gaussian model is already identifiable
from its boundary data.

For B9 the operator is neither a separable product nor a single
coefficient-aligned ridge. A masked harmonic working dictionary
and sampled shifted least squares are used, with an additional
data-derived product bank detailed in the numerical study.
There is no promise that the available provider bank resolves a
general full interaction operator.

\begin{table}[htbp]
\centering
\small
\setlength{\tabcolsep}{4pt}
\renewcommand{\arraystretch}{1.15}
\caption{Shift selection and graph compression
parameters for BRACE-PDE. The multiple-shift
single-action strategy uses geometrically spaced
shifts between the smallest and largest listed shifts.}
\label{tab:auxiliary-parameters}

\begin{tabular}{@{}llcccc@{}}
\toprule
Benchmark & Shifts $\sigma$
& Actions
& MS shifts
& $\eta$
& SVD tolerance \\
\midrule
B1--B4
& $1,4,16,64,256,1024$
& 4 & 24 & 0.03 & $10^{-10}$ \\

B5
& $1,8,64,512,4096,32768$
& 4 & 24 & 0.03 & $10^{-10}$ \\

B6
& $2,8,32,128,512,2048$
& 18 & 108 & 0.03 & $10^{-11}$ \\

B7
& $\sigma_0(1/8,1,8)$
& 4 & 12 & 0.03 & $10^{-10}$ \\

B8
& $\sigma_1(1,8,64)$
& 4 & 12
& $\frac{0.05}{1+0.05d}$
& $10^{-11}$ \\

B9
& $d/4,d,4d$
& 4 & -- & 0.03 & $10^{-10}$ \\
\bottomrule
\end{tabular}
\end{table}

For B7, we set $\sigma_0=0.6d\pi^2/4$.
For B8, let $\lambda_{\min}^{\mathrm{block}}$
denote the minimum real part of the eigenvalues
of the discrete two-dimensional block operator.
With $J=d/2$ denoting the number of blocks, we set
\[
    \sigma_1=
    \max\left\{
        1,\,
        J\max\left(0,\lambda_{\min}^{\mathrm{block}}\right)
    \right\}.
\]
The single-action strategy uses one inverse action
at each selected shift. The repeated-action strategy
uses the number of actions indicated in the table.
The fixed-sine comparison uses value-only compression
with $\eta=0$. All shifted least-squares problems
are solved using a scaled SVD with relative
threshold $10^{-12}$.

Table~\ref{tab:auxiliary-resolution} summarizes the
working dictionaries, numerical resolutions, input
data and quadrature rules used in the construction
of the operator-adapted spatial spaces.
The Chebyshev discretization of degree 192 in B6
uses 193 Chebyshev--Lobatto nodes, including the
endpoints. For B7, the conditional-moment assembly
uses a one-dimensional midpoint rule with 512 nodes
per coordinate without explicitly constructing the
full tensor grid. For B8, the smaller block resolution,
source snapshot count and quadrature order are used
in dimensions greater than eight.
\begin{table}[htbp]
\centering
\small
\setlength{\tabcolsep}{4pt}
\renewcommand{\arraystretch}{1.15}

\caption{Working dictionaries and numerical resolutions
for the operator-adapted spatial spaces in B1--B8.}
\label{tab:auxiliary-resolution}

\begin{tabularx}{\linewidth}{
@{}l
>{\raggedright\arraybackslash}p{0.19\linewidth}
>{\raggedright\arraybackslash}p{0.22\linewidth}
>{\raggedright\arraybackslash}p{0.19\linewidth}
>{\raggedright\arraybackslash}X@{}}

\toprule
Benchmark
& Working dictionary
& Spatial resolution
& Input data
& Assembly or quadrature \\
\midrule

B1--B4
& Sine products
& $p_s=7$
& 33 forcing snapshots
& Weighted samples \\
\addlinespace[3pt]

B5
& Extended sine products
& $p_s=7$; frequencies up to 256
& Initial correction
& Weighted samples \\
\addlinespace[3pt]

B6
& 1D Chebyshev
& Degree 192
& Initial profile
& 36 Gauss nodes \\
\addlinespace[3pt]

B7
& Ridge B-splines
& Degree 7; knot spacing 0.05
& 33 forcing snapshots
& 512 midpoint nodes \\
\addlinespace[3pt]

B8
& 2D Chebyshev blocks
& Degree 36 / 24
& 11 / 7 source times and initial directions
& 6 / 4 Gauss nodes \\

\bottomrule
\end{tabularx}

\medskip
\begin{minipage}{0.98\linewidth}
\footnotesize
\textit{Notes:} The B4 dictionary includes additional
triple-coordinate interactions. For B5, the frequency
extension is applied along the selected coordinate.
The B7 knot spacing is a target spacing, and the
midpoint node count is per coordinate. Gauss node
counts for B6 and B8 are per integration segment.
For B8, the two numerical resolutions correspond
to $d=8$ and $d>8$, respectively.
\end{minipage}

\end{table}
\paragraph{Spatial sampling}
For B1--B5, the spatial points are generated using
a scrambled Sobol mixture of uniform and sine-square
densities. For B6, transport-informed sampling is
used in eight dimensions, operator-aware sampling
in 32 dimensions, and boundary-mask-informed
transport sampling in 50 and 100 dimensions.
For B7, deterministic conditional-moment assembly
is used with independent tilted validation samples.
For B8, the sampling distribution is constructed
from the prescribed block profiles.
The corresponding importance weights target the
normalized spatial volume measure. The complete
sampling procedures are included in the accompanying
implementation.

The numerical parameters for B9, including the
additional product dictionary and its refinement,
are specified in Section~\ref{sec:b9}.
The sampled Galerkin projection, Crank--Nicolson integration and
operator-perturbation estimate are given in Section~\ref{sec:slabs}.

    \section{Additional verification protocols}\label{sec:verification-details}
This appendix records implementation details not given in
Section~\ref{sec:verify}. The archived numerical data and plots are
included with the accompanying code in
\texttt{verification/paper1\_verification/}; independent lifting
and energy rechecks are in \texttt{verification/recheck/}.

\subsection{Boundary-lifting and energy rechecks}\label{sec:num-lifting}
For the mixed-pair trace in Section~\ref{sec:verify}, the independent
recheck uses 512 points on each face and $d=2,4,6,8$.
The observed exact-extension discrepancies are
$1.11\times10^{-16}$, $1.33\times10^{-15}$,
$9.55\times10^{-15}$ and $8.90\times10^{-14}$, respectively.
The corresponding pair-averaged discrepancies are
$1.11\times10^{-16}$, $0.4915$, $0.6427$ and $0.6719$.
These are separate numerical checks, not replacements for the
archived samples in Table~\ref{tab:num-lifts}. In particular, the
independent eight-dimensional check uses 6,560 exact trace queries
per point and confirms exact reproduction to roundoff.

\label{sec:num-2d}\label{sec:num-stability}
The independent polynomial-energy checks use the manufactured
solutions and constrained trial space of Section~\ref{sec:verify}.
The fitting rule has order 12 in each of the three space--time
coordinates (1,728 points); higher-order quadrature and 201 time
slices estimate the residual and energy error. The test uses
$\alpha=1$, $K_E=1$ and $T=1$ in Theorem~\ref{thm:energy}.
The full results, including the polynomial reproduction test and the
smooth test at several space sizes, are available in the CSV files.

\subsection{Sampling and joint refinement}\label{sec:num-sampling-fixed}
For the fixed-space study, $p_t=2$, $p_s=3$ and the trial dimension
is $M=30$. The augmented residual dimension is 31. Weighted QR
on order-20 tensor Gauss quadrature (8,000 nodes) provides a
reference-orthonormal residual basis. In this basis, Gram distortion
is $d_N=\|H_N-\mathcal I_{31}\|_2$, and success means $d_N\le0.5$.
Each sample size, from 32 to 4,096, has 64 replicates. The two
nonuniform designs supplement uniform IID and scrambled Sobol as
follows.
\begin{itemize}
 \item Cell-weighted IID: approximate leverage scores at the
 midpoints of a $16^3$ partition define a piecewise-constant density,
 mixed with 5\% uniform density; the weights correct for the
 sampling density.
 \item Gauss-leverage IID: draw reference quadrature nodes with
 replacement using their leverage probabilities $P_i$; a draw
 at node $i$ has weight $w_i/(NP_i)$, where $w_i$ is its reference
 quadrature weight.
\end{itemize}
Uniform IID and scrambled Sobol draws have weights $1/N$.
The sufficient count in Theorem~\ref{thm:leverage} for this discrete
reference space is $N=2650$ at $\epsilon=0.5$ and $\delta=0.05$.
It is not a necessary threshold or a Sobol theorem. Independent
order-32 quadrature and 201 time slices estimate the errors. The
order-32 reference Gram differs from the order-20 identity by
$3.1\times10^{-14}$ in spectral norm; this is an empirical
quadrature check.

\label{sec:numerical-coupled-refinement}
For joint refinement, fix $p_t=2$ and take $p_s=3,5,7$,
giving $M=30,63,108$. For IID and scrambled Sobol sampling,
use $N=2^7,\ldots,2^{15}$ and 64 replicates. Within a replicate,
point sets are shared across spaces and extended by prefixes.
If $R_\star,E_\star$ denote the residual and energy error of the
reference fit, the accuracy criterion is
$R_N/R_\star\le1.05$ and $E_N/E_\star\le1.10$.
The point-count thresholds in Table~\ref{tab:coupled-refinement}
are the first tested counts for which at least 61 of 64 replicates
satisfy the relevant criterion at that and all larger tested counts.
The Gram criterion concerns every direction in the augmented
residual space, whereas the accuracy criterion tests a particular
fit. These thresholds are empirical.

\subsection{Polynomial and PHS refinement}\label{sec:num-poly-refinement}
The supplementary polynomial degree study uses $p_t=2,3,4$,
$p_s=1,\ldots,7$, unnormalized monomials and order-12
space--time Gauss quadrature. Validation uses order-32 quadrature
and 201 time slices. The detailed degree and conditioning curves
are archived with the data.

\label{sec:num-phs}
For the PHS comparison in Table~\ref{tab:num-phs}, use the cubic
functions of \ref{sec:additional-dictionaries} with
$B=\operatorname{diag}(2,1,1)$. Centers come from the Halton
sequence with bases 2, 3 and 5, starting at index one. For each
replicate, a three-component uniform shift generated by NumPy's
\texttt{default\_rng} is added modulo one, then the spatial
coordinates are mapped to $[-1,1]$. The seeds are 20261121,
20261122 and 20261123. For the polynomial-enriched PHS space,
12 columns are polynomials with $(p_t,p_s)=(1,2)$ and the
remaining $M-12$ are PHS functions. All dictionaries use the same
mask $t\chi$ and order-16 Gauss quadrature (4,096 fitting points).
Validation uses order-32 quadrature and 201 time slices.
The polynomial errors are deterministic and the two PHS results
are medians over three center designs.

The original verification scripts and numerical
records are available in the accompanying repository.
Independent reruns confirm the reported sampling
thresholds and approximation errors. All numerical
norm estimates remain quadrature-based diagnostics
rather than certified continuous bounds.

    \section{Earlier source-informed and operator-adapted spaces}\label{sec:legacy-spaces}
The source-informed (SI) and operator-adapted (OA) spaces define the
SI--OA comparator in Table~\ref{tab:brace8}. Unlike BRACE-PDE, its
construction uses sampled value-space compression and, for SI,
sampled boundary constraints. For B1--B5 the training rule is a scrambled Sobol
mixture with density $(1+q(x))/2$ relative to $\mu$, where
$q(x)=\prod_i2\cos^2(\pi x_i/2)$; weights are the inverse density.
\paragraph{Source-informed (SI) space}
Use the lifted forcing $F=f-\Dop G$. At the 33 fixed nodes $t_k=(1-\cos(k\pi/32))/2$, define $s_k(x)=F(t_k,x)$ and the snapshot matrix $S_{ik}=s_k(x_i)$. Column-normalized weighted SVD identifies independent sampled directions. A further numerical nullspace calculation on face samples removes sampled trace components. The resulting functions have the form
\[
 \psi_j^S(x)=\sum_{k=0}^{32}C_{kj}s_k(x),\qquad V_S=\Span\{\psi_j^S\}.
\]
The source and lift are prescribed inputs; neither the reference solution nor its hidden modal coefficients are used to select these functions. A sampled trace nullspace need not be the continuous trace kernel: exact zero traces require injectivity of the face sampling on the trace space or a separate certificate. Independent face tests report discrepancies but do not certify continuous trace norms. If the source or sampled nullspace is empty, SI is omitted. In the nonsmooth homogeneous heat case, the direct SI branch is not applicable.

\paragraph{Operator-adapted (OA) space}
Let $Z,L_Z$ be the value and operator matrices of the weighted-orthogonalized preliminary space. Project the source snapshots by $B_0=\arg\min_B\|ZB-S\|_{W,F}$. In the nonsmooth example the projected initial data replace the source snapshots. A weighted SVD of the data matrix provides independent right-hand sides $S_c$. For eight logarithmically spaced shifts $\sigma_j\in[1,256]$, calculate
\begin{equation}\label{eq:aux-oa}
 B_j=\arg\min_B\|(L_Z+\sigma_j Z)B-S_c\|_{W,F}.
\end{equation}
A column-normalized weighted SVD of the functions represented by $[B_0,B_1,\ldots,B_8]$ retains at most $r_O$ independent directions. Their span $V_O\subseteq\mathcal W_{p_s}$ is operator-adapted through shifted elliptic least-squares solves. This construction includes projected source directions but does not include the direct SI functions in general.

\paragraph{Combined SI--OA space}
The ideal combined space is $V_H=V_S+V_O$. Let $S_v,S_L,O_v,O_L$ denote the sampled values and operator actions of the retained SI and OA functions. The union construction uses
\[
 P=\arg\min_X\|O_v-S_vX\|_{W,F},\quad R_v=O_v-S_vP,\quad R_L=O_L-S_LP.
\]
If $W^{1/2}R_v=U\Sigma V^\top$, retain singular values above $10^{-8}\|W^{1/2}O_v\|_2$ and append $R_vV_r\Sigma_r^{-1}$ to the SI columns. Apply the same transformation to operator, boundary and validation values. The realized rank depends on the sampling and numerical tolerance. OA itself is capped; the union used below does not impose an additional total-rank cap. Earlier capped-union and SI-only variants are ablations, not separate principal solvers.

Since $V_S$ and $V_O$ are both contained in $V_H$, the ideal best
approximation error in their sum cannot exceed the best error of either
component. This observation does not imply monotonic numerical solution
error after truncation or sequential time recovery.

The SI differential actions use centered finite differences.
For a smooth function $v$ the second derivative approximation has
truncation error $O(h_x^2)$, while a perturbation bounded by
$\epsilon_v$ in each function value can contribute as much as
$4\epsilon_v/h_x^2$ to the stencil error. Therefore taking $h_x$
arbitrarily small is not necessarily beneficial.

For the present 8D comparison, use OA cap 12, eight shifts in
$[1,256]$, $h_x=10^{-3}$, temporal degree 8 and 32 intervals.
The extension of this comparator to B6--B8 uses the same seed labels
314, 414 and 514, and their corresponding sampled spatial rules.
B6 uses transport-focused sampling, B7 uses a tilted spatial sample
(rather than the conditional-moment assembly of BRACE-PDE), and B8 uses
focused block sampling. The B7 and B8 actions include the actual
variable-coefficient differential operators. B6 retains nine OA directions and no SI direction; B7 and B8
each retain one SI direction and 12 OA directions. Their ranks and errors
are archived in \texttt{solver/results/legacy\_extension8/}.

    \section{Earlier operator-action diagnostics}\label{sec:hd-results}
The earlier four-way comparison used the fixed sine space
and the combined SI--OA space from \ref{sec:legacy-spaces},
each with sampled Galerkin--CN or strong residual recovery.
The initial refined 8D protocol used $p_s=7$, 1,024 training
points, temporal degree 6, 16 slabs (or 512 CN steps), OA cap 12,
and an SI finite-difference step $h_x=2\times10^{-5}$.
The seeds were 42, 142 and 242. Seed 42 used 512 spatial and
100 temporal validation points; the other two used 2,048 and 128.
This protocol differs from the final 8D comparison in Section~\ref{sec:highdim}.

\begin{table}[htbp]
\centering\small
\setlength{\tabcolsep}{4pt}
\caption{Earlier 8D relative RMS errors. A and B use the fixed sine
space; C and D use SI--OA. A and C use sampled Galerkin--CN, while B
and D use strong recovery. Entries are medians of three successes
except the two marked C entries, each with two successes and one divergence.}
\label{tab:baseline8-new}
\begin{tabular}{lrrrr}
\toprule
Benchmark & A & B & C & D \\
\midrule
Heat & $3.865\times10^{-5}$ & $5.519\times10^{-8}$ & $4.466\times10^{-5}$ & $2.316\times10^{-5}$ \\
Reaction--diffusion & $5.419\times10^{-5}$ & $9.280\times10^{-6}$ & $1.313\times10^{-2}$ & $1.334\times10^{-2}$ \\
Correlated & $2.163\times10^{-7}$ & $4.713\times10^{-16}$ & $4.246\times10^{-7}$$^*$ & $1.328\times10^{-7}$ \\
Nonseparable & $3.322\times10^{-1}$ & $3.323\times10^{-1}$ & $7.466\times10^{-2}$$^*$ & $6.169\times10^{-3}$ \\
Nonsmooth & $7.487\times10^{-3}$ & $7.486\times10^{-3}$ & $7.487\times10^{-3}$ & $7.486\times10^{-3}$ \\
\bottomrule
\end{tabular}

\end{table}

For B4, projecting the reference values at each validation time into
the rank-42 SI--OA space gives errors between
$3.23\times10^{-7}$ and $5.98\times10^{-7}$, whereas actual PDE
recovery originally gives much larger errors. A separate
reference-assisted operator diagnostic holds the spatial value matrix
fixed, reconstructs its columns using the manufactured modal space,
and substitutes the corresponding analytical actions. At temporal
degree 8 and 32 intervals, the median error falls from
$4.89\times10^{-3}$ to $5.66\times10^{-7}$. This diagnostic uses
reference information and is not a practical solver. It identifies
operator evaluation as an important numerical error source.

A practical finite-difference sweep with the same nominal spatial
construction, degree 8 and 32 slabs reduces the B4 solution errors to
$(3.10,2.98,3.46)\times10^{-6}$ at $h_x=10^{-3}$.
The smallest tested reference-action matrix discrepancy occurred
instead at $3\times10^{-3}$. This is consistent with the
coefficient-weighted perturbation estimate
\eqref{eq:actionerrlong}, rather than a universal optimal step rule.
In two earlier sampled Galerkin runs (B3, seed 242, and B4, seed 142),
the smaller step led to errors $2.11\times10^{39}$ and
$5.78\times10^{16}$. Changing to $10^{-3}$ removed these divergences
and restored positive real parts of the computed eigenvalues.
This observation is consistent with the operator sensitivity of
sampled Galerkin recovery but is not a general nonnormal stability
guarantee.

The full four-way records, projection diagnostics, finite-difference
sweeps, spectral observations and original figures are available in
the repository, including the failed runs. They are not repeated
here because they predate the final numerical protocol. 

    \FloatBarrier
    \bibliographystyle{elsarticle-num}
    \bibliography{ref_boundaryAware}
    \end{document}